\newif\ifCaseStandardClass
\IfFileExists{preprint.cls}{\documentclass[11pt]{preprint}}{%
  \documentclass[12pt]{article}\CaseStandardClasstrue}
\ifCaseStandardClass
  \makeatletter
  \newcommand{\institute}[1]{\gdef\@institute{#1}}
  \newcommand{\@institute}{}
  \renewcommand{\maketitle}{%
    \begin{center}{\Large\bfseries\@title\par}\vspace{1em}\@date\end{center}%
    \vspace{1.5em}\noindent\@author\par\smallskip
    {\small\noindent\@institute\par}\vspace{1em}}
  \makeatother
\fi
\usepackage[
  a4paper,
  left=3.0cm,
  right=3.0cm,
  top=3.5cm,
  bottom=3.5cm
]{geometry}

\IfFileExists{difftrees.sty}{\usepackage{difftrees}}{} 
\usepackage[full]{textcomp}
\IfFileExists{newtxtext.sty}{\usepackage[osf]{newtxtext}}{\usepackage{times}}
\IfFileExists{BOONDOX-r-calo.tfm}{\usepackage[cal=boondoxo]{mathalfa}}{}
\usepackage{colortbl}

\usepackage{tikz-cd} 
\usetikzlibrary{cd} 
\usepackage[all,cmtip]{xy}
\usepackage{comment}

\usepackage{amssymb}
\usepackage{mathtools}
\usepackage{hyperref}
\usepackage{breakurl}
\IfFileExists{mhenvs.sty}{\usepackage{mhenvs}}{\usepackage{amsthm}}
\IfFileExists{mhequ.sty}{\usepackage{mhequ}}{}
\IfFileExists{mhsymb.sty}{\usepackage{mhsymb}}{}
\usepackage{booktabs}
\usepackage{tikz}
\usepackage{tcolorbox}
\usepackage{mathrsfs}
\usepackage[utf8]{inputenc}
\usepackage{longtable}
\usepackage{wrapfig}
\usepackage{rotating} 
\usepackage{subcaption}

\usepackage{epsfig}
\usepackage{microtype}

\usepackage{wasysym}
\usepackage{centernot}
\usepackage{enumitem}
\usepackage{bm}
\usepackage{stackrel}
\usepackage{graphicx}
\IfFileExists{axodraw.sty}{\usepackage{axodraw}}{}
\usepackage{xspace}

\IfFileExists{axodraw.sty}{\usepackage{axodraw}}{} 

\usepackage[toc,page]{appendix} 
\usepackage[all,cmtip]{xy} 
\usepackage{relsize} 
\IfFileExists{shuffle.sty}{\usepackage{shuffle}}{} 

\IfFileExists{stmaryrd.sty}{\usepackage{stmaryrd}}{}

\makeatletter
\newcommand{\globalcolor}[1]{%
	\color{#1}\global\let\default@color\current@color
}
\makeatother

\usetikzlibrary{calc}
\usetikzlibrary{decorations}
\usetikzlibrary{positioning}
\usetikzlibrary{shapes}
\usetikzlibrary{external}

\definecolor{blush}{rgb}{0.87, 0.36, 0.51}
\definecolor{brightcerulean}{rgb}{0.11, 0.67, 0.84}
\definecolor{greenryb}{rgb}{0.4, 0.69, 0.2}

\newif\ifdark
\darkfalse

\ifdark
\definecolor{darkred}{rgb}{0.9,0.2,0.2}
\definecolor{darkblue}{rgb}{0.7,0.3,1}
\definecolor{darkgreen}{rgb}{0.1,0.9,0.1}
\definecolor{franck}{rgb}{0,0.8,1}
\definecolor{pagebackground}{rgb}{.15,.21,.18}
\definecolor{pageforeground}{rgb}{.84,.84,.85}
\pagecolor{pagebackground}
\AtBeginDocument{\globalcolor{pageforeground}}
\definecolor{symbols}{rgb}{0,0.7,1}
\colorlet{connection}{red!80!black}
\colorlet{boxcolor}{blue!50}

\else

\definecolor{darkred}{rgb}{0.7,0.1,0.1}
\definecolor{darkblue}{rgb}{0.4,0.1,0.8}
\definecolor{darkgreen}{rgb}{0.1,0.7,0.1}
\definecolor{franck}{rgb}{0,0,1}
\definecolor{pagebackground}{rgb}{1,1,1}
\definecolor{pageforeground}{rgb}{0,0,0}
\colorlet{symbols}{blue!90!black}
\colorlet{connection}{red!30!black}
\colorlet{boxcolor}{blue!50!black}

\fi

\def\slash{\leavevmode\unskip\kern0.18em/\penalty\exhyphenpenalty\kern0.18em}
\def\dash{\leavevmode\unskip\kern0.18em--\penalty\exhyphenpenalty\kern0.18em}

\DeclareMathAlphabet{\mathbbm}{U}{bbm}{m}{n}

\DeclareFontFamily{U}{BOONDOX-calo}{\skewchar\font=45 }
\DeclareFontShape{U}{BOONDOX-calo}{m}{n}{
	<-> s*[1.05] BOONDOX-r-calo}{}
\DeclareFontShape{U}{BOONDOX-calo}{b}{n}{
	<-> s*[1.05] BOONDOX-b-calo}{}
\DeclareMathAlphabet{\mcb}{U}{BOONDOX-calo}{m}{n}
\SetMathAlphabet{\mcb}{bold}{U}{BOONDOX-calo}{b}{n}

\setlist{noitemsep,topsep=4pt,leftmargin=1.5em}

\DeclareMathAlphabet{\mathbbm}{U}{bbm}{m}{n}

\DeclareMathAlphabet{\mcb}{U}{BOONDOX-calo}{m}{n}
\SetMathAlphabet{\mcb}{bold}{U}{BOONDOX-calo}{b}{n}
\IfFileExists{mathx10.tfm}{%
\DeclareFontFamily{U}{mathx}{\hyphenchar\font45}
\DeclareFontShape{U}{mathx}{m}{n}{
	<5> <6> <7> <8> <9> <10>
	<10.95> <12> <14.4> <17.28> <20.74> <24.88>
	mathx10
}{}
\DeclareSymbolFont{mathx}{U}{mathx}{m}{n}
\DeclareMathSymbol{\bigtimes}{1}{mathx}{"91}
}{\providecommand{\bigtimes}{\times}}

\providecommand{\figures}{false}
{ \ifthenelse{\equal{\figures}{false}} {#1}{\[ {\rm Figure \ missing !} \]} }{}

\tikzstyle{tinydots}=[dash pattern=on \pgflinewidth off \pgflinewidth]
\tikzstyle{superdense}=[dash pattern=on 4pt off 1pt]

\newcommand{\beq}{\begin{equation}}
	\newcommand{\eeq}{\end{equation}}

\usepackage{empheq}

\def\${|\!|\!|}

\newtheorem{theore}{Theorem}[section]
\newtheorem{definitio}{Definition}[section]

\newtheorem{ex}{Example}[section]
\newtheorem{lemm}{Lemma}[section]
\newtheorem{propositio}{Proposition}[section]
\newtheorem{corollar}{Corollary}[section]
\newtheorem{remar}{Remark}[section]

\newtheorem{assumption}{Assumption}

\newenvironment{DIFnomarkup}{}{} 

\newcommand{\rrightarrow}{{\to\hskip -4.9mm\raise 1pt\hbox{$\to$}}}

\IfFileExists{bbmss12.tfm}{\newfont{\indic}{bbmss12}}{\newfont{\indic}{cmss12}}

\def\Nabla_#1{\nabla_{\!#1}}

\def\eqref#1{(\ref{#1})}

\makeatletter 
\newcommand*{\bigcdot}{}
\DeclareRobustCommand*{\bigcdot}{%
	\mathbin{\mathpalette\bigcdot@{}}%
}
\newcommand*{\bigcdot@scalefactor}{.5}
\newcommand*{\bigcdot@widthfactor}{1.15}
\newcommand*{\bigcdot@}[2]{%
	\sbox0{$#1\vcenter{}$}
	\sbox2{$#1\cdot\m@th$}%
	\hbox to \bigcdot@widthfactor\wd2{%
		\hfil
		\raise\ht0\hbox{%
			\scalebox{\bigcdot@scalefactor}{%
				\lower\ht0\hbox{$#1\bullet\m@th$}%
			}%
		}%
		\hfil
	}%
}
\makeatother

\def\act{\bigcdot}

\tcbset
{colframe=boxcolor,colback=symbols!7!pagebackground,coltext=pageforeground,
	fonttitle=\bfseries,nobeforeafter,center title,size=fbox,boxsep=1.5pt,
	top=0mm,bottom=0mm,boxsep=0mm,tcbox raise base}

\def\two{{\<generic>\kern0.05em\<genericb>}}
\def\twoI{{\<Ito>\kern0.05em\<Itob>}}

\def\mail#1{\burlalt{#1}{mailto:#1}}

\usepackage{thmtools} 

\makeatletter
\newcommand*{\defeq}{\mathrel{\rlap{%
			\raisebox{0.3ex}{$\m@th\cdot$}}%
		\raisebox{-0.3ex}{$\m@th\cdot$}}%
	=}
\makeatother

\renewenvironment{proof}
  {\par\noindent\textit{Proof.}\quad}
  {\hfill$\blacksquare$\par}

\ifCaseStandardClass
  \numberwithin{equation}{section}
\fi
\usepackage{array,tabularx}
\newcolumntype{Q}[1]{>{\raggedright\arraybackslash}p{#1}}
\newcolumntype{Z}{>{\raggedright\arraybackslash}X}

\allowdisplaybreaks
\begin{document}
	
	\title{ Quantitative Blow-Up and Maximal Solutions  for McKean--Vlasov Diffusions}
	\author{{Wei Hong$^a$}, {Wei Liu$^a$}, {Wilhelm Stannat$^b$}}
	\institute{
		$a.$  School of Mathematics and Statistics, Jiangsu Normal University, Xuzhou 221116, China
\\		
$b.$  Institute of Mathematics, Technische Universit\"{a}t Berlin, Berlin 10623, Germany
\\
 Email:\ \begin{minipage}[t]{\dimexpr\linewidth-3.5em\relax}
			\mail{weihong@jsnu.edu.cn}
			\\  \mail{weiliu@jsnu.edu.cn}
\\\mail{stannat@math.tu-berlin.de}
	\end{minipage}}
	
	\maketitle
	\begin{abstract}
We study maximal solutions,  blow-up, and  well-posedness for McKean--Vlasov diffusions. 	Under a local Lyapunov condition, we construct maximal weak solutions in a prescribed Lyapunov moment class by introducing a concatenation argument for local martingale solutions, while preserving consistency between the processes and the time marginal laws. Then we develop a unified framework to study the blow-up of the Lyapunov moment	and derive explicit two-sided bounds on the maximal lifetime. These estimates determine the sharp blow-up rate when the growth exponents agree. Moreover, in the case with matching coefficients,  they also yield the exact blow-up time.
We also establish strong and weak well-posedness in two settings, one with a decoupled local Lipschitz condition and the other with a fully local Lipschitz condition and a factorized drift. In the latter setting, the dependence on the law is measured by a polynomially weighted Lipschitz distance that metrizes the $L^p$-Wasserstein topology.  For the associated nonlinear Fokker--Planck equations, we establish the existence of maximal measure-valued solutions and obtain corresponding blow-up and well-posedness results.

We apply our results to a mean-field model that includes Stein variational gradient descent and its stochastic variant. For this model, we establish a transition between  moment blow-up and global existence, which also indicates that  additive noise can accelerate blow-up in mean-field dynamics. This contrasts with the regularization by noise observed in classical SDEs.  Further applications include the ensemble Kalman sampler and consensus-based optimization in machine learning.

	\end{abstract}
	
	\tableofcontents

\section{Introduction}
The local-in-time theory  of classical stochastic differential equations (SDEs) provides a framework for analysing the continuation and explosion of solutions (cf.~Section V in \cite{Protter05}). For one-dimensional diffusions, Feller's boundary classification underpins classical explosion tests \cite{Feller54}, and Karatzas and Ruf~\cite{KaratzasRuf16} characterized the distribution of the
explosion time.  Moreover, in nonlinear systems,   a transition between global existence and explosion has been identified, where  suitable stochastic perturbations can prevent explosion in some models~\cite{BirrellHerzogWehr12,HM15,HLL24}.

In this paper, we study local solvability, finite-time singularities, and global
well-posedness for McKean--Vlasov diffusions of the form
\begin{equation}\label{eq:intro-mv}
    dX_t=b(t,X_t,\mu_t)\,dt+\sigma(t,X_t,\mu_t)\,dW_t,
    \qquad \mu_t=\mathscr{L}_{X_t},
\end{equation}
where $X_t\in \mathbb{R}^d$, $W$ is an $\mathbb{R}^m$-valued Brownian motion, and $\mathscr{L}_{X_t}$ denotes the law of $X_t$.
 McKean--Vlasov SDEs describe stochastic dynamics whose coefficients depend on both the current state and the distribution of the solution. Their study originates in the probabilistic approach to kinetic theory and nonlinear evolution equations developed by Kac~\cite{Kac} and McKean~\cite{Mckean,Mc67}.

The associated system of $N$ interacting particles is given, for
$i=1,\ldots,N$, by
\begin{equation}\label{eq:intro-particles}
    dX_t^{i,N}
    =b(t,X_t^{i,N},\mu_t^N)\,dt
     +\sigma(t,X_t^{i,N},\mu_t^N)\,dW_t^i,
    \qquad
    \mu_t^N=\frac{1}{N}\sum_{j=1}^N\delta_{X_t^{j,N}},
\end{equation}
where $W^1,\ldots,W^N$ are independent Brownian motions. Under suitable assumptions on the coefficients and initial data, the empirical measures $\mu_t^N$ converge weakly to $\mu_t$, while any fixed number of particles become asymptotically independent. This propagation of chaos principle identifies  \eqref{eq:intro-mv} as the mean-field description of \eqref{eq:intro-particles}; see Sznitman~\cite{S91}. At the level of time marginal laws, It\^o's formula connects~\eqref{eq:intro-mv} with the nonlinear Fokker--Planck equation
\begin{equation}\label{eq:intro-fp}
\partial_t\mu_t=-\text{div}\big(b(t,x,\mu_t)\mu_t\big)+\frac{1}{2}\sum_{i,j=1}^d \partial_{ij}\big((\sigma\sigma^*)_{ij}(t,x,\mu_t)\mu_t\big).
\end{equation}
This correspondence relates existence and continuation for the stochastic dynamics to the evolution of the marginal
laws. See Barbu and R\"{o}ckner \cite{BR18,BR20} and their recent monograph \cite{BR24}.

The global existence and uniqueness  for McKean--Vlasov equations has been developed through different approaches. Under global Lipschitz assumptions, coupling and fixed-point arguments yield well-posedness and propagation of chaos (cf.~\cite{S91}).  Wang~\cite{W18} established strong and weak well-posedness under monotonicity assumptions by an iteration in the distribution variable. We also refer to the
monograph~\cite{WR25} for a treatment of McKean--Vlasov SDEs with singular
coefficients.   Mishura and Veretennikov~\cite{MV} obtained weak existence for equations with measurable interaction kernels under linear growth and nondegeneracy assumptions, and obtained uniqueness under additional
conditions on the diffusion coefficient.
Lyapunov methods extend the existence theory beyond linear growth. Hammersley et al.~\cite{HSS} established weak existence under measure-dependent Lyapunov conditions, including pointwise and integrated formulations.   Mehri and Stannat \cite{MS19} obtained the weak existence  under Lyapunov type conditions and used Girsanov's argument
and weighted total variation estimates to establish uniqueness in law.

Dealing with local Lipschitz interaction kernels is a longstanding  challenge  in the analysis of McKean--Vlasov equations. According to Section 3.1.2 of the review by Chaintron and Diez \cite{CD22},

\begin{enumerate}[]
\item[] {\it there is no real hope for better results at this level of generality, many directions have been explored to weaken the hypotheses in specific cases}.
\end{enumerate}
Recently, there has been some progress under local regularity assumptions. For McKean--Vlasov equations with
jumps, Erny~\cite{Erny22} proved well-posedness   under local Lipschitz conditions supplemented by linear growth and an exponential moment assumption on the initial law. For equations driven by additive continuous noise, Galeati et al.~\cite{GHM22} combined local Lipschitz and linear growth
conditions on the drift with exponential integrability of the input data.  In the infinite-dimensional setting, Hong et al.~\cite{HHL24,HLL26} established strong and weak well-posedness and propagation of chaos results for McKean--Vlasov stochastic partial differential equations with locally monotone coefficients under structural conditions that decouple the estimates in the state and law
variables.

To the best of our knowledge, no general theory is available for  locally Lipschitz setting  in the absence of exponential integrability or a decoupled structure. Scheutzow's
counterexamples illustrate the limitations of local Lipschitz regularity. More precisely,
for random initial data, each of equations
$$\frac{dX_t}{dt}=b(X_t)+\mathbf{E}X_t\quad \text{and}\quad \frac{dX_t}{dt}=\mathbf{E}b(X_t)$$
can admit distinct solution laws for the same initial law, if the confinement/interaction potential $b$ only satisfies the local Lipschitz condition.

The dependence on the marginal law also complicates localization and
continuation, since stopping the process can change the dynamics of McKean--Vlasov equations (see Subsection \ref{subsec1.1} for details).  For this reason, the local-in-time theory and finite-time singularities of McKean--Vlasov SDEs appear to have received relatively little attention in the literature. A relevant work by  Hambly et al.~\cite{HLS19}   established local well-posedness for a specific McKean--Vlasov equation with positive feedback through a hitting-time distribution and analysed blow-ups of the associated loss
process.
 Baker et al.~\cite{BHJ26} constructed  a maximal solution to a  reflected McKean--Vlasov model with interaction through boundary local times and  characterized when its lifetime is finite. These works \cite{BHJ26,HLS19} concern singular feedback at a boundary.  More recently, Huang et al.~\cite{HRW26} developed  maximal $\mathscr{C}_{p,k}$-solutions in a class defined by the regularity
of the marginal laws in $\mathscr{P}_{k*}$-space and established the explosion criterion for  equations with singular kernels.

Stein variational gradient descent (SVGD)~\cite{L17,LW1,LW2} and its
stochastic variant~\cite{ZZCC} motivate one of the models studied in this
paper. SVGD is a particle-based method for approximating a target density  $\pi\propto e^{-U}$.
It updates the particles along a direction of steepest
decrease of the Kullback--Leibler divergence to the target in the
reproducing kernel Hilbert space of vector fields.
For a symmetric scalar kernel
$\Phi$, the SVGD velocity at $x$ associated with a particle law
$\mu$ is
\[
  \int_{\mathbb{R}^d}
  \bigl[\nabla_y\Phi(x,y)-\Phi(x,y)\nabla U(y)\bigr]\mu(d y).
\]
For Gaussian targets and bilinear kernels, this velocity depends on
 moments of $\mu$.
We take, for example,
 $$\Phi(x,y)=x\cdot y,\qquad U(y)=\tfrac12|y|^2.$$
To examine how the drift and the noise affect the
maximal lifetime, we consider the family
\begin{equation}\label{int1}
dX_t=\Big(\lambda_0 X_t+\lambda_1 \int_{\mathbb{R}^d}[\Phi(X_t,y)\nabla U(y)]\mathscr{L}_{X_t}(dy)\Big)dt+\sigma dW_t,
\end{equation}
where $\lambda_0,\lambda_1,\sigma\in\mathbb{R}$, and $W$ is a standard
$d$-dimensional Brownian motion.
 When $\sigma=0$ and
$\lambda_0=-\lambda_1>0$, equation \eqref{int1} recovers the classical
SVGD dynamics. When $\lambda_1>0$, the existing results in \cite{Erny22,GHM22,HSS,HHL24,HLL26} cannot be applied to (\ref{int1}). In
Subsection~\ref{subsec1.2}, we apply our results to identify regimes of
global solvability and  moment blow-up for \eqref{int1}, and
to estimate the maximal lifetime in the explosive regimes.
\subsection{Our results and comparisons}\label{subsec1.1}
The present paper develops a local solvability and continuation theory and establishes the quantitative blow-up framework for
McKean--Vlasov SDEs in a prescribed Lyapunov moment class, which does not require the uniqueness.

A basic difficulty is that  localization in the state variable does not preserve the nonlinear dependence on the law. Indeed, for a stopping time $\tau$, the stopped process $Z_t=X_{t\wedge\tau}$  satisfies
\[
    Z_t=Z_0+\int_0^{t\wedge\tau}b(s,Z_s,\mathscr{L}_{X_s})\,ds
             +\int_0^{t\wedge\tau}\sigma(s,Z_s,\mathscr{L}_{X_s})\,dW_s.
\]
The coefficients still involve $\mathscr{L}_{X_s}$, which generally differs from $\mathscr{L}_{Z_s}$. Consequently, extending the classical localization
argument requires a construction that preserves consistency between the
process and the marginal laws  appearing in its coefficients.

To formulate a continuation criterion, we fix a nonnegative coercive function $\mathcal{V}\in C^2(\mathbb{R}^d)$ and work in the moment class
\[
    \mathscr{P}_{\mathcal{V}}
    :=\left\{\mu\in\mathscr{P}(\mathbb{R}^d):
          \mu(\mathcal{V}):=\int_{\mathbb{R}^d}\mathcal{V}(x)\,\mu(dx)<\infty\right\}.
\]
For a local solution of \eqref{eq:intro-mv} on a deterministic interval $[0,T^*)$, we require
$\sup_{t\leq T}\mathscr{L}_{X_t}(\mathcal{V})<\infty$ for every $T<T^*$.
The solution is
maximal if, whenever $T^*<\infty$,
\[
\limsup_{t\nearrow T^*}\mathscr{L}_{X_t}(\mathcal{V})=\infty.
\]
Thus, the lifetime records the failure of continuation with locally bounded $\mathcal{V}$-moments. This definition
allows a finite lifetime even when the sample paths remain bounded
up to $T^*$.

Our first result (cf.~Theorem \ref{finite-th0}) establishes the existence of a maximal $\mathscr{P}_{\mathcal{V}}$-weak solution under  local boundedness of the coefficients and a local Lyapunov condition. More precisely, the
local Lyapunov condition requires that, for each $R>0$,
$$\mathcal{L}_{t,\mu}\mathcal{V}(u)\leq C_{T,R}(1+\mathcal{V}(u)),\quad \mu(\mathcal{V})\leq R,$$
where $\mathcal{L}_{t,\mu}\varphi(u):=\langle b(t,u,\mu),\nabla \varphi(u)\rangle+\frac{1}{2}\text{tr}\big((\sigma\sigma^*)(t,u,\mu)D^2\varphi(u)\big)$.
Unlike in existing works \cite{Erny22,GHM22,HSS,HHL24,HLL26},  we do not  impose any global growth  condition on the coefficients. We construct a maximal
solution  by introducing a delicate {\it concatenation argument} for local martingale solutions while preserving the consistency of the marginal
laws throughout the extension (see Subsection \ref{sec3.2} for details).  The result
complements the global weak existence theory of~\cite{HSS} by providing
maximal weak existence under local Lyapunov bounds. Moreover, in contrast to \cite{HRW26}, we do not impose any regularity  assumptions on the marginal laws. Instead of the classical fixed-point method used in \cite{HRW26}, the concatenation argument developed in this work does not require the uniqueness of the McKean–Vlasov equations or of the associated frozen equations (see, for example, Eq.~(\ref{eq:frozen}) below). We believe that this method can also be applied to cases involving more general singular kernels.

We next establish a quantitative criterion for  moment blow-up (cf.~Theorem \ref{finite-ths}). Inspired by the integrated Lyapunov condition
in \cite{HSS}, we impose a two-sided bound on the integrated generator. More precisely, for  $\mu(\mathcal{V})>R_0$, we assume
\[
    \delta_{-}+k_-\bigl(\mu(\mathcal{V})\bigr)^{1+\alpha}
    \leq \int_{\mathbb{R}^d}\mathcal{L}_{t,\mu}\mathcal{V}(u)\,\mu(du)
    \leq \delta_{+}+\lambda\mu(\mathcal{V})+k_+\bigl(\mu(\mathcal{V})\bigr)^{1+\beta},
\]
 where $\alpha,\beta,k_-,k_+>0$ and $\delta_{-},\delta_{+},\lambda\geq0$.
Under this condition,  the maximal lifetime is finite whenever the initial moment exceeds the threshold;  moreover,
$\mathscr{L}_{X_t}(\mathcal{V})\to\infty$ as  $t\nearrow T^*$. We derive explicit two-sided bounds on  $T^*$ and on $\mathscr{L}_{X_t}(\mathcal{V})$ in terms of the remaining time $T^*-t$. For example, when $\lambda,\delta_{+}=0$,
\[
    \bigl[\beta k_+(T^*-t)\bigr]^{-1/\beta}
    \leq \mathscr{L}_{X_t}(\mathcal{V})
    \leq \bigl[\alpha k_-(T^*-t)\bigr]^{-1/\alpha},
    \qquad 0\leq t<T^*.
\]
When $\alpha=\beta=p$, this estimate identifies the blow-up order
$\mathscr{L}_{X_t}(\mathcal{V})\asymp(T^*-t)^{-1/p}$ as $t\nearrow T^*$.
If, in addition,  $k_-=k_+=k$ and $\lambda=\delta_-=\delta_+=0$, the
lifetime bounds coincide and yield
\[
    T^*=\frac{1}{p k (\mathscr{L}_{X_0}(\mathcal{V}))^p}.
\]
Unlike the results in~\cite{BHJ26,HLS19} that concern a specific model, we develop a unified blow-up framework  and derive explicit estimates for the maximal lifetime and moment growth near blow-up.

On the other hand, under a global Lyapunov condition, we establish strong and weak
well-posedness in two local Lipschitz regimes. In the {\it decoupled}  regime, the Lipschitz constant in the state variable depends only on the measures. In the {\it fully} local regime, state-dependent Lipschitz constants are allowed. In this regime,
the diffusion coefficient is independent of the law and the drift
admits the factorisation $b=\sigma f$. The  dependence  on the law is measured by a polynomially weighted Lipschitz distance $\mathcal{D}_p$ (see Proposition \ref{dis1} for the definition of $\mathcal{D}_p$) instead of the classical Wasserstein distance. In contrast to the weighted total variation distance constructed in \cite{MS19}, the $\mathcal{D}_p$-distance metrizes the same topology as the $L^p$-Wasserstein distance  and admits a  dual representation in terms
of test functions
with polynomially weighted Lipschitz bounds, which can be applied to various examples arising in machine learning (see Subsection \ref{sec8.1}).

Finally, we obtain maximal existence,   blow-up, and well-posedness results for measure-valued solutions of the associated nonlinear Fokker--Planck equations (\ref{eq:intro-fp}) under the respective hypotheses.

\subsection{Some models in machine learning}\label{subsec1.2}
As discussed before, the
main motivating example is the family~\eqref{int1}, which contains Gaussian-target
SVGD with a bilinear kernel. This family provides a transition between moment
blow-up and well-posedness, depending on the sign of the
interaction.
The mechanism can be seen from the evolution of the second moment.
More precisely, writing $\mu_t:=\mathscr{L}_{X_t}$ and
$$S_{\mu_t}:=\int_{\mathbb{R}^d}xx^{*}\mu_t(dx),\quad m(t)=\int_{\mathbb{R}^d}|x|^2\mu_t(dx),$$
then
\[
    \frac{d}{dt}m(t)
    =2\lambda_0m(t)+2\lambda_1\operatorname{Tr}(S_{\mu_t}^{2})
      +\sigma^2d,
    \qquad 0\leq t<T^*.
\]
We observe that the
dependence on the evolving second-moment matrix produces a quadratic
contribution to the moment equation. When $\lambda_1>0$ and
$\lambda_0\geq0$, this feedback forces  blow-up for
initial laws with a positive second moment.
Proposition~\ref{finite-th7} in Subsection \ref{sec8.1} below gives maximal weak solutions and the
corresponding maximal measure-valued solutions to the nonlinear Fokker--Planck equations
$$\partial_t\mu_t=\frac{\sigma^2}{2}\Delta \mu_t-\text{div}\Big(\Big(\lambda_0 x+\lambda_1 \int_{\mathbb{R}^d}[\Phi(x,y)\nabla U(y)]\mu_t(dy)\Big)\mu_t\Big),$$
together
with the lifetime estimates and sharp blow-up rate collected in
Table~\ref{tab:cases-1-5}.
For $\lambda_1\leq0$, the interaction contribution to the second-moment
equation is nonpositive, and the  model admits a unique global
solution. This regime includes
the classical SVGD (i.e.,~$\sigma=0$ and $\lambda_0=-\lambda_1>0$).

\begin{center}
\begin{minipage}{\linewidth}
\captionsetup{font=small,skip=4pt}
\captionof{table}{Summary of blow-up and global well-posedness.}
\label{tab:cases-1-5}
\footnotesize
\noindent
Write  $m_0=m(0)$.
Cases 1--4 assume $m_0>0$. In Case 4, the constant $\Lambda_0:=2\lambda_0+\frac{\sigma^2 d}{m_0}$.
\par\smallskip
\setlength{\tabcolsep}{3pt}
\renewcommand{\arraystretch}{1.18}
\begin{tabularx}{\linewidth}{@{}
    Q{0.06\linewidth}
    Q{0.26\linewidth}
    Q{0.45\linewidth}
    Z@{}}
\toprule
\textbf{Case} &
\textbf{Parameters} &
\textbf{Values of $T^*$} &
\textbf{Evolution of $m(t)$} \\
\midrule

1 & $\lambda_0=0,\ \lambda_1>0,\ \sigma=0$ &
\mbox{$\dfrac{1}{2\lambda_1m_0}
\leq T^*\leq \frac{d}{2\lambda_1m_0}$} &
$m(t)\asymp(T^*-t)^{-1}$ \\[5pt]

2 & $\lambda_0>0,\ \lambda_1>0,\ \sigma=0$ &
\mbox{$\frac{1}{2\lambda_0}
    \log\Big(1+\frac{\lambda_0}{\lambda_1m_0}\Big)\leq T^*\leq\frac{d}{2\lambda_1m_0}$} &
$m(t)\asymp(T^*-t)^{-1}$ \\[5pt]

3 & $\lambda_0=0,\ \lambda_1>0,\ \sigma\ne0$ &
\mbox{$\frac{m_0}{\sigma^2d}
    \log\Big(1+\frac{\sigma^2d}{2\lambda_1m_0^{2}}\Big)\leq T^*\leq\int_{m_0}^\infty
\frac{dx}{\frac{2\lambda_1}{d}x^{2}+\sigma^2d}$} &
$m(t)\asymp(T^*-t)^{-1}$ \\[5pt]

4 & $\lambda_0>0,\ \lambda_1>0,\ \sigma\ne0$ &
\mbox{$\frac{1}{\Lambda_0}
    \log\Big(1+\frac{\Lambda_0}{2\lambda_1m_0}\Big)\leq T^*\leq\int_{m_0}^\infty
\frac{dx}{\frac{2\lambda_1}{d}x^{2}+\sigma^2d}$} &
$m(t)\asymp(T^*-t)^{-1}$ \\[5pt]

5 & $\lambda_0,\sigma\in\mathbb R,\ \lambda_1\le0$ &
$\infty$ &
Unique global solution \\

\bottomrule
\end{tabularx}
\par\smallskip
\end{minipage}
\end{center}

It should be noted that  for fixed $\lambda_1>0$  with $\lambda_0=0$ when $d=1$, the lifetime upper bound in Case~3 is
strictly smaller than the lower bound in Case~1. Together with the numerical
illustration in Figure~\ref{fig:blowup-cases-1-4} in Subsection \ref{sec8.1} (when $d=3$), these reveal a new phenomenon:
 {\it additive noise can accelerate blow-up in  mean-field dynamics.}
This behaviour contrasts with the
stabilizing effect of additive noise for  polynomial ODEs as discussed
by Herzog and Mattingly~\cite{HM15} (see Remark \ref{rem8.1} below for details).

Furthermore, we also consider a stochastic variant of SVGD introduced by Zhang et al.~\cite{ZZCC}, with
the same bilinear kernel $\Phi$ and a  quadratic type potential $U(y):=\frac{1}{2}|y|^2+\frac{1}{4}(1-\cos|y|^2)$, i.e.,
\begin{equation}\label{eq2}
dX_t=\Big(-\nabla U(X_t)+ X_t- \int_{\mathbb{R}^d}[\Phi(X_t,y)\nabla U(y)]\mathscr{L}_{X_t}(dy)\Big)dt+ \sqrt{2}dW_t.
\end{equation}
 This
example illustrates the fully local Lipschitz framework: the identity
diffusion makes the drift factorisation automatic, and the polynomially
weighted Lipschitz distance controls the dependence on the law, which cannot be covered by the decoupled local Lipschitz setting.
Our results yield global well-posedness of (\ref{eq2})
without requiring exponential
integrability, which should be of independent interest and cannot be covered by previous works \cite{Erny22,GHM22,HSS,HHL24,HLL26,MS19}.

Finally, we also consider the ensemble Kalman sampler and
consensus-based optimization, where the law dependence through its
covariance matrix and through a weighted consensus point, respectively.
Under the respective assumptions on the potential and objective
function, we establish
global well-posedness  and
give the corresponding results for the nonlinear Fokker--Planck
equations.

\section{Weighted Lipschitz distance}
 We first introduce some notations.
Let $|\cdot|$ and $\langle\cdot,\cdot\rangle$ be the Euclidean vector norm and scalar product, respectively. Let $\mathscr{P}(\mathbb{R}^d)$ represent the space of all probability measures on $\mathbb{R}^d$ equipped with the weak topology. Furthermore, for $p\geq 1$, we set
$$\mathscr{P}_p(\mathbb{R}^d):=\Big\{\mu\in\mathscr{P}(\mathbb{R}^d):\mathcal{M}_p(\mu):=\int_{\mathbb{R}^d}|x|^p\mu(dx)<\infty\Big\}.$$
Then $\mathscr{P}_p(\mathbb{R}^d)$ is a Polish space under the $L^p$-Wasserstein distance
$$\mathcal{W}_{p}(\mu,\nu):=\inf_{\pi\in\mathcal{C}(\mu,\nu)}\Big(\int_{\mathbb{R}^d\times \mathbb{R}^d}|x-y|^p\pi(dx,dy)\Big)^{\frac{1}{p}},~\mu,\nu\in\mathscr{P}_p(\mathbb{R}^d),$$
where $\mathcal{C}(\mu,\nu)$ stands for the set of all couplings for  $\mu$ and $\nu$.

Define the semi-norm
$$[\phi]_{p,\text{Lip}}:= \sup_{x\neq y}\frac{|\phi(x)-\phi(y)|}{(1+|x|^{p-1}+|y|^{p-1})|x-y|},~p\geq 1,    $$
and  the  class of functions
\begin{equation}\label{defkappa}
\mathcal{K}_p:=\Big\{\phi:\mathbb{R}^d\to \mathbb{R}:[\phi]_{p,\text{Lip}}\leq 1,\phi(0)=0  \Big\}.
\end{equation}
 For every $\mu,\nu\in\mathscr{P}_p(\mathbb{R}^d)$ and $\phi\in\mathcal{K}_p$, we define


\begin{equation}\label{es01}
\mathcal{D}_p(\mu,\nu):=\sup_{\phi\in\mathcal{K}_p}\int_{\mathbb{R}^d}\phi d(\mu-\nu).
 \end{equation}

\begin{propositio}\label{dis1}
%
(i) $(\mathscr{P}_p(\mathbb{R}^d),\mathcal{D}_p)$ is a Polish space;

\vspace{1mm}
(ii) The distance $\mathcal{D}_p$ metrizes the $L^p$-Wasserstein topology on $\mathscr{P}_p(\mathbb{R}^d)$.
\end{propositio}

\begin{remar}
We call $\mathcal{D}_p$ the polynomially weighted Lipschitz distance of order $p$, since its dual test functions satisfy a Lipschitz condition weighted by the polynomial factor $1+|x|^{p-1}+|y|^{p-1}$.
\end{remar}

\begin{proof}
We divide the proof into the following three steps.

\medskip
\noindent
\textbf{Step 1.} In this step, we verify that $\mathcal{D}_p$  is a finite metric.

\vspace{1mm}
For any
$\phi\in\mathcal{K}_p$, it follows that
\begin{equation}\label{es0}
|\phi(x)|
\leq|x|+|x|^p.
\end{equation}
Then for any $p\geq1$ and $\mu\in\mathscr{P}_p(\mathbb{R}^d)$, the function
$\phi\in \mathcal{K}_p$ is integrable w.r.t.~$\mu$.

Let $\pi\in\mathcal{C}(\mu,\nu)$ be any coupling of $\mu$ and $\nu$.
For any $\phi\in\mathcal{K}_p$,
\begin{align}
\left|\int_{\mathbb{R}^d}\phi\,d(\mu-\nu)\right|
&=\left|\int_{\mathbb{R}^d\times\mathbb{R}^d}
      \bigl(\phi(x)-\phi(y)\bigr)\,\pi(dx,dy)\right| \notag\\
&\leq\int_{\mathbb{R}^d\times\mathbb{R}^d}
(1+|x|^{p-1}+|y|^{p-1})|x-y|\,\pi(dx,dy).
\label{eq:coupling-bound}
\end{align}

Suppose first that $p>1$, and let $q=p/(p-1)$. By H\"older's
inequality and Minkowski's inequality, we derive
\begin{align}
\left|\int_{\mathbb{R}^d}\phi\,d(\mu-\nu)\right|
&\leq
\left(\int_{\mathbb{R}^d}
(1+|x|^{p-1}+|y|^{p-1})^q\,d\pi\right)^{1/q}
\left(\int_{\mathbb{R}^d}|x-y|^p\,d\pi\right)^{1/p} \notag\\
&\leq
\left(1+m_p(\mu)^{p-1}+m_p(\nu)^{p-1}\right)
\left(\int_{\mathbb{R}^d}|x-y|^p\,d\pi\right)^{1/p},
\label{eq:Dp-Wp-p>1}
\end{align}
where
\[
m_p(\mu):=
\left(\int_{\mathbb{R}^d}|x|^p\,\mu(dx)\right)^{1/p}.
\]
Taking the infimum over all couplings $\pi$ and then the supremum over
$\phi$ yields
\begin{equation}\label{eq:comparison-p>1}
\mathcal{D}_p(\mu,\nu)
\leq
\left(1+m_p(\mu)^{p-1}+m_p(\nu)^{p-1}\right)
\mathcal{W}_p(\mu,\nu),
\quad p>1.
\end{equation}

If $p=1$, then
\eqref{eq:coupling-bound} gives
\begin{equation}\label{eq:comparison-p=1}
\mathcal{D}_1(\mu,\nu)
\leq3\mathcal{W}_1(\mu,\nu).
\end{equation}
Combining (\ref{eq:comparison-p>1}) with (\ref{eq:comparison-p=1}), we infer that
$$\mathcal{D}_p(\mu,\nu)<\infty,\quad p\geq1.$$

The symmetry and the triangle inequality follow easily from the definition of $\mathcal{D}_p$.
Finally, suppose that $\mathcal{D}_p(\mu,\nu)=0$. Every bounded
Lipschitz function $f$  vanishing at the origin satisfies $[f]_{p,\mathrm{Lip}}<\infty$. If this
seminorm is nonzero, we can apply the definition to
$f/[f]_{p,\mathrm{Lip}}$; if it is zero, then $f\equiv 0$. In either
case,
\[
\int f\,d\mu=\int f\,d\nu.
\]
Since bounded Lipschitz functions vanishing at the origin separate Borel probability measures on
$\mathbb{R}^d$, we conclude $\mu=\nu$.

\medskip
\noindent
\textbf{Step 2.} We claim that $\mathcal{W}_p$ and
$\mathcal{D}_p$ induce the same topology on
$\mathscr{P}_p(\mathbb{R}^d)$.

\vspace{1mm}
Suppose that
$$\mathcal{W}_p(\mu_n,\mu)\xrightarrow{n\to\infty}0.$$
It follows that
\[
m_p(\mu_n)\xrightarrow{n\to\infty} m_p(\mu),
\]
and, in particular,
\begin{equation}\label{es6}
\sup_n m_p(\mu_n)<\infty.
\end{equation}
If $p>1$, then \eqref{eq:comparison-p>1} and (\ref{es6}) give
\[
\mathcal{D}_p(\mu_n,\mu)
\leq
\left(1+m_p(\mu_n)^{p-1}+m_p(\mu)^{p-1}\right)
\mathcal{W}_p(\mu_n,\mu)
\xrightarrow{n\to\infty}0.
\]
If $p=1$, then \eqref{eq:comparison-p=1} gives
\[
\mathcal{D}_1(\mu_n,\mu)
\leq3\mathcal{W}_1(\mu_n,\mu)
\xrightarrow{n\to\infty}0.
\]

On the other hand, suppose that
\[
\mathcal{D}_p(\mu_n,\mu)\xrightarrow{n\to\infty}0.
\]
For any bounded Lipschitz function $f$,
we deduce that
\[
\left|\int f\,d(\mu_n-\mu)\right|
\leq[f]_{p,\mathrm{Lip}}\mathcal{D}_p(\mu_n,\mu)
\xrightarrow{n\to\infty}0.
\]
Consequently, it follows that
\begin{equation}\label{eq:weak-convergence}
\mu_n\Rightarrow\mu.
\end{equation}

It remains to prove convergence of the $p$-th moments. Define
$g(x):=|x|^p$. It follows from the inequality
\begin{align*}
\bigl|g(x)-g(y)\bigr|
\leq p(1+|x|^{p-1}+|y|^{p-1})|x-y|,~p\geq 1,
\end{align*}
that
\[
[g]_{p,\mathrm{Lip}}\leq p,
\]
thus $g/p\in\mathcal{K}_p$. Then we have
\begin{equation}\label{eq:moment-convergence}
\left|\int_{\mathbb{R}^d}g(x)\,\mu_n(dx)
-
\int_{\mathbb{R}^d}g(x)\,\mu(dx)\right|
\leq p\mathcal{D}_p(\mu_n,\mu)
\xrightarrow{n\to\infty}0.
\end{equation}

By \eqref{eq:weak-convergence}, \eqref{eq:moment-convergence}, and the
equivalent  characterization of $p$-Wasserstein convergence, we derive
\[
\mathcal{W}_p(\mu_n,\mu)\xrightarrow{n\to\infty}0.
\]
Therefore, $\mathcal{D}_p$ and $\mathcal{W}_p$  induce the same topology on
$\mathscr{P}_p(\mathbb{R}^d)$.

\medskip
\noindent
\textbf{Step 3.} In this step, we show that $(\mathscr{P}_p(\mathbb{R}^d),\mathcal{D}_p)$ is a Polish space.

\vspace{1mm}
Let $(\mu_n)_{n\geq1}$ be a $\mathcal{D}_p$-Cauchy sequence. For $R>0$,
we define
\[
h_R(x):=(|x|^p-R^p)_+,
\]
where $(\cdot)_{+}:=\max\{\cdot,0\}$. Since the map $r\mapsto r_+$ is $1$-Lipschitz, we obtain
\[
|h_R(x)-h_R(y)|
\leq\bigl||x|^p-|y|^p\bigr|
\leq p(1+|x|^{p-1}+|y|^{p-1})|x-y|.
\]
Thus,
\[
[h_R]_{p,\mathrm{Lip}}\leq p.
\]
Then it follows that for all $m,n\geq 1$,
\begin{equation}\label{eq:tail-difference}
\left|\int h_R\,d\mu_n-
\int h_R\,d\mu_m\right|
\leq p\mathcal{D}_p(\mu_n,\mu_m).
\end{equation}

Fix $\varepsilon>0$. By the $\mathcal{D}_p$-Cauchy property, there is an
$N$ such that
\[
\mathcal{D}_p(\mu_n,\mu_N)<\frac{\varepsilon}{p},
\qquad n\geq N.
\]
Since $\mu_N\in\mathscr{P}_p(\mathbb{R}^d)$, the dominated convergence gives
\[
\int h_R\,d\mu_N\longrightarrow0
\qquad\text{as }R\longrightarrow\infty.
\]
Choose $R$ sufficiently large such that
\[
\int h_R\,d\mu_N<\varepsilon.
\]
By \eqref{eq:tail-difference}, for every $n\geq N$,
\begin{equation}\label{es7}
\int h_R\,d\mu_n<2\varepsilon.
\end{equation}
If $|x|>2R$, then
\begin{equation}\label{es8}
h_R(x)=|x|^p-R^p
\geq(1-2^{-p})|x|^p.
\end{equation}
Combining (\ref{es7}) with (\ref{es8}), we derive
\begin{equation*}
\sup_{n\geq N}
\int_{\{|x|>2R\}}|x|^p\,\mu_n(dx)
\leq\frac{2\varepsilon}{1-2^{-p}}.
\end{equation*}
Hence,
\begin{equation}\label{eq:uniform-integrability}
\lim_{R\to\infty}
\sup_{n\geq1}
\int_{\{|x|>R\}}|x|^p\,\mu_n(dx)=0.
\end{equation}
That is,  $(\mu_n)_{n\ge 1}$ has uniformly integrable $p$-th moments, which implies that $(\mu_n)_{n\geq 1}$ is
relatively compact in the $\mathcal{W}_p$ topology. Hence, there exist
a subsequence $(\mu_{n_k})_{k\geq 1}$ and some
$\mu\in\mathscr{P}_p(\mathbb{R}^d)$ such that
\[
\mathcal{W}_p(\mu_{n_k},\mu)\xrightarrow{k\to\infty}0.
\]
Due to \textbf{Step 2}, we know that
\[
\mathcal{D}_p(\mu_{n_k},\mu)\xrightarrow{k\to\infty}0.
\]
For any  $\varepsilon>0$, choosing $n$ sufficiently large and then
choosing $k$ sufficiently large so that
\[
\mathcal{D}_p(\mu_n,\mu)
\leq\mathcal{D}_p(\mu_n,\mu_{n_k})
+\mathcal{D}_p(\mu_{n_k},\mu)
<\varepsilon.
\]
Therefore,
\[
\mathcal{D}_p(\mu_n,\mu)\xrightarrow{n\to\infty}0,
\]
and $(\mathscr{P}_p(\mathbb{R}^d),\mathcal{D}_p)$ is complete.

Since the space $(\mathscr{P}_p(\mathbb{R}^d),\mathcal{W}_p)$ is separable, we can directly infer that $(\mathscr{P}_p(\mathbb{R}^d),\mathcal{D}_p)$ is also separable due to \textbf{Step 2}.
This completes the proof.
\end{proof}

\begin{remar}
The distance $\mathcal{D}_p$ admits a direct dual representation through a  class of test functions with polynomially weighted Lipschitz bounds. In particular, for every $\mu,\nu\in\mathscr{P}_p(\mathbb{R}^d)$ and every $\phi$ with $[\phi]_{p,\mathrm{Lip}}<\infty$,
\[
\left|\int_{\mathbb{R}^d}\phi(x)\,(\mu-\nu)(dx)\right|
\leq [\phi]_{p,\mathrm{Lip}}\,\mathcal{D}_p(\mu,\nu).
\]
 Thus, the distance controls differences of expectations for polynomially growing $\phi$, e.g.~$\phi(x)=|x|^p$, while retaining the $\mathcal{W}_p$ topology.

\end{remar}

\section{Main results}\label{sec4}
In this section, we state the main results of the paper. We first establish a local weak solution theory for McKean--Vlasov  SDE
\begin{equation}\label{finite-eq}
	dX_t = b(t, X_t, \mathscr{L}_{X_t})dt + \sigma(t, X_t, \mathscr{L}_{X_t})dW_t,
\end{equation}
where $(W_t)_{t\geq 0}$ is an $m$-dimensional Brownian motion defined on a complete filtered
probability space $(\Omega, \mathscr{F}, \{\mathscr{F}_t\}_{t \geq 0}, \mathbf{P})$, and the maps
$$b:[0,\infty)\times \mathbb{R}^d\times \mathscr{P}(\mathbb{R}^d)\to \mathbb{R}^d,~~\sigma:[0,\infty)\times \mathbb{R}^d\times \mathscr{P}(\mathbb{R}^d)\to \mathbb{R}^d\otimes \mathbb{R}^m$$
are measurable.

We then construct a maximal local solution and investigate
	blow-up through  the $\mathcal{V}$-moment, where the functional $\mathcal{V}$ is defined by (\ref{v1}) below.
	Under an integrated two-sided Lyapunov condition, we obtain explicit
	two-sided estimates for the maximal lifetime.
	We next establish global weak and strong solvability under a global
	Lyapunov condition, and prove strong and weak uniqueness under two
	different local Lipschitz regimes.
	Finally, we apply these probabilistic results to the nonlinear
	Fokker--Planck equation associated with \eqref{finite-eq}.

\subsection{Setup and definitions}
Throughout the paper, we write
$$a(t,u,\mu)=\sigma(t,u,\mu)\sigma^*(t,u,\mu),$$
where $\sigma^*$ is the transpose of $\sigma$, and, for $\varphi\in C^2(\mathbb{R}^d)$, define
\begin{equation}\label{infg}
\mathcal{L}_{t,\mu}\varphi(u):=\langle b(t,u,\mu),\nabla \varphi(u)\rangle+\frac{1}{2}\text{tr}\big(a(t,u,\mu)D^2\varphi(u)\big).
\end{equation}

Consider a functional $\mathcal{V}:\mathbb{R}^d\to\mathbb{R}_{+}$ satisfying
\begin{equation}\label{v1}
\mathcal{V}\in C^2,\quad \lim_{|x|\to\infty}\mathcal{V}(x)=\infty.
\end{equation}
We set
$$\mathscr{P}_{\mathcal{V}}:=\Big\{\mu\in\mathscr{P}(\mathbb{R}^d):\mu(\mathcal{V}):=\int_{\mathbb{R}^d}\mathcal{V}(u)\mu(du)<\infty\Big\},$$
as well as
$$\mathscr{P}_{\mathcal{V}}(R):=\big\{\mu\in\mathscr{P}(\mathbb{R}^d):\mu(\mathcal{V})\leq R\big\},~~R>0.$$

\begin{definitio}\label{de1}(Strong and weak solutions).
(i)  An adapted continuous process $(X_t)_{t\geq 0}$ on $\mathbb{R}^d$ is called a strong solution to Eq.~(\ref{finite-eq}), if for any $t\geq 0$,
\begin{equation}\label{de2}
\int_0^t\big\{|b(s,X_s,\mathscr{L}_{X_s})|+\|\sigma(s,X_s,\mathscr{L}_{X_s})\|^2\big\}ds<\infty\quad \mathbf{P}\text{-a.s.},
\end{equation}
and $\mathbf{P}$-a.s.
\begin{equation}\label{de3}
X_t=X_0+\int_0^tb(s,X_s,\mathscr{L}_{X_s})ds+\int_0^t\sigma(s,X_s,\mathscr{L}_{X_s})dW_s,~t\geq 0.
\end{equation}

(ii) A pair $(\Omega, \mathscr{F}, \{\mathscr{F}_t\}_{t \geq 0}, \mathbf{P}; X, W)$ is called a weak solution to (\ref{finite-eq}), if $(W_t)_{t\geq 0}$ is an $\mathbb{R}^m$-valued Brownian motion on the underlying
			stochastic basis and $(X,W)$ satisfies (\ref{de2}) and (\ref{de3}).

(iii) We say Eq.~(\ref{finite-eq}) has weak uniqueness, if
$$(\Omega, \mathscr{F}, \{\mathscr{F}_t\}_{t \geq 0}, \mathbf{P}; X, W)~~\text{and}~~(\tilde{\Omega}, \tilde{\mathscr{F}}, \{\tilde{\mathscr{F}}_t\}_{t \geq 0}, \tilde{\mathbf{P}}; \tilde{X}, \tilde{W})$$ are two weak solutions to Eq.~(\ref{finite-eq}) such that $\mathscr{L}_{X_0}|_{\mathbf{P}}=\mathscr{L}_{\tilde{X}_0}|_{\tilde{\mathbf{P}}}$, then $\mathscr{L}_{X_t}|_{\mathbf{P}}=\mathscr{L}_{\tilde{X}_t}|_{\tilde{\mathbf{P}}}$, $t\geq 0$.

\end{definitio}

To establish the local-in-time theory for McKean--Vlasov SDEs (\ref{finite-eq}), we introduce the following notion of local weak solutions (resp.~maximal weak solutions).
\begin{definitio}\label{de4}
%
(i) (Local $\mathscr{P}_{\mathcal{V}}$-weak solution). A pair $(\Omega, \mathscr{F}, \{\mathscr{F}_t\}_{t\in[0,T^*)}, \mathbf{P}; (X_t, W_t)_{t\in[0,T^*)})$ is called a local $\mathscr{P}_{\mathcal{V}}$-weak solution to Eq.~(\ref{finite-eq}) with lifetime $T^*$, if $T^*\in (0,\infty]$, $(W_t)_{t\in[0,T^*)}$ is an $\mathbb{R}^m$-valued Brownian motion on the
			underlying stochastic basis and, for any $T<T^*$, the restriction $(X,W)|_{[0,T]}$ satisfies (\ref{de2}) and (\ref{de3}), together with
\begin{equation}\label{es00}
\sup_{t\in[0,T]}\mathscr{L}_{X_t}(\mathcal{V})<\infty.
\end{equation}

\vspace{1mm}
(ii) (Maximal $\mathscr{P}_{\mathcal{V}}$-weak solution). A local $\mathscr{P}_{\mathcal{V}}$-weak solution with lifetime $T^*$ is called a maximal $\mathscr{P}_{\mathcal{V}}$-weak solution if, whenever $T^*<\infty$,
\begin{equation}\label{criterion}
\limsup_{t\nearrow T^*}\mathscr{L}_{X_t}(\mathcal{V})=\infty.
\end{equation}
\end{definitio}

\begin{remar}
The lifetime $T^*$ in Definition \ref{de4} is deterministic, and maximality is to be understood relative to the class of solutions whose $\mathcal{V}$-moments remain bounded on compact time intervals. Criterion (\ref{criterion}) concerns the law of the solution and does not imply almost sure explosion of the sample paths.
\end{remar}

\subsection{Local weak solvability}

For the local existence  of McKean--Vlasov SDEs, we impose the following local assumptions on the coefficients.

\begin{assumption}\label{a1}{\rm(\textbf{Local framework})}.
\medskip
\noindent
\textup{\rm(\textbf{C})}
{\rm(Continuity)}.
For every $T,R>0$ and every $t\in[0,T]$,  if
$$(u_n,\mu_n), (u,\mu)\in \mathbb{R}^d\times \mathscr{P}_{\mathcal{V}}(R)~\text{with}~u_n\xrightarrow{n\to\infty}  u~\text{and}~ \mu_n\xLongrightarrow{n\to\infty}  \mu,$$
then
$$b(t,u_n,\mu_n)\xrightarrow{n\to\infty} b(t,u,\mu),\quad \sigma(t,u_n,\mu_n)\xrightarrow{n\to\infty} \sigma(t,u,\mu).$$

\medskip
\noindent
\textup{\rm(\textbf{B}$_{\mathrm{loc}}$)}
{\rm(Local boundedness)}.
For every $T,R,M>0$, there exists a constant $\gamma_{T,R,M}>0$ such that
	\begin{equation*}
		\operatorname*{ess\,sup}_{t\in[0,T]}
\sup_{\substack{|u|\leq M\\ \mu(\mathcal{V})\leq R}}\big\{|b(t, u, \mu)|+\|\sigma(t, u, \mu)\|\big\}\leq \gamma_{T,R,M}.
	\end{equation*}

\medskip
\noindent
\textup{\rm(\textbf{L}$_{\mathrm{loc}}$)}
{\rm(Local Lyapunov condition)}.
For every $T,R>0$, there exists a constant $C_{T,R}>0$ such that for every $t\in[0,T]$, $u\in\mathbb{R}^d$, and $\mu\in\mathscr{P}_{\mathcal{V}}(R)$, we have
	\begin{equation*}
		\mathcal{L}_{t,\mu}\mathcal{V}(u)
		\leq C_{T,R} (1+\mathcal{V}(u)).
	\end{equation*}
%
%
%
%
	\end{assumption}

Our first result gives the existence of a maximal weak solution under local assumptions.
\begin{theore}\label{finite-th0}
	Suppose that {\rm\textbf{Assumption \ref{a1}}} holds for a function $\mathcal{V}$ satisfying (\ref{v1}). If  $X_0\sim\mu_0\in \mathscr{P}_{\mathcal{V}}$,
then Eq.~(\ref{finite-eq}) has a maximal $\mathscr{P}_{\mathcal{V}}$-weak solution $$(\Omega, \mathscr{F}, \{\mathscr{F}_t\}_{t\in[0,T^*)}, \mathbf{P}; (X_t, W_t)_{t\in[0,T^*)}).$$
\end{theore}

\begin{remar}
Theorem \ref{finite-th0} complements the global integrability theory developed by Hammersley et al.~\cite{HSS} by establishing the existence of maximal weak solutions under the local assumptions (i.e.,~{\rm(\textbf{B}$_{\mathrm{loc}}$)} and {\rm(\textbf{L}$_{\mathrm{loc}}$)}).

We develop a concatenation argument for local martingale solutions that preserves consistency between the assembled process and its marginal laws. This consistency is essential because stopping a process generally changes the mean-field dynamics, so  standard localization  does not directly yield a solution of the original McKean--Vlasov equation.
The concatenation argument addresses this problem and constructs a maximal weak solution without assuming uniqueness.

\end{remar}

\subsection{Finite-time blow-up}

In this subsection, we  investigate  blow-up of the $\mathcal{V}$-moment. To this end, we suppose the following assumptions.

\begin{assumption}\label{a2}{\rm(\textbf{Blow-up framework})}.
\medskip
\noindent
\textup{\rm($\textbf{L}^{+}_{\mathrm{loc}}$)}
For every $T,R>0$, there exists a constant $C_{T,R}>0$ such that for every $t\in[0,T]$, $u\in\mathbb{R}^d$, and $\mu\in\mathscr{P}_{\mathcal{V}}(R)$, we have
	\begin{equation*}
		0\leq \mathcal{L}_{t,\mu}\mathcal{V}(u)
		\leq C_{T,R} (1+\mathcal{V}(u)).
	\end{equation*}

\medskip
\noindent
\textup{\rm(\textbf{L}$_{\mathrm{its}}$)}
{\rm(Integrated two-sided Lyapunov condition)}. There exist some positive constants $\alpha,\beta,R_0,k_{-},k_{+}$ and $\delta_{-},\delta_{+},\lambda\geq 0$ such that for all $t\geq 0$ and $\mu \in \mathscr{P}_{\mathcal{V}}$ with $\mu(\mathcal{V})> R_0$,
	\begin{equation*}
		\delta_{-}+k_{-} (\mu(\mathcal{V}))^{1+\alpha}\leq \int_{\mathbb{R}^d}\mathcal{L}_{t,\mu}\mathcal{V}(u)\mu(du)
		\leq \delta_{+}+\lambda\mu(\mathcal{V})+k_{+} (\mu(\mathcal{V}))^{1+\beta}.
	\end{equation*}

\medskip
\noindent
\textup{\rm($\textbf{G}$)} For every $T>0$,  $t\in[0,T]$, $u \in \mathbb{R}^d$, and $\mu \in \mathscr{P}_{\mathcal{V}}$,
\begin{equation*}
|\sigma^*(t,u,\mu)\nabla\mathcal{V}(u)|\lesssim_T 1+\mathcal{V}(u)+\mu(\mathcal{V}).
\end{equation*}
	\end{assumption}

%

The next theorem derives the finite-time singularity of the $\mathcal{V}$-moment and provides explicit two-sided estimates for the
blow-up time.
\begin{theore}\label{finite-ths}
	Suppose that {\rm(\textbf{C})}, {\rm(\textbf{B}$_{\mathrm{loc}}$)}, and {\rm\textbf{Assumption \ref{a2}}} hold. Let the initial moment $$m_0:=\mu_0(\mathcal{V})>R_0,$$
where the constant $R_0$ is the same as in {\rm(\textbf{L}$_{\mathrm{its}}$)}.

Set $\Lambda:=\lambda+\frac{\delta_{+}}{m_0}$. Then every maximal $\mathscr{P}_{\mathcal{V}}$-weak solution to Eq.~(\ref{finite-eq}) with initial law $\mu_0$ has a finite lifetime $T^*$ and satisfies
\begin{equation}\label{eqblow}
\begin{cases}
\!\!\!\!& \Big[\frac{k_{+}}{\Lambda}\Big(e^{\beta \Lambda (T^*-t)}-1\Big)\Big]^{-\frac{1}{\beta}}\leq \mathscr{L}_{X_t}(\mathcal{V}) \leq  [\alpha k_{-}(T^*-t)]^{-\frac{1}{\alpha}},\quad \text{if}~~\Lambda>0, \\
\!\!\!\!&  [\beta k_{+}(T^*-t)]^{-\frac{1}{\beta}}\leq \mathscr{L}_{X_t}(\mathcal{V}) \leq  [\alpha k_{-}(T^*-t)]^{-\frac{1}{\alpha}},\quad \text{if}~~\Lambda=0.
\end{cases}
\end{equation}
Moreover,
 the maximal lifetime $T^*$ satisfies the
two-sided estimates
\begin{equation}\label{eq:main-conclusion}
\begin{cases}
\!\!\!\!& \frac{1}{\beta\Lambda}
    \log\Big(1+\frac{\Lambda}{k_{+}m_0^\beta}\Big)\leq T^*\leq\int_{m_0}^\infty
\frac{dx}{k_-x^{1+\alpha}+\delta_-},\quad \text{if}~~\Lambda>0, \\
\!\!\!\!& \frac{1}{\beta k_{+}\,m_0^\beta}\leq T^*\leq\int_{m_0}^\infty
\frac{dx}{k_-x^{1+\alpha}+\delta_-},\quad \text{if}~~\Lambda=0.
\end{cases}
\end{equation}
\end{theore}

\begin{remar}\label{rem3.1}
Integrated Lyapunov conditions have been used to establish global existence for McKean--Vlasov equations in \cite{HSS}.     However, in the present work, integrated Lyapunov conditions yield a quantitative characterization of  moment blow-up. We prove that the maximal lifetime is finite and derive explicit two-sided estimates for the growth of the moment in terms of the remaining time $T^*-t$.

Moreover, the lifetime estimates in (\ref{eq:main-conclusion}) are sharp in the following sense: if $\delta_{-},\delta_{+},\lambda=0$, $\alpha=\beta=p$, and $k_-=k_+=k$, the lower and upper bounds coincide, yielding
$$T^*=\frac{1}{p k\,m_0^p}. $$

\end{remar}

\begin{remar}
If
$$\mathcal{V}(u)=|u|^{p},\quad p\geq 2,$$
then the assumption {\rm($\textbf{G}$)} imposes that the diffusion coefficient  $\sigma(t,\cdot,\mu)$ has at most linear growth in the present framework.   This restriction   prevents the noise from becoming excessively strong when the state variable is large, which is essential for establishing global a priori estimates and preventing  blow-up. In fact, in some stochastic systems, diffusion coefficients with superlinear growth may produce the ``regularization by noise'' phenomenon, thereby improving the well-posedness or long-time behavior of the system (cf.~e.g.~\cite{HLL24}).
\end{remar}

Note that (\ref{eqblow}) presents the blow-up rate of the $\mathcal{V}$-moment. As a consequence, when $\alpha=\beta$, we can derive the sharp  blow-up rate by the following corollary.
\begin{corollar}\label{finite-th6}
Suppose that all assumptions in Theorem \ref{finite-ths} hold with $\alpha=\beta=p$. Then
$$ \mathscr{L}_{X_t}(\mathcal{V})\asymp (T^*-t)^{-\frac{1}{p  }}\quad\text{as}~~t\nearrow T^*.  $$

\end{corollar}

\begin{remar}

Notice that Theorem~\ref{finite-ths} and Corollary~\ref{finite-th6} apply to every maximal $\mathscr{P}_{\mathcal{V}}$-weak solution with initial law $\mu_0$, without assuming uniqueness. In particular, in the matching case of Remark~\ref{rem3.1}, all maximal $\mathscr{P}_{\mathcal{V}}$-weak solutions share the same lifetime $T^* = \frac{1}{pk m_0^p}$. When the lower and upper bounds in (\ref{eq:main-conclusion})  do not coincide, whether all maximal $\mathscr{P}_{\mathcal{V}}$-weak solutions with the same initial law still share a common lifetime $T^*$ within the interval (\ref{eq:main-conclusion}) remains an interesting question for future investigation.
\end{remar}

	\subsection{Global solvability}
In this subsection, we fix $T>0$ and consider the global existence of weak and strong solutions to Eq.~(\ref{finite-eq}).

We replace the local Lyapunov condition by the following global
one.
\begin{assumption}\label{a3}{\rm(Global Lyapunov condition)}.
 For every $t\in[0,T]$, $u\in\mathbb{R}^d$, and $\mu \in \mathscr{P}_{\mathcal{V}}$,
	\begin{equation*}
		\mathcal{L}_{t,\mu}\mathcal{V}(u)
		\lesssim_T 1+\mathcal{V}(u)+\mu(\mathcal{V}).
	\end{equation*}
	\end{assumption}

%
%

The main results of this subsection are the weak and strong solvability.
\begin{theore}\label{finite-th1}
	Suppose that {\rm(\textbf{C})}, {\rm(\textbf{B}$_{\mathrm{loc}}$)}, and  {\rm\textbf{Assumption \ref{a3}}} hold. If $X_0\sim\mu_0\in \mathscr{P}_{\mathcal{V}}$, then the following assertions hold:

\vspace{1mm}
\noindent(i) Eq.~(\ref{finite-eq}) has a weak solution $(\Omega, \mathscr{F}, \{\mathscr{F}_t\}_{t \geq 0}, \mathbf{P}; X, W)$. Moreover,  we have
	\begin{equation}\label{finite-esti}
		\sup_{t\in[0,T]}\mathbf{E} \mathcal{V}(X_t)<\infty;
	\end{equation}

\vspace{1mm}
\noindent(ii)
If, in addition, the following condition holds
\begin{assumption}\label{a4}{\rm(Local Lipschitz in  state)}.
	For every $t\in[0,T]$, $u,v \in \mathbb{R}^d$, and $\mu \in \mathscr{P}_{\mathcal{V}}$,
	\begin{equation*}
		|b(t, u, \mu)-b(t,v,\mu)|^2+\|\sigma(t, u,\mu)-\sigma(t, v,\mu)\|^2\lesssim (1+\mathcal{V}(u)+\mathcal{V}(v)+\mu(\mathcal{V}))|u-v|^2,
	\end{equation*}
	\end{assumption}
then
 Eq.~(\ref{finite-eq}) has a strong solution.
\end{theore}

\begin{remar}
To the best of our knowledge, this global existence result is new under the stated assumptions. In particular, in contrast to earlier results such as \cite{HSS,HLL26}, no global growth condition on the coefficients is required.
\end{remar}

\subsection{Strong and weak well-posedness}
We next establish well-posedness of  Eq.~(\ref{finite-eq}) under two different structural regimes.

\subsubsection{The decoupled local Lipschitz regime}
Suppose that there exists $\kappa\geq 1$ such that
\begin{equation}\label{ass3}
|u|^{2\kappa}\lesssim 1+\mathcal{V}(u),~u\in\mathbb{R}^d.
\end{equation}	

\begin{assumption}\label{a5}{\rm(Decoupled local Lipschitz)}.
For every $t\in[0,T]$, $u,v \in \mathbb{R}^d$, and $\mu,\nu \in \mathscr{P}_{\mathcal{V}}\cap\mathscr{P}_{2\kappa}(\mathbb{R}^d)$,
\begin{eqnarray*}
		\!\!\!\!\!\!\!\!&&|b(t, u, \mu)-b(t,v,\nu)|^{2\kappa}+\|\sigma(t, u,\mu)-\sigma(t, v,\nu)\|^{2\kappa}
\\
\lesssim\!\!\!\!\!\!\!\!&&
 (1+\mu(\mathcal{V})+\nu(\mathcal{V}))|u-v|^{2\kappa}+(1+\mathcal{V}(u)+\mathcal{V}(v)+\mu(\mathcal{V})+\nu(\mathcal{V}))\mathcal{W}_{2\kappa}^{2\kappa}(\mu,\nu).
	\end{eqnarray*}
\end{assumption}

\begin{theore}\label{finite-th2}
	Suppose that (\ref{ass3}), {\rm\textbf{Assumption \ref{a5}}}, and all assumptions in Theorem \ref{finite-th1} (i) hold. If $X_0\sim\mu_0\in \mathscr{P}_{\mathcal{V}}$, then Eq.~(\ref{finite-eq}) has a unique  strong and weak solution.
\end{theore}


\begin{remar}
Under (\ref{ass3}), {\rm\textbf{Assumption \ref{a5}}} implies {\rm\textbf{Assumption \ref{a4}}}. The key feature of {\rm\textbf{Assumption \ref{a5}}} is that the Lipschitz constant in the state variable depends only on the corresponding measures and is independent of the states themselves. We therefore refer to it as a decoupled local Lipschitz condition.
\end{remar}

\subsubsection{The fully local Lipschitz regime}

In this subsection, we consider the case that $\sigma$ is independent of the measure and that the drift admits the factorization, i.e.,
\begin{equation}\label{ass4}
\sigma(t,u,\mu)=\sigma(t,u),\quad b(t,u,\mu)=\sigma(t,u)f(t,u,\mu).
\end{equation}

Recall the constant $\kappa$ defined in (\ref{ass3}). We impose the following assumption.
\begin{assumption}\label{a6}{\rm(Fully local Lipschitz)}.
	For every $t\in[0,T]$, $u,v \in \mathbb{R}^d$, and $\mu,\nu \in \mathscr{P}_{\mathcal{V}}\cap\mathscr{P}_\kappa(\mathbb{R}^d)$,
	\begin{eqnarray*}
		\!\!\!\!\!\!\!\!&&|f(t, u, \mu)-f(t,v,\nu)|^2
\\
\lesssim\!\!\!\!\!\!\!\!&&(1+\mathcal{V}(u)+\mathcal{V}(v)+\mu(\mathcal{V})+\nu(\mathcal{V}))|u-v|^2
\\
\!\!\!\!\!\!\!\!&&+ (1+(\mathcal{V}(u))^{\frac{1}{2}}+(\mathcal{V}(v))^{\frac{1}{2}}+\mu(\mathcal{V})+\nu(\mathcal{V}))\mathcal{D}_{\kappa}^2(\mu,\nu)
	\end{eqnarray*}
and
$$\|\sigma(t, u)-\sigma(t,v)\|^2\leq (1+\mathcal{V}(u)+\mathcal{V}(v))|u-v|^2.$$
\end{assumption}

\begin{assumption}\label{a7}{\rm(Growth)}.
For every $t\in[0,T]$, $u \in \mathbb{R}^d$, and $\mu \in \mathscr{P}_{\mathcal{V}}$,
\begin{equation*}
		|f(t, u, \mu)|^2\lesssim 1+(\mathcal{V}(u))^{\frac{1}{2}}+\mu(\mathcal{V}),
	\end{equation*}
\begin{equation*}
\text{tr}\big(a(t,u)D^2\mathcal{V}(u)\big)\lesssim 1+\mathcal{V}(u).
\end{equation*}
\end{assumption}

\begin{theore}\label{finite-th5}
Suppose that (\ref{ass3}), (\ref{ass4}), {\rm\textbf{Assumption \ref{a6}}}, {\rm\textbf{Assumption \ref{a7}}}, and all assumptions in Theorem \ref{finite-th1} (ii) hold. If $X_0\sim\mu_0\in \mathscr{P}_{\mathcal{V}}$, then Eq.~(\ref{finite-eq}) has a unique  strong and weak solution.
\end{theore}

\begin{remar}
Theorems \ref{finite-th2} and \ref{finite-th5} establish uniqueness under two distinct structural conditions on the local dependence of the coefficients on the state and the law. In the decoupled regime, the Lipschitz constant in the state variable depends only on the corresponding laws. In the fully local regime, state-dependent Lipschitz constants are allowed under the factorization $b=\sigma f$ and measure-independent diffusion.  Moreover, the polynomially weighted Lipschitz distance controls the dependence on the law  in this case.
In particular, for an equation with additive noise,
$$dX_t=b(t,X_t,\mathscr{L}_{X_t})dt+\sigma dW_t,$$
where $\sigma$ is a constant invertible matrix, {\rm\textbf{Assumption \ref{a6}}} can be formulated directly as the corresponding condition on $b$. See Section \ref{secapp} for concrete applications of these two types of local Lipschitz conditions.
\end{remar}
\begin{remar}
Although $\mathcal{D}_p$ metrizes the same topology as $\mathcal{W}_p$, this topological equivalence does not imply equivalence of Lipschitz assumptions formulated using the two distances.
\end{remar}

\subsection{Nonlinear Fokker--Planck equations}
We finally consider the  nonlinear Fokker--Planck equation associated with McKean--Vlasov SDE (\ref{finite-eq}),
\begin{equation}\label{fp1}
\partial_t\mu_t=-\text{div}\big(b(t,x,\mu_t)\mu_t\big)+\frac{1}{2}\sum_{i,j=1}^d \partial_{ij}\big(a_{ij}(t,x,\mu_t)\mu_t\big).
\end{equation}

\begin{definitio}(Measure-valued solution)\label{def1}
A curve $\mu:[0,\infty)\to\mathscr{P}(\mathbb{R}^d)$ is called a measure-valued solution to the nonlinear Fokker--Planck equation (\ref{fp1}) if

\vspace{1mm}
\noindent(i) $t\mapsto \mu_t$ is weakly continuous;

\vspace{1mm}
\noindent(ii) for every $\phi\in C_c^{\infty}(\mathbb{R}^d)$ and $t\geq 0$,
$$\int_{\mathbb{R}^d}\phi(x)\mu_t(dx)=\int_{\mathbb{R}^d}\phi(x)\mu_0(dx)+\int_0^t\int_{\mathbb{R}^d}\mathcal{L}_{s,\mu}\phi(x)\mu_s(dx)ds. $$
\end{definitio}

We introduce the notions of local and maximal measure-valued solutions.
\begin{definitio}\label{de5}
%
(i) (Local $\mathscr{P}_{\mathcal{V}}$-measure-valued solution). A curve $(\mu_t)_{t\in[0,T^*)}$ is called a local $\mathscr{P}_{\mathcal{V}}$-measure-valued solution to Eq.~(\ref{fp1}) with lifetime $T^*$, if $T^*\in (0,\infty]$  and, for any $T<T^*$, the restriction $\mu|_{[0,T]}$ satisfies the conditions (i) and (ii) in Definition \ref{def1}, together with
\begin{equation}\label{esfokker}
\sup_{t\in[0,T]}\mu_t(\mathcal{V})<\infty.
\end{equation}

\vspace{1mm}
(ii) (Maximal $\mathscr{P}_{\mathcal{V}}$-measure-valued solution). A local $\mathscr{P}_{\mathcal{V}}$-measure-valued solution with lifetime $T^*$ is called a maximal $\mathscr{P}_{\mathcal{V}}$-measure-valued solution if, whenever $T^*<\infty$,
\begin{equation}\label{criterion2}
\limsup_{t\nearrow T^*}\mu_t(\mathcal{V})=\infty.
\end{equation}
\end{definitio}

The first result in this subsection gives the local existence of measure-valued solutions and the finite-time singularity to the nonlinear Fokker--Planck equation (\ref{fp1}).
\begin{corollar}\label{finite-th3}
Suppose that {\rm\textbf{Assumption \ref{a1}}} holds.  Let $\mu_0\in\mathscr{P}_{\mathcal{V}}$.

\vspace{1mm}
(i) There exists a maximal $\mathscr{P}_{\mathcal{V}}$-measure-valued solution $\mu$ to Eq.~(\ref{fp1}).
Moreover, if $X$ is a maximal $\mathscr{P}_{\mathcal{V}}$-weak solution to  McKean--Vlasov SDE (\ref{finite-eq}) and $\mu_t:=\mathscr{L}_{X_t}$, then $\mu$ is a maximal $\mathscr{P}_{\mathcal{V}}$-measure-valued solution to Eq.~(\ref{fp1}).

\vspace{1mm}
 (ii)  If, in addition, {\rm\textbf{Assumption \ref{a2}}} holds. Suppose that  $m_0=\mu_0(\mathcal{V})>R_0.$
Then every maximal $\mathscr{P}_{\mathcal{V}}$-measure-valued solution $\mu$ induced by a maximal $\mathscr{P}_{\mathcal{V}}$-weak solution (in particular, the one in (i)) has finite lifetime $T^*$ and satisfies
\begin{equation*}
\begin{cases}
\!\!\!\!&\Big[\frac{k_{+}}{\Lambda}\Big(e^{\beta \Lambda (T^*-t)}-1\Big)\Big]^{-\frac{1}{\beta}}\leq \mu_t(\mathcal{V}) \leq  [\alpha k_{-}(T^*-t)]^{-\frac{1}{\alpha}},\quad \text{if}~~\Lambda>0, \\
\!\!\!\!&  [\beta k_{+}(T^*-t)]^{-\frac{1}{\beta}}\leq \mu_t(\mathcal{V}) \leq  [\alpha k_{-}(T^*-t)]^{-\frac{1}{\alpha}},\quad \text{if}~~\Lambda=0,
\end{cases}
\end{equation*}
where  $\Lambda=\lambda+\frac{\delta_{+}}{m_0}$. Moreover,
 the maximal lifetime $T^*$ satisfies the
two-sided estimates (\ref{eq:main-conclusion}).
\end{corollar}

For the well-posedness of the nonlinear Fokker--Planck equation, we impose
the following additional growth condition on the diffusion
coefficient.

\begin{assumption}\label{a8}{\rm(Growth)}.
For every $t\in[0,T]$, $u \in \mathbb{R}^d$, and $\mu \in \mathscr{P}_{\mathcal{V}}$,
	\begin{equation*}
\|\sigma(t, u, \mu)\|^2\lesssim 1+\mathcal{V}(u)+\mu(\mathcal{V}).
	\end{equation*}
\end{assumption}

%
%

We finally state the well-posedness of the nonlinear Fokker--Planck equation.
\begin{corollar}\label{finite-th4}
Suppose that {\rm\textbf{Assumption \ref{a8}}} holds and that all assumptions of either  Theorem \ref{finite-th2} or Theorem \ref{finite-th5} hold. If the initial data $\mu_0\in\mathscr{P}_{\mathcal{V}}$, then Eq.~(\ref{fp1}) is well-posed in the class of measure-valued solutions satisfying
\begin{equation}\label{es44}
\sup_{t\in[0,T]}\mu_t(\mathcal{V})<\infty.
\end{equation}
\end{corollar}

\begin{remar}
The Lyapunov moment class provides a consistent notion of maximality for the McKean–Vlasov SDE and its associated nonlinear Fokker–Planck equation. For a maximal weak solution $X$,  the corresponding maximal measure-valued solution $\mu$ inherits the same lifetime and moment blow-up estimates. The resulting singularity is formulated entirely in terms of probability measures and does not require the existence of a density.
\end{remar}

\section{Applications/examples}\label{secapp}
In this section, we consider three examples arising in machine learning, more precisely, the generalized Stein variational gradient descent with transition, the ensemble Kalman sampler, and the consensus-based optimization.

\subsection{Generalized Stein variational gradient descent with transition}\label{sec8.1}
SVGD is a deterministic particle method for approximating a target density proportional to $\pi\propto e^{-U}$. Liu \cite{L17} and Liu and Wang \cite{LW1,LW2} construct the particle updates
by choosing a direction of steepest decrease of the Kullback-Leibler divergence.
For a symmetric scalar kernel
$\Phi$, the SVGD velocity at $x$ for a particle law $\mu$ has the form
\[
  \int_{\mathbb{R}^d}
  \bigl[\nabla_y\Phi(x,y)-\Phi(x,y)\nabla U(y)\bigr]\mu(d y).
\]
For Gaussian targets, bilinear kernels allow the interaction to be expressed in terms of
low-order moments. This structure underlies the moment-matching analysis in \cite{LW2}.

We take the bilinear kernel $\Phi(x,y)=x\cdot y$ and the quadratic
potential $U(y)=\tfrac12|y|^2$.
To examine how the interaction affects the lifetime of the dynamics,
we consider the following general systems that include additive
noise. Specifically,  for $\lambda_0,\lambda_1,\sigma\in\mathbb{R}$, consider
\begin{equation}\label{es46}
dX_t=\Big(\lambda_0 X_t+\lambda_1 \int_{\mathbb{R}^d}[\Phi(X_t,y)\nabla U(y)]\mathscr{L}_{X_t}(dy)\Big)dt+\sigma dW_t,
\end{equation}
where $X_t\in \mathbb{R}^d$,  $(W_t)_{t\geq 0}$ is a standard $d$-dimensional Brownian motion.
If $\sigma=0$ and $\lambda_0=-\lambda_1>0$, this is the
continuous-time mean-field SVGD dynamics. The sign change of coefficients
motivates the comparison between  moment blow-up and
global solvability.

The associated nonlinear Fokker-Planck equation is given by
\begin{equation}\label{es47}
\partial_t\mu_t=\frac{\sigma^2}{2}\Delta \mu_t-\text{div}\Big(\Big(\lambda_0 x+\lambda_1 \int_{\mathbb{R}^d}[\Phi(x,y)\nabla U(y)]\mu_t(dy)\Big)\mu_t\Big).
\end{equation}

In this work, by introducing the notion of  maximal solutions, we can obtain the local existence of (\ref{es46}) and (\ref{es47})  for all $\lambda_0,\lambda_1,\sigma\in \mathbb{R}$ and the finite-time singularity and global well-posedness for distinct regimes.
\begin{propositio}\label{finite-th7}
If  $X_0\sim\mu_0\in \mathscr{P}_{4}(\mathbb{R}^d)$,
then  Eq.~(\ref{es46}) (resp.~Eq.~(\ref{es47})) has a maximal $\mathscr{P}_{4}(\mathbb{R}^d)$-weak (resp.~measure-valued) solution.

Furthermore,  we have the following results:

\noindent{\rm\textbf{Case 1}} ($\lambda_1>0,\sigma=0,\lambda_0=0$). If
$m_0:=\mathcal{M}_2(\mu_0)>0$,
then the maximal weak (resp.~measure-valued) solution of Eq.~(\ref{es46}) (resp.~Eq.~(\ref{es47})) satisfies the sharp blow-up rate
$$ \mathcal{M}_2(\mu_t)\asymp (T^*-t)^{-1}\quad\text{as}~~t\nearrow T^*.   $$
The maximal lifetime $T^*$ satisfies the optimal two-sided estimate
$$\frac{1}{2\lambda_1m_0}\leq T^*\leq \frac{d}{2\lambda_1 m_0};$$

\noindent{\rm\textbf{Case 2}} ($\lambda_1>0,\sigma=0,\lambda_0>0$). If $m_0>0$, then
$$ \mathcal{M}_2(\mu_t)\asymp (T^*-t)^{-1}\quad\text{as}~~t\nearrow T^*.   $$
and
$$\frac{1}{2\lambda_0}
    \log\Big(1+\frac{\lambda_0}{\lambda_1m_0}\Big)\leq T^*\leq\frac{d}{2\lambda_1m_0};$$

\noindent{\rm\textbf{Case 3}} ($\lambda_1>0,\sigma\neq0,\lambda_0=0$). If $m_0>0$, then
$$ \mathcal{M}_2(\mu_t)\asymp (T^*-t)^{-1}\quad\text{as}~~t\nearrow T^*.   $$
and
$$\frac{m_0}{\sigma^2d}
    \log\Big(1+\frac{\sigma^2d}{2\lambda_1m_0^{2}}\Big)\leq T^*\leq\int_{m_0}^\infty
\frac{dx}{\frac{2\lambda_1}{d}x^{2}+\sigma^2d};$$

\noindent{\rm\textbf{Case 4}} ($\lambda_1>0,\sigma\neq0,\lambda_0>0$). If $m_0>0$, set $\Lambda_0:=2\lambda_0+\frac{\sigma^2 d}{m_0}$, then
$$ \mathcal{M}_2(\mu_t)\asymp (T^*-t)^{-1}\quad\text{as}~~t\nearrow T^*.   $$
and
$$\frac{1}{\Lambda_0}
    \log\Big(1+\frac{\Lambda_0}{2\lambda_1m_0}\Big)\leq T^*\leq\int_{m_0}^\infty
\frac{dx}{\frac{2\lambda_1}{d}x^{2}+\sigma^2d};$$

\noindent{\rm\textbf{Case 5}} ($\lambda_1\leq0$).  Eq.~(\ref{es46}) (resp.~Eq.~(\ref{es47})) has a unique  strong (resp.~measure-valued) solution,  with
$$ \sup_{t\in[0,T]}\mathcal{M}_4(\mu_t)<\infty.$$
\end{propositio}

\begin{proof}
The existence of maximal $\mathscr{P}_{4}(\mathbb{R}^d)$-weak (resp.~measure-valued) solutions to Eq.~(\ref{es46}) (resp.~Eq.~(\ref{es47})) is a direct consequence of Theorem \ref{finite-th0} and Corollary \ref{finite-th3} by taking $\mathcal{V}(u):=|u|^4$.

We claim that this
maximal $\mathscr{P}_{4}(\mathbb{R}^d)$-weak (resp.~measure-valued) solution  is also a maximal $\mathscr{P}_{2}(\mathbb{R}^d)$-weak (resp.~measure-valued) solution to Eq.~(\ref{es46}) (resp.~Eq.~(\ref{es47})). Indeed, it is clear that a
local $\mathscr{P}_{4}(\mathbb{R}^d)$-weak solution to Eq.~(\ref{es46}) is also a  local $\mathscr{P}_{2}(\mathbb{R}^d)$-weak solution. If the lifetime $T^*<\infty$,   suppose  that
$$\limsup_{t\nearrow T^*}\mathcal{M}_2(\mu_t)<\infty,\quad \mu_t=\mathscr{L}_{X_t}.$$
Set
$$L:=\limsup_{t\nearrow T^*}\mathcal{M}_2(\mu_t).$$
Then there exists $t_0<T^*$ such that
$$\mathcal{M}_2(\mu_s)\leq L+1,\quad s\in(t_0,T^*).$$
By the definition of local $\mathscr{P}_{2}(\mathbb{R}^d)$-weak solution, we take
\[
R:=\max\Big\{\sup_{0\le s\le t_0}\mathcal{M}_2(\mu_s),L+1\Big\}<\infty.
\]
Now, applying It\^{o}'s formula to $\mathcal{V}(X_t)=|X_t|^4$, $t<T^*$, and taking expectation, we have
\[
\frac{d\mathcal{M}_4(\mu_t)}{dt}\le
4(\lambda_0^++\lambda_1^+R)\mathcal{M}_4(\mu_t)
+2(d+2)\sigma^2R,
\qquad \lambda_i^+=\max\{\lambda_i,0\}.
\]
By Gronwall's inequality and the arbitrariness of $t<T^*$, we derive
$$\sup_{t<T^*}\mathcal{M}_4(\mu_t)<\infty,$$
which contradicts the definition of maximal $\mathscr{P}_{4}(\mathbb{R}^d)$-weak solution. Thus, the claim follows.

Consequently, the blow-up results in {\rm\textbf{Case 1}}-{\rm\textbf{Case 4}} follow directly from  Theorems  \ref{finite-ths} and Corollaries \ref{finite-th6} and \ref{finite-th3} by taking $\mathcal{V}(u):=|u|^2$. Here, we only consider {\rm\textbf{Case 1}}  and check  the condition {\rm(\textbf{L}$_{\mathrm{its}}$)} in {\rm\textbf{Assumption \ref{a2}}}  for the reader's understanding.

First, set
$$ b(u,\mu):=\lambda_1 \int_{\mathbb{R}^d}[\Phi(u,x)\nabla U(x)]\mu(dx).$$
Take $S_\mu:=\int_{\mathbb R^d}xx^{*}\mu(dx)$, then
\[
b(u,\mu)=\lambda_1 S_\mu u.
\]

In this case, $\sigma=0$. It follows that
$$\int_{\mathbb{R}^d}\mathcal{L}_{\mu}\mathcal{V}(u)\mu(du)=
2\lambda_1\int_{\mathbb{R}^d} [u^{*}S_\mu u]\mu(du)
=2\lambda_1\text{Tr}(S_\mu^2).  $$
Then we deduce from Cauchy--Schwarz's  inequality that
\[
\frac{2\lambda_1}{d}\bigl(\mu(\mathcal V)\bigr)^2
\le \int_{\mathbb{R}^d}\mathcal L_{\mu}\mathcal V(u)\,\mu(du)
\le 2\lambda_1\bigl(\mu(\mathcal V)\bigr)^2.
\]
Consequently, the condition {\rm(\textbf{L}$_{\mathrm{its}}$)} in {\rm\textbf{Assumption \ref{a2}}} holds.

\vspace{1mm}
As for {\rm\textbf{Case 5}}, we apply the results in Theorem \ref{finite-th2} and  Corollary  \ref{finite-th4}.  We only focus on verifying {\rm\textbf{Assumption \ref{a5}}}.  Take $\kappa:=2$ in {\rm\textbf{Assumption \ref{a5}}} and
$$ b(u,\mu):=\lambda_0 u+\lambda_1 \int_{\mathbb{R}^d}[\Phi(u,x)\nabla U(x)]\mu(dx).$$
For any coupling $\pi\in \mathcal{C}(\mu,\nu)$, we have
\begin{eqnarray*}
		\!\!\!\!\!\!\!\!&&|b(u, \mu)-b(v,\nu)|^{2}
\\
\lesssim \!\!\!\!\!\!\!\!&&
 |u-v|^2+\int_{\mathbb{R}^d}|\Phi(u,x)\nabla U(x)-\Phi(v,x)\nabla U(x)|^2\mu(dx)
 \\
\!\!\!\!\!\!\!\!&&
 +\Big(\int_{\mathbb{R}^d}|\Phi(v,x)\nabla U(x)-\Phi(v,y)\nabla U(y)|\pi(dx,dy)\Big)^2
 \\
\lesssim \!\!\!\!\!\!\!\!&&
 |u-v|^2+|u-v|^2\int_{\mathbb{R}^d}|x|^4\mu(dx)
 +|v|^2\Big(\int_{\mathbb{R}^d}(|x|+|y|)|x-y|\pi(dx,dy)\Big)^2.
 \end{eqnarray*}
 By H\"{o}lder's inequality and taking infimum over the coupling $\pi$, it follows that
 \begin{eqnarray*}
 |b(u, \mu)-b(v,\nu)|^{2}
\lesssim
 (1+\mu(\mathcal{V}))|u-v|^{2}+(1+\mathcal{V}(v)+\mu(\mathcal{V})+\nu(\mathcal{V}))\mathcal{W}_{2}^{2}(\mu,\nu).
	\end{eqnarray*}
Thus, we conclude that {\rm\textbf{Assumption \ref{a5}}} holds.
\end{proof}
\begin{remar}\label{rem8.1}
(i) To the best of our knowledge, this is the first study of local
solvability and  blow-up for the mean-field model~\eqref{es46}
and its associated nonlinear Fokker--Planck equation~\eqref{es47}.

\vspace{1mm}
(ii) We point out that the upper bound on the maximal
lifetime $T^*$ in Case~3 is strictly smaller than the lower bound
in Case~1 when $d=1$. This comparison suggests that additive noise can accelerate
blow-up in the mean-field model. Figure~\ref{fig:blowup-cases-1-4} also
illustrates this effect by comparing the second-moment trajectories in
the two cases when $d=3$.
 By contrast, in the classical SDE scenario, Herzog and Mattingly~\cite{HM15} showed that  a  polynomial
ODE of the form
$$\dot{z}=a_{n+1}z^{n+1}+a_{n}z^{n}+\cdots+a_0$$
  can be stabilized
by the addition of additive Brownian noise.

\par\smallskip
\noindent\begin{minipage}{\linewidth}
  \centering
  \captionsetup{type=figure,font=small,skip=5pt,margin=.06\linewidth}
  \includegraphics[width=.78\linewidth,keepaspectratio]{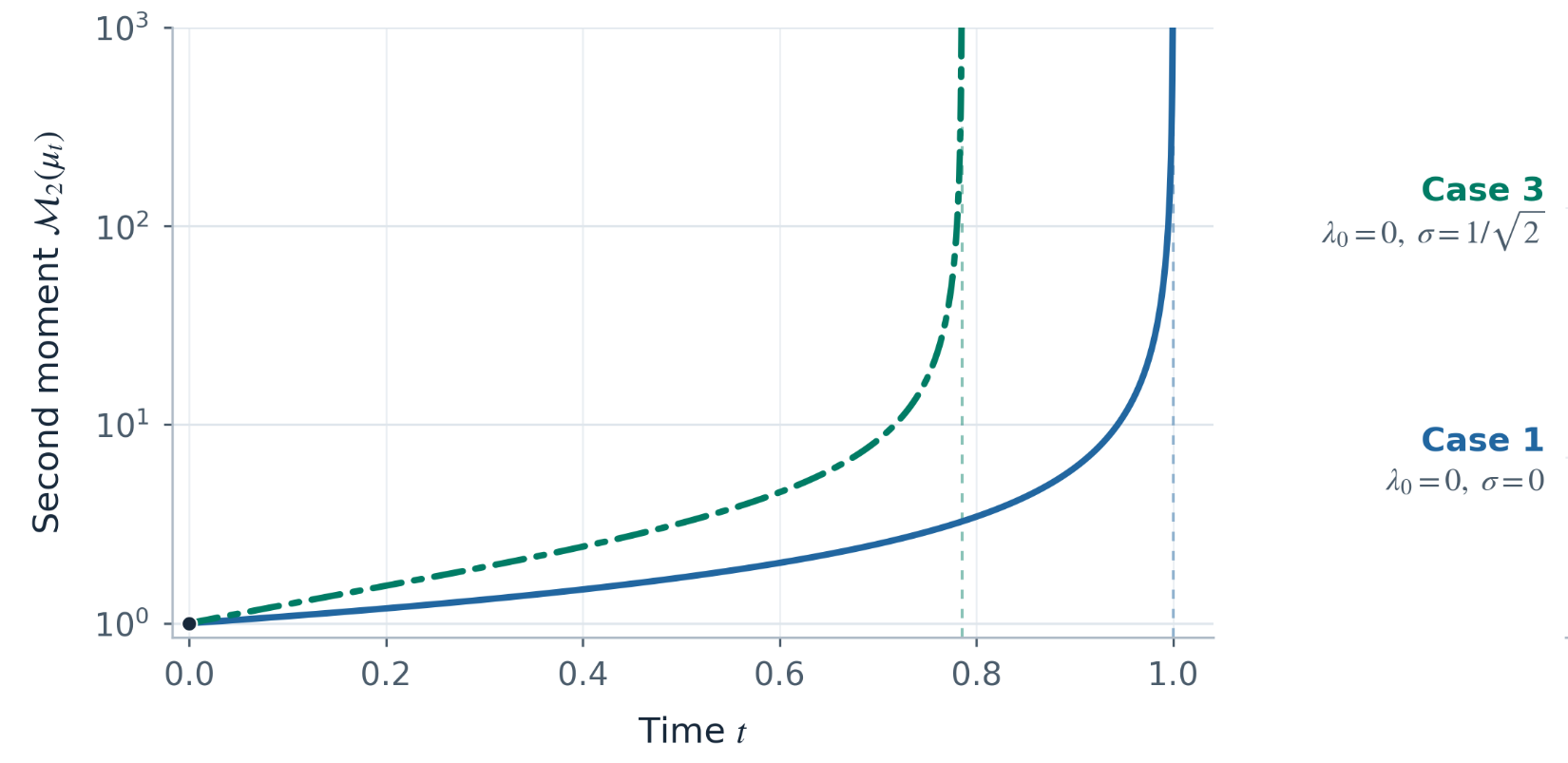}
  \caption{We use $d=3$,
    $\lambda_1=1$, and $\mu_0=\mathcal{N}(0,\operatorname{diag}(1/2,1/3,1/6))$.
    }
  \label{fig:blowup-cases-1-4}
\end{minipage}
\par
\end{remar}

\begin{remar}
The blow-up cases above are stated for $\lambda_0\ge0$. When $\lambda_0<0$, there is a damping mechanism in the coefficients, and the nonnegativity in  {\rm($\textbf{L}^{+}_{\mathrm{loc}}$)} requires a separate verification.
\end{remar}

Recently, Zhang et al.~\cite{ZZCC} introduced stochastic particle-optimization sampling by
adding Brownian noise to the particle updates. The noise is designed to mitigate particle
collapse, which can occur in deterministic SVGD under some conditions.

Motivated
by that construction, we consider an additive-noise driven mean-field model with a bilinear kernel as well as a quadratic type potential. It provides an example for
 the applicability of  Theorem \ref{finite-th5}. Specifically, we study the stochastic SVGD with the form of
\begin{equation}\label{eks1}
dX_t=\Big(-\nabla U(X_t)+ X_t- \int_{\mathbb{R}^d}[\Phi(X_t,y)\nabla U(y)]\mathscr{L}_{X_t}(dy)\Big)dt+ \sqrt{2}dW_t,
\end{equation}
where  the potentials $\Phi,U$ are given by
$$\Phi(x,y):=x\cdot y,\quad U(y):=\frac{1}{2}|y|^2+\frac{1}{4}(1-\cos|y|^2).$$

\begin{propositio}\label{finite-th10}
If  $X_0\sim\mu_0\in \mathscr{P}_{8}(\mathbb{R}^d)$,
then Eq.~(\ref{eks1})   has a unique  solution.

\end{propositio}

\begin{proof}
We only verify the  fully local Lipschitz condition  in Theorem \ref{finite-th5}.
Set $\kappa:=4$  and
$$\mathcal{V}(u):=|u|^8,\quad b(u,\mu):=-\nabla U(u)+ u- \int_{\mathbb{R}^d}[\Phi(u,x)\nabla U(x)]\mu(dx).$$
It follows that
 $$b(u,\mu)=-\frac{1}{2}u\sin|u|^2-S_{\mu}u,$$
where
$$ S_{\mu}:=\int_{\mathbb{R}^d}H(x)\mu(dx),\quad H(x):=(1+\frac{1}{2}\sin|x|^2)xx^*.$$
We note that
$$\|H(x)-H(y)\|\lesssim (1+|x|^3+|y|^3)|x-y|.$$
Thus, $$\|S_{\mu}-S_{\nu}\|\lesssim \mathcal{D}_4(\mu,\nu).$$

Then we have
\begin{eqnarray*}
		\!\!\!\!\!\!\!\!&&|b(u, \mu)-b(v,\nu)|^{2}
  \\
\lesssim \!\!\!\!\!\!\!\!&&
 (1+\mathcal{V}(u)+\mathcal{V}(v)+\mu(\mathcal{V}))|u-v|^2
 +(\mathcal{V}(v))^{\frac{1}{2}}\mathcal{D}_4^2(\mu,\nu).
 \end{eqnarray*}
The diffusion is the identity, so the drift factorization holds with $f=b/\sqrt{2}$ in {\rm\textbf{Assumption \ref{a6}}}.
\end{proof}

\subsection{Ensemble Kalman sampler}
Ensemble Kalman methods were adapted to inverse problems to obtain estimates using
forward-model evaluations and the empirical covariances of an ensemble \cite{ILS13}.   Garbuno-Inigo et al.~\cite{GH20} developed the
ensemble Kalman sampler from a system of overdamped Langevin diffusions preconditioned
by a common empirical covariance. Recently, Vaes~\cite{V24} proved
quantitative propagation of chaos for the ensemble Langevin
dynamics.

In the mean-field equation, the empirical covariance is replaced by the covariance of the
current law. It preconditions the gradient drift and determines the covariance of the noise,
so both parts of the dynamics adapt to the spread of the ensemble. For $\mu\in\mathscr P_2(\mathbb{R}^d)$,
write
   $$m(\mu):=\int_{\mathbb{R}^d} x\mu(dx),~\quad {\rm{Cov}}(\mu):=\int_{\mathbb{R}^d} (x-m(\mu))\otimes (x-m(\mu)) \mu(dx).$$
The resulting McKean--Vlasov SDE is
 \begin{equation}\label{eks}
 d X_t = -{\rm{Cov}}(\mathscr{L}_{X_t})\nabla U(X_t) d t+\sqrt{2{\rm{Cov}}(\mathscr{L}_{X_t})}d W_t.
 \end{equation}
 Its   nonlinear Fokker-Planck equation  is given by
\begin{equation}\label{eksnfp}
\partial_t\mu_t= {\rm{Cov}}(\mu_t) : D^2\mu_t+\text{div}\big({\rm{Cov}}(\mu_t)\nabla U(x)\mu_t\big).
\end{equation}

\begin{propositio}\label{finite-th8}
Suppose that $\nabla U$ is Lipschitz continuous and that $\langle \nabla U(u), u\rangle \geq 0$ for all $u\in\mathbb{R}^d$. If  $X_0\sim\mu_0\in \mathscr{P}_{4}(\mathbb{R}^d)$,
then Eq.~(\ref{eks}) and Eq.~(\ref{eksnfp})  have a unique  solution in the corresponding class.

\end{propositio}

\begin{proof}
We verify the decoupled Lipschitz estimate in Theorem \ref{finite-th2}. Let
$$\mathcal{V}(u):=|u|^4,\quad b(u,\mu):=- {\rm{Cov}}(\mu)\nabla U(u),\quad \sigma(u,\mu):=\sqrt{2{\rm{Cov}}(\mu)}.$$
Thanks to \cite[Lemma 2]{V24}, we have
	\begin{align*}
		\big\|{\rm{Cov}}(\mu)-{\rm{Cov}(\nu)}\big\|\leq &\,\,2\big(m_2(\mu)+m_2(\nu)\big)\mathcal{W}_2(\mu,\nu), \\
		\big\|\sqrt{{\rm{Cov}}(\mu)}-\sqrt{{\rm{Cov}}(\nu)}\big\|\leq &\,\,\sqrt{2}\mathcal{W}_2(\mu,\nu).
	\end{align*}
Consequently, {\rm\textbf{Assumption \ref{a5}}} follows from these two estimates and the Lipschitz continuity of $\nabla U$.

\end{proof}

\subsection{Consensus-based optimization}
Consensus-based optimization (CBO) is a gradient-free approach to
global minimization. Pinnau et al.~\cite{PTTM} introduced a
first-order interacting particle system in which each particle moves
towards a weighted average that gives greater influence to particles
with lower objective values. Carrillo et al.~\cite{CCTT} analyzed the corresponding
mean-field equation and its concentration near global
minimizers (see also \cite{HST25}).

Let $\ell:\mathbb{R}^d\to\mathbb{R}$ be the objective function and let $\beta>0$.
Consider a  minimization problem
\begin{equation*}
	\min_{x\in\mathbb{R}^d} \ell(x).
\end{equation*}
Define
$$\omega_{\beta}^\ell(x)\coloneqq \exp (-\beta \ell(x)),\quad
  \eta_X:=\frac1N\sum_{i=1}^N\delta_{X^i},
  \quad X:=(X^1,\ldots,X^N)\in(\mathbb{R}^d)^N.$$
Roughly speaking, the weighted mean of the ensemble
\begin{equation*}
	{\rm{M}}_{\beta}^{\ell}(\eta_{X})\coloneqq \sum_{k=1}^N X^k \frac{\omega_{\beta}^{\ell}(X^k)}{\sum_{k=1}^N \omega_{\beta}^{\ell}(X^k)}\approx\text{argmin} \{\ell(X^k):k=1,\ldots N\}.
\end{equation*}
In other words, the particles will approximately meet at consensus points,   where the cost function $\ell$ attains the  minimum.

Consider the large $N$  limit of the interacting system for the consensus-based optimization, we study the following McKean--Vlasov dynamics
\begin{equation}\label{cbo}
		d X_t = -\big(X_t-{\rm{M}}_{\beta}^{\ell}(\mathscr{L}_{X_t})\big) d t+\sqrt{2}G\big(X_t, \mathscr{L}_{X_t}\big) d W_t,
\end{equation}
where the weighted mean ${\rm{M}}_{\beta}^{\ell}$ and the anisotropic diffusion $G$ are defined by
$${\rm{M}}_{\beta}^\ell(\mu)\coloneqq \frac{\int_{\mathbb{R}^d} x {\rm{e}}^{-\beta \ell(x)}\mu(dx)}{\int_{\mathbb{R}^d}  {\rm{e}}^{-\beta \ell(x)} \mu(dx)},\quad G(u,\mu):={\rm{diag}}(u-{\rm{M}}_{\beta}^{\ell}(\mu)).$$

With $\bar G=GG^*$, the associated nonlinear
Fokker--Planck equation is
\begin{equation}\label{cbonfp}
\partial_t\mu_t= \sum_{i,j=1}^d\partial_{x_i}\partial_{x_j}
       \bigl(\bar G_{ij}(x,\mu_t)\,\mu_t\bigr)+\text{div}\big((x-{\rm{M}}_{\beta}^{\ell}(\mu_t))\mu_t\big).
\end{equation}

\begin{propositio}\label{finite-th9}
Suppose that the objective function $\ell$ is Lipschitz continuous and that there are
constants $\underline\ell,\overline\ell\in\mathbb{R}$ such that
$\underline\ell\le\ell(x)\le\overline\ell$ for $x\in \mathbb{R}^d$.
 If  $X_0\sim\mu_0\in \mathscr{P}_{4}(\mathbb{R}^d)$,
then Eq.~(\ref{cbo}) and Eq.~(\ref{cbonfp})  have a unique  solution in the corresponding class.

\end{propositio}

\begin{proof}
We verify the decoupled Lipschitz estimate  in Theorem \ref{finite-th2}. Let
$$\mathcal{V}(u):=|u|^4,\quad b(u,\mu):=- (u-{\rm{M}}_{\beta}^\ell(\mu)),\quad \sigma(u,\mu):=\sqrt{2}G(u,\mu).$$
According to Lemma 3.2 in \cite{CCTT}, we have
$$|{\rm{M}}_{\beta}^{\ell}(\mu)-{\rm{M}}_{\beta}^{\ell}(\nu)|^2\lesssim (1+\mathcal{M}_4(\mu)+\mathcal{M}_4(\nu))\mathcal{W}_2^2(\mu,\nu), $$
which implies {\rm\textbf{Assumption \ref{a5}}}.
\end{proof}

\section{Proof of local weak solvability}

\subsection{Local existence on small time horizon}
Fix an interval
\[
I=[s,s+h]\subset[0,T],
\]
an initial law $\rho\in\mathscr{P}_{\mathcal{V}}$, and a weakly continuous
curve
\[
\nu:I\to \mathscr{P}_{\mathcal{V}}(R).
\]
Consider the frozen equation
\begin{equation}\label{eq:frozen}
dY_t=b(t,Y_t,\nu_t)\,dt
+\sigma(t,Y_t,\nu_t)\,dW_t,
\qquad
\mathscr{L}_{Y_s}=\rho.
\end{equation}

We have the following existence of weak solutions to Eq.~(\ref{eq:frozen}).
\begin{lemm}\label{lemfro}
Under {\rm\textbf{Assumption \ref{a1}}}, for every weakly continuous curve $\nu : I \to \mathscr{P}_{\mathcal{V}}(R)$,  the frozen equation (\ref{eq:frozen}) has a weak solution on interval $I$, and every weak solution satisfies
\begin{equation}\label{esfrozen1}
\mathbf{E}\big[1+\mathcal{V}(Y_t)\big]\leq (1+\rho(\mathcal{V}))e^{C_{T,R}(t-s)},\quad t\in I,
\end{equation}
where the constant $C_{T,R}$ is the same as in {\rm(\textbf{L}$_{\mathrm{loc}}$)}.
Furthermore, the family of laws of all such weak solutions over all weakly continuous curves $\nu : I \to \mathscr{P}_{\mathcal{V}}(R)$  is tight in $\mathscr{P}(C(I;\mathbb{R}^d))$.
\end{lemm}

\begin{proof}
The existence of weak solutions for each $\nu$  and the estimate (\ref{esfrozen1}) are proved in Appendix in Section \ref{appen} below. 
Since the constants $C_{T, R}$ in $(\mathbf{L}_{\mathrm{loc}})$ and $\gamma_{T, R, M}$ in $(\mathbf{B}_{\mathrm{loc}})$ are uniform over $\nu_t \in \mathscr{P}_{\mathcal{V}}(R)$, the tightness over all $\nu \in C(I; \mathscr{P}_{\mathcal{V}}(R))$ follows by the exact same  argument as in Lemma~\ref{tight}.
\end{proof}

\vspace{2mm}
Write $m_0:=\rho(\mathcal{V})$ and  choose $R>m_0$. If $h$ is small enough such that
\begin{equation}\label{esB}
\hat{N}:=(1+m_0)e^{C_{T,R}h}-1<R,
\end{equation}
then it follows from (\ref{esfrozen1}) that
\begin{equation}\label{esfrozen2}
\mathbf{E}\mathcal{V}(Y_t)\leq \hat{N},\quad t\in I.
\end{equation}

Now, we have the  weak existence for McKean--Vlasov SDE (\ref{finite-eq}).
\begin{lemm}\label{lem3}
Under {\rm\textbf{Assumption \ref{a1}}}, McKean--Vlasov SDE (\ref{finite-eq}) has a weak solution on interval $I$ with initial law $\rho$ such that
\begin{equation}\label{es29}
\sup_{t\in I}\mathbf{E}\mathcal{V}(X_t)\leq \hat{N}.
\end{equation}
\end{lemm}
\begin{proof}
For $\mathbb{P}\in\mathscr{P}(C(I;\mathbb{R}^d))$, we denote by $\mathbb{P}_t$ its marginal at time $t$. Then the proofs are divided into the following steps.

\vspace{1mm}
\noindent\textbf{Step 1} (Construction of a compact convex domain). Let $C(I; \mathscr{P}_{\mathcal{V}}(R))$ denote the set of all weakly continuous curves $\nu : I \to \mathscr{P}_{\mathcal{V}}(R)$, and define
\[
\mathcal{A} := \bigcup_{\nu \in C(I; \mathscr{P}_{\mathcal{V}}(R))} \Big\{ \mathscr{L}_Y : Y \text{ is a weak solution to frozen equation (\ref{eq:frozen}) with } \mathscr{L}_{Y_s} = \varrho \Big\}.
\]
In view of Lemma \ref{lemfro}, $\mathcal{A}$ is nonempty and tight, and every $\mathbb{P}\in\mathcal{A}$ satisfies
$$\mathbb{P}_s=\rho,~~\mathbb{P}_t(\mathcal{V})\leq \hat{N}\quad\text{for any}~t\in I.$$

Let
$$\hat{\mathcal{A}}:=\overline{\text{co}}(\mathcal{A}),$$
where the closure is taken in the weak topology on $\mathscr{P}(C(I;\mathbb{R}^d))$. Since $\mathcal{A}$ is tight, its convex hull is also tight, so Prokhorov's theorem implies that $\hat{\mathcal{A}}$ is compact.
Clearly, it is convex and nonempty.

Now, for every $\mathbb{P}\in \hat{\mathcal{A}}$, we can find a  sequence $\{\mathbb{P}^n\}\subset \text{co}(\mathcal{A})$
such that $\mathbb{P}^n\Rightarrow \mathbb{P}$. Then
$$\mathbb{P}_s=\rho,$$
 and by the weak semi-continuity we can infer that
\begin{equation}\label{es30}
\mathbb{P}_t(\mathcal{V})\leq \liminf_{n\to\infty}\mathbb{P}^n_t(\mathcal{V})\leq \hat{N}.
\end{equation}
Furthermore, the map $t\mapsto \mathbb{P}_t$ is weakly continuous for every $\mathbb{P}\in \hat{\mathcal{A}}$.

\vspace{1mm}
\noindent\textbf{Step 2} (Construction of a multi-valued map). For each $\mathbb{P}\in \hat{\mathcal{A}}$, define $\Theta(\mathbb{P})$ to be the set of all path laws $\mathbb{Q}$ satisfying the following frozen martingale problem  with initial law $\rho$
\begin{equation}\label{marp}
M_t^{\mathbb{P},\phi}:=\varphi(X_t)-\varphi(X_s)-\int_s^t\mathcal{L}_{r,\mathbb{P}_r}\varphi(X_r)dr,\quad \varphi\in C_c^{\infty}(\mathbb{R}^d).
\end{equation}

By (\ref{es30}) and Lemma \ref{lemfro}, $\Theta(\mathbb{P})$ is nonempty. Moreover,
$$\Theta(\mathbb{P})\subset\mathcal{A}\subset \hat{\mathcal{A}}. $$
We claim that the set $\Theta(\mathbb{P})$ is convex. Indeed, suppose that $\mathbb{Q}_1,\mathbb{Q}_2\in \Theta(\mathbb{P})$ and let $\vartheta\in[0,1]$. Define
$$\mathbb{Q}_{\vartheta}:=\vartheta\mathbb{Q}_1+(1-\vartheta)\mathbb{Q}_2.$$
It is straightforward that
$$(\mathbb{Q}_{\vartheta})_s=\vartheta(\mathbb{Q}_1)_s+(1-\vartheta)(\mathbb{Q}_2)_s=\rho.$$
Moreover, for each $s_0\in[s,t]$ and  bounded  continuous functional $\Phi$ on path space, we have
	\begin{eqnarray*}
		\!\!\!\!\!\!\!\!&&\quad \int \Big(\varphi(X_t)-\varphi(X_{s_0})-\int_{s_0}^t\mathcal{L}_{r,\mathbb{P}_r}\varphi(X_r)dr\Big)\Phi(X|_{[s,s_0]}) d\mathbb{Q}_{\vartheta}\nonumber\\
		\!\!\!\!\!\!\!\!&&= \vartheta\int \Big(\varphi(X_t)-\varphi(X_{s_0})-\int_{s_0}^t\mathcal{L}_{r,\mathbb{P}_r}\varphi(X_r)dr\Big)\Phi(X|_{[s,s_0]}) d\mathbb{Q}_1
\nonumber\\
		\!\!\!\!\!\!\!\!&&\quad+ (1-\vartheta)\int \Big(\varphi(X_t)-\varphi(X_{s_0})-\int_{s_0}^t\mathcal{L}_{r,\mathbb{P}_r}\varphi(X_r)dr\Big)\Phi(X|_{[s,s_0]}) d\mathbb{Q}_2
\nonumber\\
		\!\!\!\!\!\!\!\!&&=0.
	\end{eqnarray*}
Therefore,
$\mathbb{Q}_{\vartheta}\in \Theta(\mathbb{P})$. Hence, the claim follows.

\vspace{1mm}
\noindent\textbf{Step 3} (Closedness of the graph of $\Theta$ and fixed-point). Suppose that
$$\mathbb{P}^n\Rightarrow \mathbb{P},~~\mathbb{Q}^n\Rightarrow \mathbb{Q},~~\mathbb{Q}^n\in \Theta(\mathbb{P}^n).$$
It suffices to verify
\begin{equation}\label{es31}
\mathbb{Q}\in \Theta(\mathbb{P}).
\end{equation}

For every $t\in I$, it is clear that $\mathbb{P}^n_t\Rightarrow\mathbb{P}_t$. Moreover, applying Skorokhod representation theorem, there exist a probability space $(\tilde{\Omega},\tilde{\mathscr{F}},\tilde{\mathbf{P}})$ and $C(I;\mathbb{R}^d)$-valued random variables $(\tilde{X}^n)_{n\geq 1},\tilde{X}$  such that

\vspace{1mm}
(i) $\tilde{X}^n\sim \mathbb{Q}^n,~~\tilde{X}\sim \mathbb{Q};$

\vspace{1mm}
(ii)
\begin{equation}\label{con0}
\tilde{X}^n \xrightarrow{n\to \infty} \tilde{X}~~ \text{ in } C(I;\mathbb{R}^d) ~~\tilde{\mathbf{P}}\text{-a.s.};
\end{equation}

By {\rm(\textbf{C})} and (\ref{con0}), we obtain for every $t\in I$,
$$b(t,\tilde{X}^n_t,\mathbb{P}^n_t)\xrightarrow{n\to \infty}b(t,\tilde{X}_t,\mathbb{P}_t),~~\sigma(t,\tilde{X}^n_t,\mathbb{P}^n_t)\xrightarrow{n\to \infty}\sigma(t,\tilde{X}_t,\mathbb{P}_t)\quad\tilde{\mathbf{P}}\text{-a.s.}.$$
Therefore, for each $\varphi\in C_c^{\infty}(\mathbb{R}^d)$,
$$\mathcal{L}_{t,\mathbb{P}_t^n}\varphi(\tilde{X}_t^n)\xrightarrow{n\to \infty}\mathcal{L}_{t,\mathbb{P}_t}\varphi(\tilde{X}_t).$$
Due to $\varphi\in C_c^{\infty}(\mathbb{R}^d)$ and $\mathbb{P}^n\in\hat{\mathcal{A}}$, by  the assumption {\rm(\textbf{B}$_{\mathrm{loc}}$)} and using the dominated convergence theorem we can derive
\begin{equation}\label{con01}
\int_s^t \mathcal{L}_{r,\mathbb{P}_r^n}\varphi(\tilde{X}_r^n)dr\xrightarrow{n\to \infty}\int_s^t \mathcal{L}_{r,\mathbb{P}_r}\varphi(\tilde{X}_r)dr.
\end{equation}

Combining the convergence (\ref{con0}) and (\ref{con01}), we can deduce that $\mathbb{Q}$ satisfies the martingale problem (\ref{marp}). The claim (\ref{es31}) follows.
Consequently, the graph of $\Theta$ is closed.


Now, we view $\hat{\mathcal{A}}$ as a  nonempty compact
convex subset of the locally convex space of finite signed measures on $C(I;\mathbb{R}^d)$, endowed with the weak topology, and recall that $\Theta$ has closed graph and nonempty convex values.

The Kakutani--Fan--Glicksberg's fixed-point theorem (cf.~e.g.~Corollary 17.55 in \cite{AB06}) gives a point $\mathbb{P}\in \hat{\mathcal{A}}$ such that
$$\mathbb{P}\in  \Theta(\mathbb{P}).$$
Under $\mathbb{P}$, the coordinate process solves the  nonlinear martingale problem associated with McKean--Vlasov SDE (\ref{finite-eq})
\begin{equation}\label{marnon}
M_t^{\phi}:=\varphi(X_t)-\varphi(X_s)-\int_s^t\mathcal{L}_{r,\mathbb{P}_r}\varphi(X_r)dr,
\end{equation}
where $\varphi\in C_c^{\infty}(\mathbb{R}^d)$ and $t\in I$.
Then the martingale representation theorem yields a weak solution of McKean--Vlasov SDE (\ref{finite-eq}) on interval $I$ such that (\ref{es29}) holds. This completes the proof.
\end{proof}

\vspace{2mm}
Lemma \ref{lem3} gives local weak existence with time length $h$.  However, for the iterative construction, we need to ensure that the local extension has a uniformly positive length.

Recall  the Lyapunov constant  $C_{T,R}$  from assumption {\rm(\textbf{L}$_{\mathrm{loc}}$)}. For positive integers $h,r$, define
$$\hat{C}_{h,r}:=\max_{\substack{1\leq i\leq h\\ 1\leq j\leq r}}C_{i,j}.$$

\begin{remar}
We note that $\hat{C}_{h,r}$ is nondecreasing in both $h$ and $r$ and remains a valid Lyapunov constant whenever the time horizon is at most $h$ and the moment bound is at most $r$.
\end{remar}

Given $s\geq 0$ and an initial moment $m\geq 0$, define
$$\bar{h}(s):=\lfloor s \rfloor+2,\quad \bar{r}(m):=\lceil 2(1+m) \rceil,$$
and set
 \begin{equation}\label{es34}
\delta(s,m):=\min\Big\{1,\frac{\log(3/2)}{1+\hat{C}_{\bar{h}(s),\bar{r}(m)}}\Big\}.
\end{equation}
By the definition of $\bar{h}(s)$, we know
$$s+\delta(s,m)\leq \bar{h}(s)$$
and
$$(1+m)e^{\hat{C}_{\bar{h}(s),\bar{r}(m)}\delta(s,m)}-1\leq \frac{3}{2}(1+m)-1<\bar{r}(m).$$

Starting from time $s$ with initial moment $m$, Lemma \ref{lem3} gives a local weak solution up to time $s+\delta(s,m).$

On the other hand, for every finite $S,M$, it follows from the definition of $\delta(s,m)$ that
 \begin{equation}\label{es33}
\inf_{\substack{0\leq s\leq S\\ 0\leq m\leq M}}\delta(s,m)>0,
\end{equation}
which guarantees the local extension uniformly.
\subsection{Concatenation of local martingale solutions}\label{sec3.2}
Suppose that $\mathbb{P}^{-}$ solves the nonlinear martingale problem associated with McKean--Vlasov SDE (\ref{finite-eq}) on $[0,s]$
 \begin{equation}\label{marnon2}
\hat{M}_t^{\phi}:=\varphi(X_t)-\varphi(X_0)-\int_0^t\mathcal{L}_{r,\mathbb{P}^{-}_r}\varphi(X_r)dr,
\end{equation}
where $\varphi\in C_c^{\infty}(\mathbb{R}^d)$ and  $t\in[0,s]$.
 Suppose also that $\mathbb{P}^{+}$ solves the  local nonlinear martingale problem  on $[s,s+h]$
\begin{equation*}
M_t^{\phi}:=\varphi(X_t)-\varphi(X_s)-\int_s^t\mathcal{L}_{r,\mathbb{P}^{+}_r}\varphi(X_r)dr,~t\in[s,s+h],
\end{equation*}
with
 \begin{equation}\label{es32}
\mathbb{P}^{+}_s=\mathbb{P}^{-}_s.
\end{equation}
Our goal is to construct a solution on the entire interval $[0,s+h]$ that agrees with $\mathbb{P}^{-}$ before time $s$ and with $\mathbb{P}^{+}$ after time $s$.


Set $\Omega^- := C([0, s]; \mathbb{R}^d)$ and $\Omega^+ := C([s, s+h]; \mathbb{R}^d)$. Due to (\ref{es32}), we may disintegrate $\mathbb{P}^+ \in \mathscr{P}(\Omega^+)$ with respect to its initial value at time $s$:
\[
\mathbb{P}^+(d\omega^+) = \int_{\mathbb{R}^d} \mathbb{P}^+_x(d\omega^+)\, \mathbb{P}^-_s(dx),
\]
where $(x, A) \mapsto \mathbb{P}^+_x(A)$ is a regular conditional probability kernel such that $\mathbb{P}^+_x(\{\omega^+ \in \Omega^+ : \omega^+(s) = x\}) = 1$ for every $x \in \mathbb{R}^d$, and for $\mathbb{P}^-_s$-almost every $x$, $\mathbb{P}^+_x$ solves the frozen martingale problem (\ref{marp}) with curve $(\mathbb{P}^+_t)_{t \in [s, s+h]}$.

\begin{remar}
We emphasize  that, unlike in the classical SDEs scenario, the conditional law $\mathbb{P}^{+}_x$ does not solve a new nonlinear equation with initial law $\delta_x$. Instead, it solves a frozen problem on $[s,s+h]$ with deterministic measure curve $\mathbb{P}_t^{+}$.
\end{remar}

Identify each path $\omega \in C([0, s+h]; \mathbb{R}^d)$ with the pair $$(\omega^-, \omega^+) := (\omega|_{[0, s]}, \, \omega|_{[s, s+h]}) \in \Omega^- \times \Omega^+$$ satisfying $\omega^-(s) = \omega^+(s)$. Since $\mathbb{P}^+_{\omega^-(s)}$ is concentrated on $\{\omega^+ \in \Omega^+ : \omega^+(s) = \omega^-(s)\}$, we define the concatenated probability measure $\mathbb{Q}$ on $C([0, s+h]; \mathbb{R}^d)$  by
\[
\mathbb{Q}\big(d(\omega^-, \omega^+)\big) := \mathbb{P}^-(d\omega^-)\, \mathbb{P}^+_{\omega^-(s)}(d\omega^+).
\]
By construction and (\ref{es32}), we can deduce that the time marginal laws of $\mathbb{Q}$ are given by
\begin{equation}\label{sns1}
\mathbb{Q}_t =
\begin{cases}
\mathbb{P}^-_t, & t \in [0, s], \\
\mathbb{P}^+_t, & t \in [s, s+h].
\end{cases}
\end{equation}


We claim that $\mathbb{Q}$ solves the nonlinear martingale problem associated with McKean--Vlasov SDE (\ref{finite-eq}) on $[0,s+h]$. More precisely, it suffices to prove
\begin{equation*}
N_t^{\phi}:=\varphi(X_t)-\varphi(X_0)-\int_0^t\mathcal{L}_{r,\mathbb{Q}_r}\varphi(X_r)dr,~t\in[0,s+h],
\end{equation*}
is a martingale under $\mathbb{Q}$. For any $0\leq u\leq s\leq v\leq s+h$ and bounded  continuous functional $\Phi$ on path space, by the definition of the concatenated law (\ref{sns1}) we have
	\begin{eqnarray*}
\!\!\!\!\!\!\!\!&&\quad\mathbf{E}^{\mathbb{Q}}[(N_v^{\phi}-N_u^{\phi})\Phi(X|_{[0,u]})]
\nonumber\\
\!\!\!\!\!\!\!\!&&= \mathbf{E}^{\mathbb{Q}}[(N_v^{\phi}-N_s^{\phi}+N_s^{\phi}-N_u^{\phi})\Phi(X|_{[0,u]})]
\nonumber\\
		\!\!\!\!\!\!\!\!&&= \mathbf{E}^{\mathbb{Q}}\big[\mathbf{E}^{\mathbb{Q}}[(N_v^{\phi}-N_s^{\phi})\Phi(X|_{[0,u]})|\mathscr{F}_s]\big]+\mathbf{E}^{\mathbb{P}^{-}}[(N_s^{\phi}-N_u^{\phi})\Phi(X|_{[0,u]})]
\nonumber\\ \!\!\!\!\!\!\!\!&&=\mathbf{E}^{\mathbb{Q}}\big[\Phi(X|_{[0,u]})\mathbf{E}^{\mathbb{Q}}[(N_v^{\phi}-N_s^{\phi})|\mathscr{F}_s]\big]
\nonumber\\ \!\!\!\!\!\!\!\!&&
=0.
	\end{eqnarray*}
Similarly, we can get the martingale property for the case $s\leq u\leq v$ and $u\leq v\leq s$. Thus, the claim follows.

\subsection{Proof of Theorem \ref{finite-th0}}
The proofs of Theorem \ref{finite-th0} are divided into the following two steps.

\vspace{2mm}
\noindent\textbf{Step 1} (Construction of local $\mathscr{P}_{\mathcal{V}}$-weak solution). Start with
\[
t_0=0,
\quad
m_0=\mu_0(\mathcal{V}).
\]
Suppose that a solution of nonlinear martingale problem (\ref{marnon2}) has
been constructed up to the deterministic time $t_n$,
and write
\[
\mu_{t_n}:=\mathscr{L}_{X_{t_n}},~~m_n:=\mu_{t_n}(\mathcal{V})<\infty.
\]

Define
\[
t_{n+1}
:=
t_n+\delta(t_n,m_n).
\]
By Lemma \ref{lem3} and the choice
(\ref{es34}), there is a local weak solution on
$[t_n,t_{n+1}]$ starting from $\mu_{t_n}$.
By Subsection \ref{sec3.2}, we can concatenate it with the solution  constructed
on $[0,t_n]$.

Repeating this procedure gives  a solution of nonlinear martingale problem associated with McKean--Vlasov SDE (\ref{finite-eq}) on
$C([0,T^*);\mathbb{R}^d)$,
where
$T^*:=\lim_{n\to\infty}t_n\in(0,\infty]$.

Now, fix any $T<T^*$. Since $ t_n\nearrow T^*$, there exists $n\geq 1$ such that
$T<t_n.$ Only finitely many local intervals intersect $[0,T]$.
The local moment estimate (\ref{es29}) therefore implies
\begin{equation*}
\sup_{0\leq t\leq T}\mathbf{E} \mathcal{V}(X_t)<\infty.
\end{equation*}
Consequently, by assumption {\rm(\textbf{B}$_{\mathrm{loc}}$)} and applying the martingale representation theorem yields a local $\mathscr{P}_{\mathcal{V}}$-weak solution of McKean--Vlasov SDE (\ref{finite-eq}).

\vspace{2mm}
\noindent\textbf{Step 2} (Existence of maximal $\mathscr{P}_{\mathcal{V}}$-weak solution). Suppose $T^*<\infty$ and, contrary to
(\ref{criterion}),
\[
\limsup_{t\nearrow T^*}\mathbf{E} \mathcal{V}(X_t)<\infty.
\]
Then there exist $\hat{N}<\infty$ and $s_0<T^*$ such that
\[
\mathbf{E} \mathcal{V}(X_t)\leq \hat{N},
\qquad s_0\leq t<T^*.
\]
In particular,
\[
m_n=\mathbf{E} \mathcal{V}(X_{t_n})\leq \hat{N}
\]
for all sufficiently large $n$.

Since $t_n<T^*<\infty$, the uniform lower bound
\eqref{es33} gives a constant
$\eta_0>0$ such that, for all sufficiently large
$n$,
\[
t_{n+1}-t_n
=
\delta(t_n,m_n)
\geq\eta_0.
\]
This contradicts the convergence $t_n\nearrow T^*$
to a finite limit.

Consequently,  whenever $T^*<\infty$,
$$\limsup_{t\nearrow T^*}\mathbf{E} \mathcal{V}(X_t)=\infty.
$$
This completes the proof.\hspace{\fill}$\blacksquare$

\section{Proof of  blow-up}

\subsection{Finiteness of $T^*$}
Fix $t<T^*$. By (\ref{es00}), we have
$$
R_t := \sup_{s \in [0, t]} \mathscr{L}_{X_s}(\mathcal{V}) < \infty.
$$
Define a stopping time
$$\tau_M:=\inf\{s\in[0,t]:\mathcal{V}(X_s)\geq M\}\wedge t.$$
Applying It\^{o}'s formula to $\mathcal{V}(X_{r\wedge \tau_M})$ for $r\in[0, t]$, where
$(X,W)$ is a maximal $\mathscr{P}_{\mathcal{V}}$-weak solution to Eq.~(\ref{finite-eq}),   we derive
	\begin{eqnarray}\label{es23}
 \mathcal{V}(X_{r\wedge \tau_M})\!\!\!\!\!\!\!\!&&
		=\mathcal{V}(X_0)+\int_{0}^{r\wedge \tau_M}\Big(\big(\langle b(s, X_s, \mathscr{L}_{X_s}), \nabla\mathcal{V}(X_s)\rangle
\nonumber\\
		\!\!\!\!\!\!\!\!
&&\quad +\frac{1}{2}\text{tr}\big(\sigma\sigma^*(s, X_s, \mathscr{L}_{X_s})D^2\mathcal{V}(X_s)\big)\Big) d s\nonumber\\
		\!\!\!\!\!\!\!\!&&\quad+\int_{0}^{r\wedge \tau_M}\langle \nabla\mathcal{V}(X_s), \sigma(s, X_s, \mathscr{L}_{X_s}) d W_{s}\rangle,~~r\in[0, t].
	\end{eqnarray}
Since $\mathscr{L}_{X_s} \in \mathscr{P}_{\mathcal{V}}(R_t)$ for all $s \in [0, t]$, by assumptions {\rm($\textbf{G}$)} and {\rm($\textbf{L}^{+}_{\mathrm{loc}}$)} and taking expectation on both sides of (\ref{es23}),
	\begin{eqnarray}\label{es51}
\!\!\!\!\!\!\!\!&&\quad\mathbf{E} \Big[\sup_{r\in[0,t\wedge \tau_M]}\mathcal{V}(X_{r})\Big]
\nonumber\\
		\!\!\!\!\!\!\!\!&&\lesssim_t \mathbf{E}\mathcal{V}(X_0)+\mathbf{E} \int_{0}^{t\wedge \tau_M}(1+\mathcal{V}(X_s)) d s
 +\mathbf{E}\Big(\int_{0}^{t\wedge \tau_M}| \sigma(s, X_s, \mathscr{L}_{X_s})^*\nabla\mathcal{V}(X_s)|^2ds\Big)^{\frac{1}{2}}
\nonumber\\
		\!\!\!\!\!\!\!\!&&\lesssim_t (1+\mathbf{E}\mathcal{V}(X_0))+\mathbf{E} \int_{0}^{t\wedge \tau_M}\mathcal{V}(X_s) d s+\mathbf{E}\Big(\int_{0}^{t\wedge \tau_M}(\mathcal{V}(X_s))^2ds\Big)^{\frac{1}{2}}
\nonumber\\
		\!\!\!\!\!\!\!\!
&&\leq C_t(1+\mathbf{E}\mathcal{V}(X_0))+ C_t\int_{0}^{t}\mathbf{E}\Big[\sup_{r\in[0,s\wedge \tau_M]}\mathcal{V}(X_r)\Big] d s+\frac{1}{2}\mathbf{E} \Big[\sup_{r\in[0,t\wedge \tau_M]}\mathcal{V}(X_{r})\Big],
	\end{eqnarray}
where the implicit constant is independent of $M$. By Gronwall's lemma and Fatou's lemma, we have
	\begin{equation}\label{es52}
\mathbf{E} \Big[\sup_{r\in[0,t]}\mathcal{V}(X_{r})\Big]<\infty.
\end{equation}

On the other hand, in light of (\ref{es23}) we also obtain
	\begin{equation}\label{es53}
 \mathbf{E}\mathcal{V}(X_{r\wedge \tau_M})
		=\mathbf{E}\mathcal{V}(X_0)+\mathbf{E}\int_{0}^{r\wedge \tau_M}\mathcal{L}_{s,\mathscr{L}_{X_s}}\mathcal{V}(X_s)d s,~~r\in[0, t].
	\end{equation}
In view of (\ref{es52}) and the assumption {\rm($\textbf{L}^{+}_{\mathrm{loc}}$)}, we may apply the dominated convergence theorem to the left hand side of (\ref{es53}) and the monotone convergence theorem to the  right hand side, which yields
	\begin{equation}\label{es24}
 m_{\mathcal{V}}(r)-m_{\mathcal{V}}(0)= \int_{0}^{r}\int_{\mathbb{R}^d}\mathcal{L}_{s,\mathscr{L}_{X_s}}\mathcal{V}(x)\mathscr{L}_{X_s}(dx) d s,~~r\in[0, t],
	\end{equation}
where we denote $m_{\mathcal{V}}(r):=\mathbf{E}\mathcal{V}(X_r)$.

By the assumption {\rm($\textbf{L}^{+}_{\mathrm{loc}}$)} and the estimate (\ref{es00}),  $m_{\mathcal{V}}(\cdot)$ is locally absolutely continuous on $[0,T^*)$.
Moreover,  we also get
\begin{equation}\label{eq:above-boundary}
m_{\mathcal{V}}(t)\geq m_{\mathcal{V}}(0)>R_0,
\quad 0\leq t<T^*.
\end{equation}
Thus  {\rm(\textbf{L}$_{\mathrm{its}}$)} applies throughout the lifetime. Then it follows from (\ref{es24}) that
\begin{equation}\label{eq:global-growth}
m_{\mathcal{V}}'(t)\geq k_{-}\,(m_{\mathcal{V}}(t))^{1+\alpha}+\delta_{-}~~\text{for almost every}~~ t<T^*.
\end{equation}
In particular, $m_{\mathcal{V}}'(t)>k_{-}R_0^{1+\alpha}+\delta_{-}>0 $ almost everywhere, so $m_{\mathcal{V}}(\cdot)$ is strictly increasing.

\vspace{1mm}

In the following, we turn to verify the finiteness of $T^*$.
%
%
%
%
 We claim
\begin{equation}\label{es26}
T^*\leq
\frac{1}{\gamma_0}
\log\left(
\frac{1}{1-R_0^\alpha (m_{\mathcal{V}}(0))^{-\alpha}}
\right)<\infty,
\end{equation}
where $\gamma_0:=\alpha k_{-} R_0^\alpha$.

\vspace{1mm}
On  $\{\mu:\mu(\mathcal{V})>R_0\}$, we denote
\begin{equation}\label{eq:auxiliary}
 \Gamma(\mu)
:=
1-\left(\frac{R_0}{\mu(\mathcal{V})}\right)^\alpha.
\end{equation}
Then
\begin{equation}\label{esga}
0<\Gamma(\mu)<1,
\end{equation}
and $\Gamma(\mu)$ vanishes as $\mu(\mathcal{V})\searrow R_0$.

Define
\[
\Phi(t):=\Gamma(\mathscr{L}_{X_t})
=
1-R_0^\alpha (m_{\mathcal{V}}(t))^{-\alpha}.
\]
In view of (\ref{eq:global-growth}), we infer that
\begin{align}
\Phi'(t)
&=
\alpha  R_0^\alpha
(m_{\mathcal{V}}(t))^{-(\alpha+1)}m_{\mathcal{V}}'(t) \notag\\
&\geq
\alpha R_0^\alpha
(m_{\mathcal{V}}(t))^{-(\alpha+1)}k_{-}\,(m_{\mathcal{V}}(t))^{1+\alpha} \notag\\
&=
\gamma_0~~~\text{for almost every}~~ t<T^*.
\label{eq:v-derivative}
\end{align}

 Due to (\ref{esga}) and (\ref{eq:v-derivative}),  it follows that
\begin{equation}\label{eq:v-exponential}
\Phi'(t)\geq \gamma_0\Phi(t)~~~\text{for almost every}~~ t<T^*,
\end{equation}
which gives
\[
\frac{d}{dt}\big(e^{-\gamma_0t}\Phi(t)\big)
=
e^{-\gamma_0 t}\bigl(\Phi'(t)-\gamma_0\Phi(t)\bigr)\geq0~~~\text{for almost every}~~ t<T^*.
\]
Integrating from $0$ to $t<T^*$ yields
\begin{equation}\label{es25}
\Phi(t)\geq e^{\gamma_0t}\Phi(0)
=
e^{\gamma_0t}\left[1-R_0^\alpha (m_{\mathcal{V}}(0))^{-\alpha}
\right].
\end{equation}

Note that $\Phi(t)<1$ for any $t<T^*$. It follows from (\ref{es25}) that
\[
t<
\frac{1}{\gamma_0}
\log\left(
\frac{1}{1-R_0^\alpha (m_{\mathcal{V}}(0))^{-\alpha}}
\right)~~\text{for any}~~ t<T^*.
\]
Consequently, the claim follows. \hspace{\fill}$\blacksquare$

\subsection{Proof of Theorem \ref{finite-ths} and Corollary \ref{finite-th6}}
According to the definition of the maximal $\mathscr{P}_{\mathcal{V}}$-weak solution and the finiteness of $T^*$, we know
$$ \limsup_{t\nearrow T^*}m_{\mathcal{V}}(t)=\infty.$$
Since $m_{\mathcal{V}}(\cdot)$ is strictly increasing, it implies
\begin{equation}\label{es36}
 \lim_{t\nearrow T^*}m_{\mathcal{V}}(t)=\infty.
 \end{equation}

We are now in the position to prove Theorem \ref{finite-ths}.

\vspace{1mm}
\noindent\textbf{Proof of Theorem \ref{finite-ths}.} The proofs are divided into the following two parts.

\vspace{1mm}
\noindent\textbf{Upper bounds.} We aim to prove
\begin{equation}\label{es39}
m_{\mathcal{V}}(t)\leq \frac{1}{[\alpha k_{-}(T^*-t)]^{1/\alpha}},
\end{equation}
and
\begin{equation}\label{es27}
T^*\leq
\int_{m_{\mathcal V}(0)}^\infty
\frac{dx}{k_-x^{1+\alpha}+\delta_-}.
\end{equation}

In terms of (\ref{eq:global-growth}), we deduce
\begin{equation*}
\frac{d}{dt}(m_{\mathcal{V}}(t))^{-\alpha}=-\alpha(m_{\mathcal{V}}(t))^{-(\alpha+1)} m_{\mathcal{V}}'(t)\leq -\alpha k_{-}-\alpha\delta_{-}(m_{\mathcal{V}}(t))^{-(\alpha+1)}~~\text{for almost every}~~ t<T^*.
\end{equation*}
Integrating from $t$ to $u$ and then let $u\nearrow T^*$, we can derive
\begin{equation}\label{es38}
-(m_{\mathcal{V}}(t))^{-\alpha}\leq -\alpha k_{-}(T^*-t)
\end{equation}
and
\begin{equation}\label{es28}
T^*-t
\le \frac1\alpha\int_0^{(m_{\mathcal V}(t))^{-\alpha}}
\frac{dz}{k_-+\delta_-z^{1+1/\alpha}}
=\int_{m_{\mathcal V}(t)}^\infty
\frac{dx}{k_-x^{1+\alpha}+\delta_-}.
\end{equation}

By (\ref{es38}), we obtain (\ref{es39}).
On the other hand,  taking $t=0$ in (\ref{es28})
 gives (\ref{es27}).
This completes the proof of upper bounds in (\ref{eqblow}) and (\ref{eq:main-conclusion}).

\vspace{2mm}
\noindent\textbf{Lower bounds.} We aim to prove
\begin{equation}\label{es40}
\begin{cases}
\!\!\!\!& m_{\mathcal{V}}(t)\geq \Big[\frac{k_{+}}{\Lambda}\Big(e^{\beta \Lambda (T^*-t)}-1\Big)\Big]^{-\frac{1}{\beta}}~\text{and}~ T^*\geq \frac{1}{\beta\Lambda}
    \log\Big(1+\frac{\Lambda}{k_{+}(m_{\mathcal{V}}(0))^\beta}\Big),~ \text{if}~~\Lambda>0, \\
\!\!\!\!&  m_{\mathcal{V}}(t)\geq [\beta k_{+}(T^*-t)]^{-\frac{1}{\beta}}~\text{and}~T^*\geq\frac{1}{\beta k_{+}\,(m_{\mathcal{V}}(0))^\beta},~ \text{if}~~\Lambda=0,
\end{cases}
\end{equation}
where $\Lambda=\lambda+\frac{\delta_{+}}{m_{\mathcal{V}}(0)}$.

\vspace{1mm}
The proofs are divided into two steps.

\vspace{1mm}
\noindent\textbf{Step 1.}  Since $m_{\mathcal{V}}(t)>0$, define
$$y(t):=(m_{\mathcal{V}}(t))^{-\beta}.$$
In this step, we show
\begin{equation}\label{es43}
e^{\beta \Lambda t}y(t)\leq \beta k_{+}\int_{t}^{T^*}e^{\beta \Lambda s}ds
\end{equation}
and
\begin{equation}\label{es37}
\int_{m_{\mathcal{V}}(0)}^{\infty}\frac{dr}{\Lambda r+k_{+} r^{1+\beta}}\leq T^*.
\end{equation}

First, we know
$$y'(t)=-\beta (m_{\mathcal{V}}(t))^{-\beta-1}m'_{\mathcal{V}}(t)~~~\text{for almost every}~~t<T^*. $$
Note that the estimate \eqref{es24} and {\rm(\textbf{L}$_{\mathrm{its}}$)} also yield
\begin{equation*}
m_{\mathcal{V}}'(t)\leq \delta_{+}+\lambda m_{\mathcal{V}}(t)+ k_{+}\,(m_{\mathcal{V}}(t))^{1+\beta}~~~\text{for almost every}~~ t<T^*.
\end{equation*}
It follows from (\ref{eq:above-boundary}) that
$$\delta_{+}\leq \frac{\delta_{+}}{m_{\mathcal{V}}(0)}m_{\mathcal{V}}(t).$$

Thus, with $\Lambda=\lambda+\frac{\delta_{+}}{m_{\mathcal{V}}(0)}$,
\begin{equation}\label{es35}
m_{\mathcal{V}}'(t)\leq \Lambda m_{\mathcal{V}}(t)+ k_{+}\,(m_{\mathcal{V}}(t))^{1+\beta}~~~\text{for almost every}~~ t<T^*.
\end{equation}
Then,
\begin{equation}\label{es41}
y'(t)\geq -\beta \Lambda y(t)-\beta k_{+}~~~\text{for almost every}~~t<T^*.
\end{equation}

Multiplying (\ref{es41}) by the  factor $e^{\beta \Lambda t}$ yields
$$\frac{d}{dt}\big(e^{\beta \Lambda t}y(t)\big)\geq-\beta k_{+}e^{\beta \Lambda t}.  $$
Fix $t<r<T^*$. Integrating over $[t,r]$, we can get
\begin{equation}\label{es42}
e^{\beta \Lambda t}y(t)\leq e^{\beta \Lambda r}y(r)+\beta k_{+}\int_{t}^{r}e^{\beta \Lambda s}ds.
\end{equation}
By (\ref{es36}), we know
$$y(r)\to 0,\quad \text{as}~~r \nearrow T^*.$$
Since $T^*<\infty$, letting $r \nearrow T^*$ in (\ref{es42}) gives (\ref{es43}).

On the other hand, we define
$$\Upsilon(z):=\int_{m_{\mathcal{V}}(0)}^z\frac{dr}{\Lambda r+k_{+} r^{1+\beta}},~~z>R_0.$$
By (\ref{eq:above-boundary}), it is clear that $\Upsilon(m_{\mathcal{V}}(t))$ is well-defined for every $t<T^*$.

Then
$$\frac{d}{dt}\Upsilon(m_{\mathcal{V}}(t))=m'_{\mathcal{V}}(t)\Upsilon'(m_{\mathcal{V}}(t))=\frac{m'_{\mathcal{V}}(t)}{\Lambda m_{\mathcal{V}}(t)+k_{+} (m_{\mathcal{V}}(t))^{1+\beta}}\leq 1.$$
It follows from $\Upsilon(m_{\mathcal{V}}(0))=0$ that for every $t<T^*$,
$$\int_{m_{\mathcal{V}}(0)}^{m_{\mathcal{V}}(t)}\frac{dr}{\Lambda r+k_{+} r^{1+\beta}}=\Upsilon(m_{\mathcal{V}}(t))\leq t.$$
Therefore, letting $t\nearrow T^*$ and applying (\ref{es36}), we obtain (\ref{es37}).

\vspace{1mm}
\noindent\textbf{Step 2.}  In this step, we prove (\ref{es40}).
If $\lambda,\delta_{+}=0$,  by (\ref{es43}) and (\ref{es37}) it follows that (\ref{es40}) holds.

If either $\lambda>0$ or $\delta_{+}>0$,  by (\ref{es37}) we observe that
$$T^*\geq \int_{m_{\mathcal{V}}(0)}^{\infty}\Big(\frac{1}{\Lambda r}-\frac{k_{+} r^{\beta-1}}{\Lambda(\Lambda+k_{+} r^{\beta})}\Big)dr=\frac{1}{\beta \Lambda}\log\Big(1+\frac{\Lambda}{k_{+} (m_{\mathcal{V}}(0))^{\beta}}\Big).$$

Moreover, it follows from  (\ref{es43})  that
$$y(t)\leq \frac{k_{+}}{\Lambda}\Big(e^{\beta \Lambda (T^*-t)}-1\Big),$$
which gives (\ref{es40}).

This completes the proof of Theorem \ref{finite-ths}.\hspace{\fill}$\blacksquare$

%
%
%

\section{Proof of existence and uniqueness}\label{sec3.3}
In this section, we establish the existence and uniqueness of both weak and strong solutions to Eq.~(\ref{finite-eq}) by means of modified Yamada--Watanabe theorem (cf.~Lemma 2.1 in \cite{HW1} or Lemma 5.9 in \cite{HLL26}), together with the modified  dual Yamada--Watanabe  theorem.

\begin{lemm}\label{lemt1} $($Modified Yamada--Watanabe theorem$)$
Suppose that McKean--Vlasov SDE
\begin{equation}\label{eq13}
dX_t=b(t,X_t,\mathscr{L}_{X_t})dt+\sigma(t,X_t,\mathscr{L}_{X_t})dW_t,~X_0\sim \mu_0
\end{equation}
has a weak solution $(\Omega, \mathscr{F}, \{\mathscr{F}_t\}_{t \geq 0}, \mathbf{P}; X, W)$. Let $\mu_t=\mathscr{L}_{X_t}|_{\mathbf{P}}$, $t\in[0,T]$.
If the following frozen SDE
\begin{equation}\label{eq3}
dY_t=b(t,Y_t,\mu_t)dt+\sigma(t,Y_t,\mu_t)dW_t
\end{equation}
 has pathwise uniqueness with initial value $Y_0\sim\mu_0$, then Eq.~(\ref{eq13}) has a strong solution with initial value $Y_0$. Moreover, if Eq.~(\ref{eq13}) has pathwise uniqueness for any initial value $X_0\sim\mu_0$, then it has a unique weak solution for the initial law $\mu_0$.
\end{lemm}

\begin{lemm}\label{lemt2} $($Modified dual Yamada--Watanabe  theorem$)$
Suppose that McKean--Vlasov SDE
\begin{equation}\label{eq1}
dX_t=b(t,X_t,\mathscr{L}_{X_t})dt+\sigma(t,X_t,\mathscr{L}_{X_t})dW_t,~X_0\sim \mu_0
\end{equation}
has weak uniqueness and also has a strong solution $X$ under stochastic basis $(\Omega, \mathscr{F}, \{\mathscr{F}_t\}_{t \geq 0}, \mathbf{P})$. Let $\mu_t=\mathscr{L}_{X_t}|_{\mathbf{P}}$, $t\in[0,T]$.
If the following frozen SDE
\begin{equation*}
dY_t=b(t,Y_t,\mu_t)dt+\sigma(t,Y_t,\mu_t)dW_t
\end{equation*}
 has weak uniqueness with initial law $\mu_0$, then Eq.~(\ref{eq1}) has a unique strong solution.
\end{lemm}
\begin{proof}
Given two strong solutions $X$ and $\bar{X}$ of Eq.~(\ref{eq1}) under  stochastic basis $(\Omega, \mathscr{F}, \{\mathscr{F}_t\}_{t \geq 0}, \mathbf{P})$ such that $X_0=\bar{X}_0$~  $\mathbf{P}$-a.s..
Our aim is to verify
$$X_t=\bar{X}_t,~t\in[0,T],\quad\mathbf{P}\text{-a.s.}.$$

Let $\mu_t=\mathscr{L}_{X_t}|_{\mathbf{P}}$. Note that $X$ is a strong solution to the following classical SDE
 \begin{equation}\label{eq4}
 dY_t=b(t,Y_t,\mu_t)dt+\sigma(t,Y_t,\mu_t)dW_t,
 \end{equation}
 with initial value $Y_0=X_0$.
 Since  the weak uniqueness  holds for Eq.~(\ref{eq1}), we can deduce that
\begin{equation*}
\mu_t=\mathscr{L}_{\bar{X}_t}|_{\mathbf{P}},~t\in[0,T].
\end{equation*}
Then $\bar{X}$ is also a strong solution to Eq.~(\ref{eq4}).

By the assumption,  Eq.~(\ref{eq4}) has weak uniqueness. Therefore, employing the classical dual Yamada--Watanabe  theorem given by Cherny \cite{C02}, Eq.~(\ref{eq4}) has a unique strong solution, which implies
$$X_t=\bar{X}_t,~t\in[0,T]\quad\mathbf{P}\text{-a.s.}.$$
Namely, Eq.~(\ref{eq1}) has a unique strong solution.
\end{proof}

\subsection{Proof of Theorem \ref{finite-th1}}

 First, we note that {\rm\textbf{Assumption \ref{a3}}} implies the assumption {\rm(\textbf{L}$_{\mathrm{loc}}$)}. By Theorem \ref{finite-th0}, there exists a maximal $\mathscr{P}_{\mathcal{V}}$-weak solution

\begin{equation}\label{es50}
(\Omega, \mathscr{F}, \{\mathscr{F}_t\}_{t\in[0,T^*)}, \mathbf{P}; (X_t, W_t)_{t\in[0,T^*)}).
\end{equation}

Now fix $T>0$ and $0<S<T\wedge T^*$. By the definition of local weak solutions, we have
\begin{equation}\label{es48}
R_S:=\sup_{t\in[0,S]}\mathbf{E}\mathcal{V}(X_t)<\infty.
\end{equation}

Define a stopping time
$$\tau_M:=\inf\{t\in[0,S]:|X_t|\geq M\}\wedge S.$$
 It is clear that
$$\lim_{M\to\infty}\tau_M=S~~\mathbf{P}\text{-a.s.}.$$

Applying It\^{o}'s formula to $\mathcal{V}(X_t)$, it follows from the assumption {\rm(\textbf{B}$_{\mathrm{loc}}$)} and (\ref{es48}) that
	\begin{eqnarray*}
		\!\!\!\!\!\!\!\!&&\quad \mathbf{E}\mathcal{V}(X_{t\wedge \tau_M})-\mathbf{E}\mathcal{V}(X_0)\nonumber\\
		\!\!\!\!\!\!\!\!&&= \mathbf{E}\int_{0}^{t\wedge \tau_M}\Big(\big(\langle b(s, X_s, \mathscr{L}_{X_s}), \nabla\mathcal{V}(X_s)\rangle+\frac{1}{2}\text{tr}\big(\sigma\sigma^*(s, X_s, \mathscr{L}_{X_s})D^2\mathcal{V}(X_s)\big)\Big) d s\nonumber\\
		\!\!\!\!\!\!\!\!&&\lesssim\mathbf{E}\int_{0}^{t\wedge \tau_M} (1+\mathcal{V}(X_{s})+\mathbf{E}\mathcal{V}(X_{s}))ds\nonumber\\
		\!\!\!\!\!\!\!\!&&\lesssim\int_{0}^{t} (1+\mathbf{E}\mathcal{V}(X_{s}))ds,~~t<S,
	\end{eqnarray*}
where the implicit constant does not depend on $R_S$.

Taking $M\to \infty$ and by Fatou's lemma, we derive
	\begin{eqnarray*}
 \mathbf{E}\mathcal{V}(X_{t})-\mathbf{E}\mathcal{V}(X_0)\lesssim\int_{0}^{t} (1+\mathbf{E}\mathcal{V}(X_{s}))ds,~~t<S.
	\end{eqnarray*}
Since $S<T\wedge T^*$ is arbitrary, by Gronwall's lemma
	\begin{eqnarray}\label{es49}
 \mathbf{E}\mathcal{V}(X_{t})\leq (Ct+\mu_0(\mathcal{V}))e^{Ct},~~t<T\wedge T^*.
	\end{eqnarray}

Suppose now that $T^*<\infty$, and choose a
$T>T^*$. By \eqref{es49},
\[
  \sup_{0\le t<T^*} \mathbf{E}\mathcal{V}(X_{t})
  \le
  (CT+\mu_0(\mathcal{V}))e^{CT}
  <\infty.
\]
This contradicts the blow-up criterion
\eqref{criterion}. Hence $T^*=\infty$.
Consequently, the local $\mathscr{P}_{\mathcal{V}}$-weak solution (\ref{es50}) is global, which implies Theorem \ref{finite-th1} (i).

Now we turn to prove  Theorem \ref{finite-th1} (ii). According to Lemma \ref{lemt1}, it suffices to prove the pathwise uniqueness
of  the frozen SDE
\begin{equation*}
dY_t=b(t,Y_t,\mu_t)dt+\sigma(t,Y_t,\mu_t)dW_t,~\mu_t=\mathscr{L}_{X_t}|_{\mathbf{P}},~Y_0\sim\mu_0,
\end{equation*}
which follows from the standard argument due to   {\rm\textbf{Assumption \ref{a4}}} (cf.~e.g.~\cite{HLL26}). We omit the details.

\hspace{\fill}$\blacksquare$

\subsection{Proof of  Theorem \ref{finite-th2}}
 According to Lemma \ref{lemt1}, it suffices to prove the pathwise uniqueness of Eq.~(\ref{finite-eq}). Let $X,Y$ be two solutions of Eq.~(\ref{finite-eq}) with initial values $X_0=Y_0\sim\mu_0\in \mathscr{P}_{\mathcal{V}}$, which satisfy the  estimate (\ref{finite-esti}). Then we denote the difference process $Z_t:=X_t-Y_t$ which  satisfies the equation
$$Z_t=\int_0^t\big(b(s,X_s,\mathscr{L}_{X_s})-b(s,Y_s,\mathscr{L}_{Y_s})\big)ds+\int_0^t\big(\sigma(s,X_s,\mathscr{L}_{X_s})-\sigma(s,Y_s,\mathscr{L}_{Y_s})\big)dW_s.$$

Recall the constant $\kappa\geq 1$ defined in the assumption, it follows from {\rm\textbf{Assumption \ref{a5}}} and (\ref{eq:comparison-p>1}) that
\begin{eqnarray*}
\!\!\!\!\!\!\!\!&&\quad\mathbf{E}|Z_{t}|^{2\kappa}
\nonumber \\
\!\!\!\!\!\!\!\!&&\lesssim_T\mathbf{E}\int_0^{t}|b(s,X_s,\mathscr{L}_{X_s})-b(s,Y_s,\mathscr{L}_{Y_s})|^{2\kappa} ds
\nonumber \\
\!\!\!\!\!\!\!\!&&\quad
+\mathbf{E}\bigg(\int_0^{t}\|\sigma(s,X_s,\mathscr{L}_{X_s})-\sigma(s,Y_s,\mathscr{L}_{Y_s})\|^{2} ds\bigg)^{\kappa}
\nonumber \\
\!\!\!\!\!\!\!\!&&\lesssim_T\mathbf{E}\int_0^{t}\big(|b(s,X_s,\mathscr{L}_{X_s})-b(s,Y_s,\mathscr{L}_{Y_s})|^{2\kappa}+\|\sigma(s,X_s,\mathscr{L}_{X_s})-\sigma(s,Y_s,\mathscr{L}_{Y_s})\|^{2\kappa}\big) ds
\nonumber \\
\!\!\!\!\!\!\!\!&&\lesssim_T\mathbf{E}\int_0^{t}\big(1+\mathscr{L}_{X_s}(\mathcal{V})+\mathscr{L}_{Y_s}(\mathcal{V})\big)|Z_{s}|^{2\kappa}ds
\nonumber \\
\!\!\!\!\!\!\!\!&&\quad+
\mathbf{E}\int_0^{t}\big(1+\mathcal{V}(X_s)+\mathcal{V}(Y_s)+\mathscr{L}_{X_s}(\mathcal{V})+\mathscr{L}_{Y_s}(\mathcal{V})\big)\mathbf{E}|Z_s|^{2\kappa}ds.
\end{eqnarray*}
Then by (\ref{finite-esti}), (\ref{ass3}) and applying Gronwall inequality we obtain
$$\mathbf{E}|Z_{t}|^{2\kappa}=0,~t\in[0,T].$$
Then pathwise uniqueness follows from the path continuity.
\hspace{\fill}$\blacksquare$

\subsection{Proof of  Theorem \ref{finite-th5}}
 We recall that, in this part, the diffusion coefficient $\sigma$ is independent of the measure and $b(t,u,\mu)=\sigma(t,u)f(t,u,\mu)$. In this case, we cannot prove the pathwise uniqueness directly, due to the locally Lipschitz structure in {\rm\textbf{Assumption \ref{a6}}}. However, as stated in the proof of Theorem \ref{finite-th1} (ii),  we have verified the pathwise uniqueness of  the frozen SDE  and obtained a strong solution to Eq.~(\ref{finite-eq}) (thus, the weak uniqueness also holds for the frozen SDE), it suffices to prove the weak uniqueness of
Eq.~(\ref{finite-eq}) in terms of  Lemma \ref{lemt2}.

Let $(\Omega^{(i)}, \mathscr{F}^{(i)}, \{\mathscr{F}_t^{(i)}\}_{t \geq 0}, \mathbf{P}^{(i)}; X^{(i)}, W^{(i)})$, $i=1,2$, be two weak solutions to Eq.~(\ref{finite-eq}) with same initial law $\mu_0$ and denote
$\mu_t^{(i)}:=\mathscr{L}_{X_t^{(i)}}|_{\mathbf{P}^{(i)}}$, which satisfy (\ref{finite-esti}).
 We need to verify
 \begin{equation}\label{aim}
 \mu_t^{(1)}=\mu_t^{(2)},~~ t\in[0,T].
\end{equation}

The proof is divided into the following four steps.

\vspace{1mm}
\noindent\textbf{Step 1} (Construction of reference process). Consider the following  reference SDE
\begin{equation}\label{eqre}
dX^*_t=\sigma(t,X^*_t)dW_t,~~X^*_0=\xi\sim\mu_0.
\end{equation}
Under  {\rm\textbf{Assumption \ref{a6}}} and  {\rm\textbf{Assumption \ref{a7}}}, it is well-known that Eq.~(\ref{eqre}) has a unique strong solution under the filtered probability space $(\Omega, \mathscr{F}, \{\mathscr{F}_t\}_{t \geq 0}, \mathbf{P})$, which satisfies
\begin{equation}\label{es22}
		\sup_{t\in[0,T]}\mathbf{E}^{\mathbf{P}} \mathcal{V}(X^*_t)<\infty.
	\end{equation}
 We write $f^{(i)}(t,u):=f(t,u,\mu^{(i)})$, $i=1,2$. Then the weak solution
 $$(\Omega^{(i)}, \mathscr{F}^{(i)}, \{\mathscr{F}_t^{(i)}\}_{t \geq 0}, \mathbf{P}^{(i)}; X^{(i)}, W^{(i)})$$ satisfies the following equation
\begin{equation}\label{esw}
dX^{(i)}_t=\sigma(t,X^{(i)}_t)f^{(i)}(t,X^{(i)}_t)dt+\sigma(t,X^{(i)}_t)dW_t^{(i)},~~X^{(i)}_0\sim\mu_0.
\end{equation}

We first assume
\begin{equation}\label{esint1}
\max_{i=1,2}\int_0^T|f^{(i)}(t,X^{*}_t)|^2dt<\infty\quad \mathbf{P}\text{-a.s.}
\end{equation}
and for $i=1,2$,
\begin{equation}\label{esint2}
\max_{j=1,2}\int_0^T|f^{(j)}(t,X^{(i)}_t)|^2dt<\infty\quad \mathbf{P}^{(i)}\text{-a.s.},
\end{equation}
whose proof will be given later.

Define a stopping time
$$\tau_M:=\inf\Big\{t\in[0,T]:\max_{i=1,2}\int_0^t|f^{(i)}(s,X^{*}_s)|^2ds>M\Big\}\wedge T.$$
For $i=1,2$, we define the process
$$\mathscr{M}_t^{(i),M}:=\exp\Big\{\int_0^{t\wedge \tau_M}f^{(i)}(s,X^{*}_s)dW_s-\frac{1}{2}\int_0^{t\wedge \tau_M}|f^{(i)}(s,X^{*}_s)|^2ds\Big\},~t\in[0,T].$$
By the definition of $\tau_M$ and Novikov's theorem, $\mathscr{M}_t^{(i),M}$ is a martingale. Then let $\mathbf{Q}^{(i),M}$ be the probability measure with density
$$ \frac{d\mathbf{Q}^{(i),M}}{d\mathbf{P}}\Big|_{\mathscr{F}_T}=\mathscr{M}_T^{(i),M}.$$
According to Girsanov's theorem, we deduce that
$$\tilde{W}_t^{(i),M}:=W_{t}-\int_0^{t\wedge \tau_M}f^{(i)}(s,X^{*}_s)ds,~t\in[0,T], $$
is a Brownian motion under $\mathbf{Q}^{(i),M}$, up to the stopping time $\tau_M$, for $i=1,2.$ Then, under $\mathbf{Q}^{(i),M}$, the reference SDE (\ref{eqre}) becomes
\begin{equation*}
X^*_{t\wedge\tau_M}=\xi+\int_0^{t\wedge \tau_M}\sigma(s,X^*_s)f^{(i)}(s,X^{*}_s)ds+\int_0^{t\wedge \tau_M}\sigma(s,X^*_s)d\tilde{W}_s^{(i),M}.
\end{equation*}

For $i=1,2$, we define the stopping time
$$\eta_M^{(i)}:=\inf\Big\{t\in[0,T]:\max_{j=1,2}\int_0^t|f^{(j)}(s,X^{(i)}_s)|^2ds>M\Big\}\wedge T.$$
Define  a probability measure $\tilde{\mathbf{P}}^{(i),M}$ by
$$\frac{d\tilde{\mathbf{P}}^{(i),M}}{d\mathbf{P}^{(i)}}\Big|_{\mathscr{F}^{(i)}_T}:=
\exp\Big\{-\int_0^{T\wedge \eta_M^{(i)}}f^{(i)}(s,X^{(i)}_s)dW^{(i)}_s-\frac{1}{2}\int_0^{T\wedge \eta_M^{(i)}}|f^{(i)}(s,X^{(i)}_s)|^2ds\Big\}.$$
Then under $\tilde{\mathbf{P}}^{(i),M}$,
\begin{equation}\label{es17}
B^{(i),M}_t:=W^{(i)}_t+\int_0^{t\wedge \eta_M^{(i)}}f^{(i)}(s,X^{(i)}_s)ds,~t\in[0,T],
\end{equation}
is a Brownian motion up to $\eta_M^{(i)}$. Moreover, under $\tilde{\mathbf{P}}^{(i),M}$, Eq.~(\ref{esw}) can be rewritten as
$$dX^{(i)}_t=\sigma(t,X^{(i)}_t)dB_t^{(i),M},~~X^{(i)}_0\sim\mu_0,~t\in[0,\eta_M^{(i)}].$$

\noindent\textbf{Step 2} (Comparison of  Girsanov densities). Define
$$\delta f(t,x):=f^{(1)}(t,x)-f^{(2)}(t,x).$$
We note that for the logarithmic densities,
\begin{equation}\label{es13}
\log \mathscr{M}_t^{(1),M}-\log \mathscr{M}_t^{(2),M}=\int_0^{t \wedge \tau_M}\delta f(s,X^*_s)dW_s-\frac{1}{2}\int_0^{t\wedge \tau_M}\big(|f^{(1)}(s,X^{*}_s)|^2-|f^{(2)}(s,X^{*}_s)|^2\big)ds.
\end{equation}
The elementary inequality  $|e^x-e^y|\leq (e^x+e^y)|x-y|$ gives
\begin{equation}\label{es14}
|\mathscr{M}_t^{(1),M}-\mathscr{M}_t^{(2),M}|\leq \big(\mathscr{M}_t^{(1),M}+\mathscr{M}_t^{(2),M}\big)|\log \mathscr{M}_t^{(1),M}-\log \mathscr{M}_t^{(2),M}|.
\end{equation}

On the other hand, under $\mathbf{Q}^{(1),M}$,
$$dW_{t}=d\tilde{W}_t^{(i),M}+f^{(i)}(t\wedge \tau_M,X^{*}_{t\wedge \tau_M})dt, $$
then it follows from (\ref{es13}) that
\begin{equation}\label{es15}
\log \mathscr{M}_t^{(1),M}-\log \mathscr{M}_t^{(2),M}=\int_0^{t \wedge \tau_M}\delta f(s,X^*_s)d\tilde{W}^{(1),M}_s+\frac{1}{2}\int_0^{t\wedge \tau_M}|\delta f(s,X^{*}_s)|^2ds,
\end{equation}
Similarly,   under $\mathbf{Q}^{(2),M}$,
\begin{equation}\label{es16}
\log \mathscr{M}_t^{(1),M}-\log \mathscr{M}_t^{(2),M}=\int_0^{t \wedge \tau_M}\delta f(s,X^*_s)d\tilde{W}^{(2),M}_s-\frac{1}{2}\int_0^{t\wedge \tau_M}|\delta f(s,X^{*}_s)|^2ds.
\end{equation}

By (\ref{es14})-(\ref{es16}), for every bounded and continuous function $\phi:\mathbb{R}^d\to \mathbb{R}$,
\begin{eqnarray*}
\!\!\!\!\!\!\!\!&&\mathbf{E}^{\mathbf{P}}\Big[\phi(X^*_{t\wedge \tau_M})|\mathscr{M}_t^{(1),M}-\mathscr{M}_t^{(2),M}|\Big]
\nonumber \\
=\!\!\!\!\!\!\!\!&&\frac{1}{2}\sum_{i=1}^2\mathbf{E}^{\mathbf{P}}\bigg[\phi(X^*_{t\wedge \tau_M})\mathscr{M}_{t\wedge \tau_M}^{(i),M}\int_0^{t\wedge \tau_M} |\delta f(s,X^{*}_s)|^2ds\bigg]
\nonumber \\
\!\!\!\!\!\!\!\!&&+
\sum_{i=1}^2\mathbf{E}^{\mathbf{P}}\bigg[\phi(X^*_{t\wedge \tau_M})\mathscr{M}_{t\wedge \tau_M}^{(i),M}\cdot\Big|\int_0^{t\wedge \tau_M} \delta f(s,X^*_s)d\tilde{W}^{(i),M}_s\Big|\bigg]
\nonumber \\
\leq\!\!\!\!\!\!\!\!&&\frac{1}{2}\sum_{i=1}^2\mathbf{E}^{\mathbf{Q}^{(i),M}}\bigg[\phi(X^*_{t\wedge \tau_M})\int_0^{t\wedge  \tau_M} |\delta f(s,X^*_s)|^2ds\bigg]
\nonumber \\
\!\!\!\!\!\!\!\!&&+\sum_{i=1}^2\Big(\mathbf{E}^{\mathbf{Q}^{(i),M}}\phi^2(X^*_{t\wedge  \tau_M})  \Big)^{\frac{1}{2}}\bigg(\mathbf{E}^{\mathbf{Q}^{(i),M}}\int_0^{t\wedge  \tau_M} |\delta f(s,X^*_s)|^2ds\bigg)^{\frac{1}{2}}
\nonumber \\
=\!\!\!\!\!\!\!\!&&\frac{1}{2}\sum_{i=1}^2\mathbf{E}^{\mathbf{P}^{(i)}}\bigg[\phi(X^{(i)}_{t\wedge \eta_M^{(i)}})\int_0^{t\wedge \eta_M^{(i)}} |\delta f(s,X^{(i)}_s)|^2ds\bigg]
\nonumber \\
\!\!\!\!\!\!\!\!&&+\sum_{i=1}^2\Big(\mathbf{E}^{\mathbf{P}^{(i)}}\phi^2(X^{(i)}_{t\wedge \eta_M^{(i)}})  \Big)^{\frac{1}{2}}\bigg(\mathbf{E}^{\mathbf{P}^{(i)}}\int_0^{t\wedge \eta_M^{(i)}} |\delta f(s,X^{(i)}_s)|^2ds\bigg)^{\frac{1}{2}}.
\end{eqnarray*}
Then for any $t\in[0,T]$, by the definition of $\eta_M^{(i)}$ and the integrability condition (\ref{esint2}) we obtain
\begin{eqnarray}\label{es19}
\!\!\!\!\!\!\!\!&&\liminf_{M\to\infty}\mathbf{E}^{\mathbf{P}}\Big[\phi(X^*_{t\wedge \tau_M})|\mathscr{M}_t^{(1),M}-\mathscr{M}_t^{(2),M}|\Big]
\nonumber \\
\leq \!\!\!\!\!\!\!\!&&\frac{1}{2}\sum_{i=1}^2\mathbf{E}^{\mathbf{P}^{(i)}}\bigg[\phi(X^{(i)}_{t})\int_0^{t} |\delta f(s,X^{(i)}_s)|^2ds\bigg]
\nonumber \\
\!\!\!\!\!\!\!\!&&+\sum_{i=1}^2\Big(\mathbf{E}^{\mathbf{P}^{(i)}}\phi^2(X^{(i)}_{t})  \Big)^{\frac{1}{2}}\bigg(\mathbf{E}^{\mathbf{P}^{(i)}}\int_0^{t} |\delta f(s,X^{(i)}_s)|^2ds\bigg)^{\frac{1}{2}}.
\end{eqnarray}

\noindent\textbf{Step 3} (Proof of (\ref{aim})).
Fix $\phi\in\mathcal{K}_{\kappa}$, where $\mathcal{K}_{\kappa}$ is defined by (\ref{defkappa}) and $\kappa$ is the same as in $(\ref{ass3})$. We introduce the following approximation
$$\psi_m(x):=\frac{\phi(x)}{1+m^{-1}|\phi(x)|},~~\phi_m(x):=|\psi_m(x)|,~~m\geq 1. $$
Clearly, $\phi_m$ is bounded and continuous with $0\leq \phi_m(x)\leq m$. We can  deduce that
\begin{eqnarray}\label{es18}
\!\!\!\!\!\!\!\!&&\Big|\int_{\mathbb{R}^d}\phi(x)(\mu_t^{(1)}-\mu_t^{(2)})(dx)\Big|
\nonumber \\
=\!\!\!\!\!\!\!\!&&\lim_{m\to\infty}\Big|\int_{\mathbb{R}^d}\psi_m(x)(\mu_t^{(1)}-\mu_t^{(2)})(dx)\Big|
\nonumber \\
=\!\!\!\!\!\!\!\!&&\lim_{m\to\infty}\lim_{M\to\infty}\Big|\int_{\mathbb{R}^d}\psi_m(x)\big(\mathbf{Q}^{(1),M}\circ(X^{*}_{t\wedge \tau_M})^{-1}-\mathbf{Q}^{(2),M}\circ(X^{*}_{t\wedge \tau_M})^{-1}\big)(dx)\Big|
\nonumber \\
\leq\!\!\!\!\!\!\!\!&&\liminf_{m\to\infty}\liminf_{M\to\infty}\mathbf{E}^{\mathbf{P}}\Big[\phi_m(X^*_{t\wedge \tau_M})|\mathscr{M}_t^{(1),M}-\mathscr{M}_t^{(2),M}|\Big].
\end{eqnarray}
Indeed, the second step in (\ref{es18}) follows from the fact that for $0\leq t_0\leq t_1\leq \ldots t_N\leq T$ and any $A\in\mathscr{B}(\mathbb{R}^{dN})$,
\begin{eqnarray*}
\!\!\!\!\!\!\!\!&&\mathbf{P}^{(i)}\Big[(X^{(i)}_{t_0\wedge \eta_M^{(i)}},\ldots,X^{(i)}_{t_N\wedge \eta_M^{(i)}})\in A\Big]
\nonumber \\
= \!\!\!\!\!\!\!\!&&\int_{\Omega^{(i)}}\exp\bigg\{\int_0^{T\wedge \eta_M^{(i)}}f^{(i)}(s,X^{(i)}_s)dW^{(i)}_s
\nonumber \\
\!\!\!\!\!\!\!\!&&
+\frac{1}{2}\int_0^{T\wedge \eta_M^{(i)}}|f^{(i)}(s,X^{(i)}_s)|^2ds\bigg\}\mathbf{1}_{\big\{(X^{(i)}_{t_0\wedge \eta_M^{(i)}},\ldots,X^{(i)}_{t_N\wedge \eta_M^{(i)}})\in A\big\}}d\tilde{\mathbf{P}}^{(i),M}
\nonumber \\
=\!\!\!\!\!\!\!\!&&\int_{\Omega^{(i)}}\exp\bigg\{\int_0^{T\wedge \eta_M^{(i)}}f^{(i)}(s,X^{(i)}_s)dB^{(i),M}_s
\nonumber \\
\!\!\!\!\!\!\!\!&&
-\frac{1}{2}\int_0^{T\wedge \eta_M^{(i)}}|f^{(i)}(s,X^{(i)}_s)|^2ds\bigg\}\mathbf{1}_{\big\{(X^{(i)}_{t_0\wedge \eta_M^{(i)}},\ldots,X^{(i)}_{t_N\wedge \eta_M^{(i)}})\in A\big\}}d\tilde{\mathbf{P}}^{(i),M}
\nonumber \\
=\!\!\!\!\!\!\!\!&&\int_{\Omega}\exp\bigg\{\int_0^{T\wedge \tau_M}f^{(i)}(s,X^{*}_s)dW_s
\nonumber \\
\!\!\!\!\!\!\!\!&&
-\frac{1}{2}\int_0^{T\wedge \tau_M}|f^{(i)}(s,X^{*}_s)|^2ds\bigg\}\mathbf{1}_{\big\{(X^{*}_{t_0\wedge \tau_M},\ldots,X^{*}_{t_N\wedge \tau_M})\in A\big\}}d\mathbf{P}
\nonumber \\
=\!\!\!\!\!\!\!\!&&\mathbf{Q}^{(i),M}\Big[(X^{*}_{t_0\wedge \tau_M},\ldots,X^{*}_{t_N\wedge \tau_M})\in A\Big]
\end{eqnarray*}
where we have used (\ref{es17})  in the second step and the weak uniqueness of Eq.~(\ref{eqre}) in third step. Then  passing to the limit $M\to\infty$,   we obtain
$$\mathbf{Q}^{(i),M}\circ (X^{*}_{\cdot\wedge \tau_M})^{-1}\Rightarrow \mathbf{P}^{(i)}\circ(X^{(i)}_{\cdot})^{-1}.$$

Now we apply $\phi_m$ to (\ref{es19}) and use {\rm\textbf{Assumption \ref{a6}}} to get
\begin{eqnarray*}
\!\!\!\!\!\!\!\!&&\int_{\mathbb{R}^d}\phi(x)(\mu_t^{(1)}-\mu_t^{(2)})(dx)
\nonumber \\
\leq \!\!\!\!\!\!\!\!&&\liminf_{m\to\infty}\bigg\{\frac{1}{2}\sum_{i=1}^2\mathbf{E}^{\mathbf{P}^{(i)}}\bigg[\phi_m(X^{(i)}_{t})\int_0^{t} |\delta f(s,X^{(i)}_s)|^2ds\bigg]
\nonumber \\
\!\!\!\!\!\!\!\!&&+\sum_{i=1}^2\Big(\mathbf{E}^{\mathbf{P}^{(i)}}\phi_m^2(X^{(i)}_{t})  \Big)^{\frac{1}{2}}\bigg(\mathbf{E}^{\mathbf{P}^{(i)}}\int_0^{t} |\delta f(s,X^{(i)}_s)|^2ds\bigg)^{\frac{1}{2}}\bigg\}
\nonumber \\
\lesssim\!\!\!\!\!\!\!\!&&\sum_{i=1}^2\mathbf{E}^{\mathbf{P}^{(i)}}\bigg[|\phi(X^{(i)}_{t})|\int_0^{t} |\delta f(s,X^{(i)}_s)|^2ds\bigg]
\nonumber \\
\!\!\!\!\!\!\!\!&&+\sum_{i=1}^2\Big(\mathbf{E}^{\mathbf{P}^{(i)}}\phi^2(X^{(i)}_{t})  \Big)^{\frac{1}{2}}\bigg(\mathbf{E}^{\mathbf{P}^{(i)}}\int_0^{t} |\delta f(s,X^{(i)}_s)|^2ds\bigg)^{\frac{1}{2}}
\nonumber \\
\lesssim\!\!\!\!\!\!\!\!&& \sum_{i=1}^2\bigg\{\mathbf{E}^{\mathbf{P}^{(i)}}\bigg[|\phi(X^{(i)}_{t})|\int_0^{t} |\delta f(s,X^{(i)}_s)|^2ds\bigg]\bigg\}^{\frac{1}{2}}
\nonumber \\
\!\!\!\!\!\!\!\!&&\cdot
\bigg\{\mathbf{E}^{\mathbf{P}^{(i)}}\bigg[|\phi(X^{(i)}_{t})|\int_0^{t} \big(1+(\mathcal{V}(X^{(i)}_{s}))^{\frac{1}{2}}+\mu_s^{(1)}(\mathcal{V})+\mu_s^{(2)}(\mathcal{V})\big)\mathcal{D}_{\kappa}^2(\mu_s^{(1)},\mu_s^{(2)})ds\bigg]\bigg\}^{\frac{1}{2}}
\nonumber \\
\!\!\!\!\!\!\!\!&&+\sum_{i=1}^2\Big(\mathbf{E}^{\mathbf{P}^{(i)}}\phi^2(X^{(i)}_{t})  \Big)^{\frac{1}{2}}
\nonumber \\
\!\!\!\!\!\!\!\!&&\cdot
\bigg(\mathbf{E}^{\mathbf{P}^{(i)}}\int_0^{t} \big(1+(\mathcal{V}(X^{(i)}_{s}))^{\frac{1}{2}}+\mu_s^{(1)}(\mathcal{V})+\mu_s^{(2)}(\mathcal{V})\big)\mathcal{D}_{\kappa}^2(\mu_s^{(1)},\mu_s^{(2)})ds\bigg)^{\frac{1}{2}}.
\end{eqnarray*}
Then using the moment estimate (\ref{finite-esti}) and taking supremum over $\mathcal{K}_{\kappa}$  we derive
\begin{eqnarray}\label{es20}
\!\!\!\!\!\!\!\!&&\quad\mathcal{D}_{\kappa}^2(\mu_t^{(1)},\mu_t^{(2)})
\nonumber \\
\!\!\!\!\!\!\!\!&&\lesssim_T \sum_{i=1}^2\sup_{\phi\in\mathcal{K}_{\kappa}}\bigg\{\mathbf{E}^{\mathbf{P}^{(i)}}\bigg[|\phi(X^{(i)}_{t})|\int_0^{t} |\delta f(s,X^{(i)}_s)|^2ds\bigg]
\nonumber \\
\!\!\!\!\!\!\!\!&&\quad\cdot
\int_0^{t} \mathbf{E}^{\mathbf{P}^{(i)}}\Big[1+\phi^2(X^{(i)}_{t})+\mathcal{V}(X^{(i)}_{s})\Big]\mathcal{D}_{\kappa}^2(\mu_s^{(1)},\mu_s^{(2)})ds\bigg\}
\nonumber \\
\!\!\!\!\!\!\!\!&&\quad+\sum_{i=1}^2\sup_{\phi\in\mathcal{K}_{\kappa}}\mathbf{E}^{\mathbf{P}^{(i)}}\Big[\phi^2(X^{(i)}_{t})\Big]
\cdot
\int_0^{t} \mathcal{D}_{\kappa}^2(\mu_s^{(1)},\mu_s^{(2)})ds.
\end{eqnarray}
We assume the following integrability
\begin{equation}\label{es21}
 \sum_{i=1}^2\sup_{\phi\in\mathcal{K}_{\kappa}}\bigg\{\mathbf{E}^{\mathbf{P}^{(i)}}\bigg[|\phi(X^{(i)}_{t})|\int_0^{t} |\delta f(s,X^{(i)}_s)|^2ds\bigg]
+\mathbf{E}^{\mathbf{P}^{(i)}}\Big[\phi^2(X^{(i)}_{t})\Big]\bigg\}\leq C_T,
\end{equation}
whose proof will be given later.
Consequently, it follows from  (\ref{es20}) and (\ref{es21}) that
$$\mathcal{D}_{\kappa}^2(\mu_t^{(1)},\mu_t^{(2)})\lesssim_T \int_0^{t}\mathcal{D}_{\kappa}^2(\mu_s^{(1)},\mu_s^{(2)})ds. $$
Gronwall's lemma gives
$$\mathcal{D}_{\kappa}(\mu_t^{(1)},\mu_t^{(2)})=0,\quad t\in[0,T],$$
which implies (\ref{aim}).

\vspace{1mm}
\noindent\textbf{Step 4} (Proof of the integrability conditions). In this step, we verify the integrability conditions (\ref{esint1}), (\ref{esint2}), and (\ref{es21}).
First, by {\rm\textbf{Assumption \ref{a7}}}, (\ref{es22}), and (\ref{finite-esti}), we know that for $i,j=1,2$,
\begin{equation*}
 \mathbf{E}^{\mathbf{P}}\int_0^T|f^{(i)}(t,X^{*}_t)|^2dt\lesssim  \mathbf{E}^{\mathbf{P}}\int_0^T\big(1+\mathcal{V}(X^{*}_t)+\mu^{(i)}_t(\mathcal{V})\big)dt<\infty
\end{equation*}
and
\begin{equation*}
 \mathbf{E}^{\mathbf{P}^{(i)}}\int_0^T|f^{(j)}(t,X^{(i)}_t)|^2dt\lesssim  \mathbf{E}^{\mathbf{P}^{(i)}}\int_0^T\big(1+\mathcal{V}(X^{(i)}_t)+\mu^{(j)}_t(\mathcal{V})\big)dt<\infty.
\end{equation*}
These give (\ref{esint1}) and (\ref{esint2}).

Second, by (\ref{es0}) and (\ref{ass3}) it follows that for any  $t\in[0,T]$,  $\phi\in\mathcal{K}_{\kappa}$, and $i=1,2$,
$$\mathbf{E}^{\mathbf{P}^{(i)}}\Big[\phi^2(X^{(i)}_{t})\Big]\lesssim 1+\mathbf{E}^{\mathbf{P}^{(i)}}\mathcal{V}(X^{(i)}_t)\leq C_T$$
and
\begin{eqnarray*}
\!\!\!\!\!\!\!\!&&\quad
\mathbf{E}^{\mathbf{P}^{(i)}}\bigg[|\phi(X^{(i)}_{t})|\int_0^{t} |\delta f(s,X^{(i)}_s)|^2ds\bigg]
\nonumber \\
\!\!\!\!\!\!\!\!&&\lesssim \mathbf{E}^{\mathbf{P}^{(i)}}\Big[\phi^2(X^{(i)}_{t})\Big]+ \mathbf{E}^{\mathbf{P}^{(i)}}\int_0^{t}\big(| f^{(1)}(s,X^{(i)}_s)|^4+| f^{(2)}(s,X^{(i)}_s)|^4\big)ds
\nonumber \\
 \!\!\!\!\!\!\!\!&&\lesssim_T\mathbf{E}^{\mathbf{P}^{(i)}}\Big[\phi^2(X^{(i)}_{t})\Big]+\int_0^{t} \big(1+(\mathbf{E}^{\mathbf{P}^{(i)}}\mathcal{V}(X^{(i)}_{s}))^2\big)ds\leq C_T.
\end{eqnarray*}
Thus, (\ref{es21}) is satisfied.  \hspace{\fill}$\blacksquare$

\section{Proof of  main results for  nonlinear Fokker--Planck equations}

\subsection{Proof of Corollary \ref{finite-th3}}

By Theorem \ref{finite-th0}, Eq.~(\ref{finite-eq}) has a maximal $\mathscr{P}_{\mathcal{V}}$-weak solution  with lifetime $T^*$
$$(\Omega, \mathscr{F}, \{\mathscr{F}_t\}_{t\in[0,T^*)}, \mathbf{P}; (X_t, W_t)_{t\in[0,T^*)}).$$

Fix $T<T^*$. Define $\mu_t:=\mathscr{L}_{X_t}$.  It is clear that the restriction $\mu|_{[0,T]}$ satisfies Definition \ref{def1} (i) and the estimate (\ref{esfokker}).

Fix $\phi\in C_c^{\infty}(\mathbb{R}^d)$. By virtue of {\rm(\textbf{B}$_{\mathrm{loc}}$)} and applying (\ref{esfokker}), we know that
$$\int_0^T\int_{\mathbb{R}^d}|\mathcal{L}_{t,\mu}\phi|(x)\mu_t(dx)dt<\infty. $$
Then by It\^{o}'s formula, it is clear that $\mu|_{[0,T]}$ satisfies  Definition \ref{def1} (ii).

It follows from (\ref{criterion}) that  $\mu$ is a maximal $\mathscr{P}_{\mathcal{V}}$-measure-valued solution to Eq.~(\ref{fp1}).
Therefore, Corollary \ref{finite-th3} (i) follows.   Corollary \ref{finite-th3} (ii) is a direct consequence of Theorem \ref{finite-ths}.
\hspace{\fill}$\blacksquare$

\subsection{Proof of  Corollary \ref{finite-th4}}
We first recall the superposition principle: from nonlinear Fokker--Planck equations to McKean--Vlasov SDEs, which was first given  by Barbu and R\"{o}ckner in \cite{BR18,BR20}.
\begin{lemm}\label{thsp}(Superposition principle)
Let $\mu$ be a measure-valued  solution to the nonlinear Fokker--Planck equation (\ref{fp1}) satisfying
\begin{equation}\label{esint}
\int_0^T\int_{\mathbb{R}^d}\big(|b(t,x,\mu_t)|+\|\sigma(t,x,\mu_t)\|^2\big)\mu_t(dx)dt<\infty.
\end{equation}
Then there exist a weak solution $(\Omega, \mathscr{F}, \{\mathscr{F}_t\}_{t \geq 0}, \mathbf{P}; X, W)$ to McKean--Vlasov SDE (\ref{finite-eq}) such that $\mathscr{L}_{X_t}=\mu_t$, $t\in[0,T]$.
\end{lemm}

\begin{proof}
We include the proof for reader's convenience. For a curve $\mu$, define the time-dependent coefficients
$$\bar{b}(t,x):=b(t,x,\mu_t),~~\bar{\sigma}(t,x):=\sigma(t,x,\mu_t),    $$
and $\bar{a}(t,x):=\bar{\sigma}\bar{\sigma}^*(t,x)$. Then Eq.~(\ref{fp1}) can be rewritten as a linear Fokker--Planck equation with coefficients $\bar{b}$ and $\bar{a}$.

By the integrability (\ref{esint}) and the superposition principle for linear Fokker--Planck equations (cf.~\cite{T16}), there exists a probability measure $\mathbf{P}$ on $C([0,T];\mathbb{R}^d)$ under which the canonical process $X$ has time marginal laws $\mu_t$ and solves the martingale
problem associated with
$$\bar{\mathcal{L}}_{t}\phi(x):=\langle \bar{b}(t,x),\nabla \phi(x)\rangle+\frac{1}{2}\text{tr}\big(\bar{\sigma}(t,x)D^2\phi(x)\big).$$
Thus,
$$M_t^{\phi}:=\phi(X_t)-\phi(X_0)-\int_0^t\bar{\mathcal{L}}_{s}\phi(X_s)ds $$
is a martingale for every $\phi\in C_c^{\infty}(\mathbb{R}^d)$. The martingale representation theorem, after possibly enlarging the probability space, yields a Brownian motion $W$ such that
$$X_t=X_0+\int_0^t\bar{b}(s,X_s)ds+\int_0^t\bar{\sigma}(s,X_s)dW_s.$$
Since $\mu_t=\mathscr{L}_{X_t}$, by the definition of $\bar{b}$ and $\bar{\sigma}$ we conclude the desired result.
\end{proof}

\vspace{2mm}
We now turn to the proof of Corollary \ref{finite-th4}. First, by assumptions {\rm(\textbf{B}$_{\mathrm{loc}}$)} and {\rm\textbf{Assumption \ref{a4}}} we can get for any $R>0$ with $\mu(\mathcal{V})\leq R$ and a.e.~$t\in[0,T]$,
\begin{equation}\label{es11}
|b(t, u, \mu)|\lesssim  1+\mathcal{V}(u)+\mu(\mathcal{V})+|u|^2+|b(t, 0, \mu)|\lesssim_R  1+\mathcal{V}(u),
	\end{equation}
where we also  used (\ref{ass3}) in Theorem \ref{finite-th2}  or (\ref{ass3}) in Theorem \ref{finite-th5} in the last inequality.

Let $\mu^1,\mu^2$ be two measure-valued solutions to the nonlinear Fokker--Planck equation (\ref{fp1}) satisfying (\ref{es44}) with $\mu^1_0=\mu^2_0$.  Then it follows from  {\rm\textbf{Assumption \ref{a8}}}  and (\ref{es11}) that
$$\int_0^T\int_{\mathbb{R}^d}\big(|b(t,x,\mu_t)|+\|\sigma(t,x,\mu_t)\|^2\big)\mu_t(dx)dt\lesssim_T\int_0^T\big(1+\mu_t(\mathcal{V})\big) dt<\infty.$$
By Lemma \ref{thsp}, for $i=1,2$, there exists a weak solution $X^i$ to McKean--Vlasov SDE (\ref{finite-eq}) such that
$$\mathscr{L}_{X^i_t}=\mu^i_t,~t\in[0,T].$$
Since both Theorem \ref{finite-th2} and  Theorem \ref{finite-th5} give the weak uniqueness of McKean--Vlasov SDE (\ref{finite-eq}) under the present assumptions, it follows that
\begin{equation}\label{es45}
\mu^1_t=\mu^2_t,~t\in[0,T].
	\end{equation}

On the other hand, under {\rm\textbf{Assumption \ref{a3}}} it is clear that the maximal lifetime, which is constructed in Corollary \ref{finite-th3}, $T^*=\infty$. Thus, the nonlinear Fokker--Planck equation (\ref{fp1}) has a global measure-valued solution, which
combined  with (\ref{es45}) yields  Corollary \ref{finite-th4}.  \hspace{\fill}$\blacksquare$

%
%
%
%

\section{Appendix: Proof of existence of frozen equations}\label{appen}
In this appendix, we aim to prove Lemma \ref{lemfro}. We briefly summarize the main proofs: In Subsection \ref{sec9.1}, we construct a suitable cut-off approximation of the frozen equation (\ref{eq:frozen}), which preserves the Lyapunov inequality, and establish the tightness of the approximating sequence by employing the stopping time argument via Aldous's criterion;  In Subsection \ref{sec9.2}, by carefully employing a localization argument, we pass to the limit in the cut-off approximations and obtain a weak solution to Eq.~(\ref{eq:frozen}).
\subsection{Construction of approximations}\label{sec9.1}
For  sake of simplicity, we put $\hat{s}:=s+h$ and $\hat{C}=C_{T,R}$ throughout this section, where $C_{T,R}$ is the same as in {\rm(\textbf{L}$_{\mathrm{loc}}$)}.    Moreover, for a  weakly continuous
curve
\[
\nu:I\to \mathscr{P}_{\mathcal{V}}(R),
\]
we take
$$b^{\nu}(t,u):=b(t,u,\nu_t),\quad \sigma^{\nu}(t,u):=\sigma(t,u,\nu_t).$$

 To construct a weak solution of Eq.~(\ref{eq:frozen}), we  employ a localization approximation approach by utilizing an appropriately chosen cut-off function.
Specifically, choose a continuous function
$$\chi:\mathbb{R}_{+}\to [0,1]$$
such that
$$\chi(r)=1~~\text{for}~0\leq r\leq 1,\quad  \chi(r)=0~~\text{for}~r\geq 2. $$
Set
$$\zeta^{\nu}(t,u,\nu):=|b^{\nu}(t,u)|+\|\sigma^{\nu}(t,u)\|,       $$
and for each $n \geq 1$, define
\begin{equation*}
	\theta_n^{\nu}(t,u) := \chi\big(\frac{\zeta^{\nu}(t,u)}{n}\big).
\end{equation*}

Now, we define the truncated coefficients
\begin{equation*}
	b_n^{\nu}(t,u): = \theta_n^{\nu}(t,u)b^{\nu}(t,u), \quad \sigma_n^{\nu}(t,u): = \sqrt{\theta_n^{\nu}(t,u)}\sigma^{\nu}(t,u).
\end{equation*}
The following lemma presents  Lyapunov inequality for the truncated coefficients in which we denote
$$\mathcal{L}_{t}^{n}\mathcal{V}(u):=\langle b_n^{\nu}(t,u),\nabla \mathcal{V}(u)\rangle+\frac{1}{2}\text{tr}\big(\sigma_n^{\nu}(\sigma_n^{\nu})^*(t,u)D^2\mathcal{V}(u)\big).$$

\begin{lemm}
	For every $t \in I$ and $u\in\mathbb{R}^d$,
	\begin{equation}\label{finite-A2}
	\mathcal{L}_{t}^n\mathcal{V}(u)
		\leq \hat{C}(1+\mathcal{V}(u)).
	\end{equation}
\end{lemm}
\begin{proof}
By the definition of the truncated coefficients $b_n^{\nu},\sigma_n^{\nu}$, it is straightforward that
	\begin{eqnarray*}
		\!\!\!\!\!\!\!\!&&\mathcal{L}_{t}^n\mathcal{V}(u)
\\
=\!\!\!\!\!\!\!\!&&\theta_n^{\nu}(t,u)\langle b(t,u,\nu_t),\nabla \mathcal{V}(u)\rangle+\frac{1}{2}\theta_n^{\nu}(t,u)\text{tr}\big(\sigma\sigma^*(t,u,\nu_t)D^2\mathcal{V}(u)\big)
		\\
		=\!\!\!\!\!\!\!\!&&\theta_n^{\nu}(t,u)\mathcal{L}_{t,\nu_t}\mathcal{V}(u).
	\end{eqnarray*}
Since $\theta_n^\nu(t,u)\in [0,1]$, it follows from {\rm(\textbf{L}$_{\mathrm{loc}}$)} that the Lyapunov inequality  (\ref{finite-A2}) holds with Lyapunov constant $\hat{C}$.
\end{proof}

\vspace{1mm}
Set $Y_t^0 \equiv Y_s$. Given $n\geq 1$. We consider the following approximating equation
\begin{equation}\label{finite-appro}
	Y_t^n = Y_s^n + \int_s^t b_n^{\nu}(r,Y_r^n) dr + \int_s^t \sigma_n^{\nu}(r,Y_r^n) dW_r,~ Y_s^n\sim \rho,~t\in I.
\end{equation}

Under the assumptions {\rm(\textbf{C})} and {\rm(\textbf{B}$_{\mathrm{loc}}$)}, it is straightforward that

\vspace{1mm}
\begin{enumerate}[label=(\roman*)]
\item  If $u_m, u\in \mathbb{R}^d$	with $u_m\to u$, as $m\to\infty$, then
$$b_n^{\nu}(t,u_m)\xrightarrow{m\to\infty} b_n^{\nu}(t,u),\quad \sigma_n^{\nu}(t,u_m)\xrightarrow{m\to\infty} \sigma_n^{\nu}(t,u);$$

\item $b_n^{\nu},\sigma_n^{\nu}$ are bounded in the sense that
\begin{equation*}
	\sup_{t\in I, u\in\mathbb{R}^d}\big\{|b_n^{\nu}(t, u)|+\|\sigma_n^{\nu}(t, u)\|\big\}\leq 2n.
	\end{equation*}
\end{enumerate}

Then it follows from the standard theory of SDEs   that Eq.~(\ref{finite-appro}) has a weak solution, denoted as
$$(\Omega^n, \mathscr{F}^n, \{\mathscr{F}_t^n\}_{t \in I}, \mathbf{P}^n; Y^n, W^n)~~\text{with}~~~~ \mathbf{P}^n \circ (Y_s^n)^{-1} = \rho.$$

The following lemma provides uniform moment estimates for the approximating solutions.
\begin{lemm}\label{finite-unitime}
Under {\rm\textbf{Assumption \ref{a1}}}, we have
	\begin{equation}\label{finite-approesti}
		\mathbf{E}^n (1+\mathcal{V}(Y_t^n)) \leq (1 + \rho(\mathcal{V}))e^{\hat{C}(t-s)}.
	\end{equation}
\end{lemm}
\begin{proof}
	Applying It\^{o}'s formula to $(1+\mathcal{V}(Y_t^n))$ and using (\ref{finite-A2}), we derive
	\begin{eqnarray}\label{finite-Xall}
		\!\!\!\!\!\!\!\!&&\quad \mathcal{V}(Y_t^n)-\mathcal{V}(Y_s^n)\nonumber\\
		\!\!\!\!\!\!\!\!&&= \int_{s}^{t}\Big(\langle b_n^{\nu}(r, Y^n_r), \nabla\mathcal{V}(Y_r^n)\rangle+\frac{1}{2}\text{tr}\big(\sigma_n^{\nu}(\sigma_n^{\nu})^*(r, Y^n_r)D^2\mathcal{V}(Y_r^n)\big)\Big) d r\nonumber\\
		\!\!\!\!\!\!\!\!&&\quad+\int_{s}^{t}\langle \nabla\mathcal{V}(Y_r^n), \sigma_n^{\nu}(r, Y^n_r) d W_{r}^n\rangle\nonumber\\
		\!\!\!\!\!\!\!\!&&\leq \hat{C}\int_{s}^{t}\big(1+\mathcal{V}(Y_r^n)\big)dr+\int_{s}^{t}\langle \nabla\mathcal{V}(Y_r^n), \sigma_n^{\nu}(r, Y^n_r) d W_{r}^n\rangle
		.
	\end{eqnarray}
Since $\mathbf{P}^n \circ (Y_s^n)^{-1} = \rho$, taking expectation on both sides of (\ref{finite-Xall}) and applying Fubini theorem and Gronwall's inequality, we derive
	\begin{equation*}
		\mathbf{E}^n(1+\mathcal{V}(Y_t^n))\leq \mathbf{E}^n(1+\mathcal{V}(Y_s^n)) e^{\hat{C}(t-s)},
	\end{equation*}
	which implies the lemma.
\end{proof}

\begin{lemm}\label{tight}
The family of measures $(\mathscr{L}_{Y^n})_{n\geq 1}$ is tight in $C(I;\mathbb{R}^d)$.
\end{lemm}
\begin{proof}
Define a stopping time
$$\tau_M^n:=\inf\big\{t\in I:|Y^n_t|\geq M\big\}\wedge \hat{s},~M>0,$$
with the convention  $\inf \varnothing=\infty$. Moreover, we denote
$$d_M:=\inf_{|x|\geq M}\mathcal{V}(x).$$
It follows from the assumption (\ref{v1}) that
$$d_M\to\infty\quad\text{as}~~ M\to\infty.$$

Note that on the event $\{\tau_M^n<\hat{s}\}$ we can infer that $|Y^n_{\tau_M^n}|=M$, hence
$$\mathcal{V}(Y^n_{\tau_M^n})\geq d_M.$$
On the other hand, by using the same argument as in Lemma \ref{finite-unitime}, we can derive
$$\sup_{n \geq 1}\mathbf{E}^n (1+\mathcal{V}(Y_{\tau_M^n}^n)) \leq (1 + \rho(\mathcal{V}))e^{\hat{C}h},  $$

Therefore,
\begin{equation}\label{es2}
\mathbf{P}^n\Big(\sup_{t\in I}|Y^n_t|\geq M\Big)=\mathbf{P}^n(\tau_M^n<\hat{s})\leq\mathbf{P}^n\big(\mathcal{V}(Y^n_{\tau_M^n})\geq d_M\big)\leq \frac{(1 + \rho(\mathcal{V}))e^{\hat{C}h}}{d_M}.
\end{equation}
Taking $M\to \infty$ on both sides, we derive
\begin{equation}\label{es1}
\lim_{M\to\infty}\sup_{n\geq 1}\mathbf{P}^n\Big(\sup_{t\in I}|Y^n_t|\geq M\Big)=0.
\end{equation}

 From Aldous's criterion \cite{A1} and (\ref{es1}), it is sufficient to prove that for any stopping time $\zeta_n\in I$ and $\varepsilon>0$,
\begin{equation}\label{escon1}
\lim_{\Delta\to 0+}\sup_{n\geq 1}\mathbf{P}^n\Big(| Y^n_{\overline{\zeta_n+\Delta}}-Y^n_{\zeta_n}|>\varepsilon\Big)=0,
\end{equation}
where $\overline{\zeta_n+\Delta}:=\hat{s}\wedge (\zeta_n+\Delta)$.
	
Due to the condition {\rm(\textbf{B}$_{\mathrm{loc}}$)} and the estimate (\ref{finite-approesti}), we can obtain
	\begin{eqnarray}\label{es9}
		\!\!\!\!\!\!\!\!&&\quad\mathbf{E}^n |Y_{\overline{\zeta_n+\Delta}\wedge \tau_M^n}^n - Y_{\zeta_n\wedge \tau_M^n}^n|^2\nonumber\\
		\!\!\!\!\!\!\!\!&&=\mathbf{E}^n\Big|\int_{\zeta_n\wedge \tau_M^n}^{\overline{\zeta_n+\Delta}\wedge \tau_M^n} b_n^{\nu}(r,Y_r^n) dr + \int_{\zeta_n\wedge \tau_M^n}^{\overline{\zeta_n+\Delta}\wedge \tau_M^n}  \sigma_n^{\nu}(r,Y_r^n) dW^n_r\Big|^2\nonumber\\
		\!\!\!\!\!\!\!\!&&\lesssim \Delta^2 \Big\{\esssup_{t\in I}\sup_{|u|\leq M} |b_n^{\nu}(t,u)|^{2}\Big\}
+ \Delta \Big\{\esssup_{t\in I}\sup_{|u|\leq M} \|\sigma_n^{\nu}(t,u)\|^{2}\Big\}\nonumber\\
		\!\!\!\!\!\!\!\!&&\leq \gamma_{T,M}\Delta.
	\end{eqnarray}
Combining (\ref{es2}) with (\ref{es9}), we derive
\begin{eqnarray*}
\!\!\!\!\!\!\!\!&&\quad\mathbf{P}^n\Big(| Y^n_{\overline{\zeta_n+\Delta}}-Y^n_{\zeta_n}|>\varepsilon\Big)
\\
		\!\!\!\!\!\!\!\!&&=\mathbf{P}^n\Big(| Y^n_{\overline{\zeta_n+\Delta}}-Y^n_{\zeta_n}|>\varepsilon,\tau_M^n<\hat{s}\big)+\mathbf{P}^n\big(| Y^n_{\overline{\zeta_n+\Delta}}-Y^n_{\zeta_n}|>\varepsilon,\tau_M^n\geq \hat{s}\Big)
\\
		\!\!\!\!\!\!\!\!&&\leq\mathbf{P}^n\big(\tau_M^n<\hat{s}\big)+\mathbf{P}^n\Big(| Y^n_{\overline{\zeta_n+\Delta}\wedge\tau_M^n}-Y^n_{\zeta_n\wedge\tau_M^n}|>\varepsilon\Big)
\\
		\!\!\!\!\!\!\!\!&&
\leq \frac{(1 + \rho(\mathcal{V}))e^{\hat{C}h}}{d_M}+\frac{\gamma_{T,M}\Delta}{\varepsilon}.
\end{eqnarray*}
Taking $\Delta\to 0$ first and then $M\to\infty$, we conclude that (\ref{escon1}) is satisfied.
\end{proof}

\subsection{Passage to the limit and proof of Lemma \ref{lemfro}}\label{sec9.2}
By Lemma \ref{tight}, the sequence $(\mu^n:=\mathscr{L}_{Y^n})_{n\geq 1}$ is tight in $C(I;\mathbb{R}^d)$, hence, so is $( \mathscr{L}_{(Y^n,W^n)})_{n\geq 1}$ in $C(I;\mathbb{R}^d)\times C(I;\mathbb{R}^m)$. The Prokhorov theorem and  Skorokhod representation theorem (cf.~\cite{MV}) imply that there exists a probability space $(\tilde{\Omega},\tilde{\mathscr{F}},\tilde{\mathbf{P}})$ with $C(I;\mathbb{R}^d)\times C(I;\mathbb{R}^m)$-valued random vectors $(\tilde{Y}^n,\tilde{W}^n)$ such that

\vspace{1mm}
(i) $\mathscr{L}_{(\tilde{Y}^{n}, \tilde{W}^{n})}|_{\tilde{\mathbf{P}}} = \mathscr{L}_{(Y^{n}, W^{n})}|_{\mathbf{P}};$

\vspace{1mm}
(ii)
\begin{equation}\label{con1}
\tilde{Y}^n \xrightarrow{n\to \infty} \tilde{Y} \sim \mu~~ \text{ in } C(I;\mathbb{R}^d) ~~\tilde{\mathbf{P}}\text{-a.s.};
\end{equation}

\vspace{1mm}
(iii)
\begin{equation}\label{con2}
\tilde{W}^n \xrightarrow{n\to \infty} \tilde{W} ~~\text{ in } C(I;\mathbb{R}^m)  ~~\tilde{\mathbf{P}}\text{-a.s.}.
\end{equation}

\vspace{1mm}
Fix $t\in I$. Let $\tilde{\mathscr{F}}_t^n$ be a usual filtration generated by $\{\tilde{Y}_r^n,\tilde{W}_r^n : s\leq r \leq t\}$. We note that by property (i),
 \begin{eqnarray*}
\!\!\!\!\!\!\!\!&&\mathbf{P}^n(W^n_t-W^n_r\in\cdot|\mathscr{F}^n_r)=\mathbf{P}^n(W^n_t-W^n_r\in\cdot)
 \\
\Rightarrow\quad\!\!\!\!\!\!\!\!&&\tilde{\mathbf{P}}(\tilde{W}^{n}_t-\tilde{W}^{n}_r\in\cdot|\tilde{\mathscr{F}}^{n}_r)=\tilde{\mathbf{P}}(\tilde{W}^{n}_t-\tilde{W}^{n}_r\in\cdot).
\end{eqnarray*}
In other word, $\tilde{W}^{n}_t$ is an $(\tilde{\mathscr{F}}^{n}_t)$-Brownian motion. Moreover, by the formula (\ref{finite-appro}) and the property (i) we also have
\begin{equation}\label{finite-appro2}
	\tilde{Y}_t^n = \tilde{Y}_s^n + \int_s^t b_n^{\nu}(r,\tilde{Y}_r^n) dr + \int_s^t \sigma_n^{\nu}(r,\tilde{Y}_r^n) d\tilde{W}^n_r,~ \tilde{Y}_s^n\sim\rho.
\end{equation}

The estimates (\ref{finite-approesti}) and (\ref{es2}) imply that
\begin{equation}\label{f-1}
\sup_{n\geq 1}\sup_{t\in I}\tilde{\mathbf{E}} (1+\mathcal{V}(\tilde{Y}_t^n))  \leq (1 + \rho(\mathcal{V}))e^{\hat{C}h},
\end{equation}
and for any $M>0$,
\begin{equation}\label{es3}
\sup_{n\geq 1}\tilde{\mathbf{P}}\Big(\sup_{t\in I}|\tilde{Y}_t^n|\geq M\Big)\leq \frac{(1 + \rho(\mathcal{V}))e^{\hat{C}h}}{d_M}.
\end{equation}
Since $\mathcal{V}\in C^2(\mathbb{R}^d;\mathbb{R}_{+})$, by means of the lower semicontinuity and the estimate (\ref{f-1}) we derive
\begin{equation}\label{f-3}
	\tilde{\mathbf{E}} \mathcal{V}(\tilde{Y}_t)\leq \liminf_{n\to\infty}\tilde{\mathbf{E}} \mathcal{V}(\tilde{Y}_t^n)  \leq (1 + \rho(\mathcal{V}))e^{\hat{C}h}.
\end{equation}

Recall $\mu^n=\mathscr{L}_{\tilde{Y}^n}|_{\tilde{\mathbf{P}}}$ and $\mu=\mathscr{L}_{\tilde{Y}}|_{\tilde{\mathbf{P}}}$.
We now identify the limit of the following two integrals, respectively,
$$I^n_t:= \int_s^t b_n^{\nu}(r,\tilde{Y}_r^n) dr,~~ II^n_t:= \int_s^t \sigma_n^{\nu}(r,\tilde{Y}_r^n) d\tilde{W}^n_r.         $$

\begin{lemm}\label{lem1}
Along a subsequence, still denoted by $(n)$, the following convergence holds
$$I^n\xrightarrow{n\to \infty}I:=\int_s^{\cdot} b^{\nu}(r,\tilde{Y}_r) dr~~\text{in} ~~C(I;\mathbb{R}^d)\quad   \tilde{\mathbf{P}}\text{-a.s.}.$$
\end{lemm}
\begin{proof}
Define a stopping time
$$\tilde{\tau}_M^n:=\inf\{t\in I:|\tilde{Y}_t^n|\geq M\}\wedge \hat{s}.$$
Note that
 \begin{eqnarray*}
\int_s^t|b_n^{\nu}(r,\tilde{Y}_r^n)-b^{\nu}(r,\tilde{Y}_r)|dr\leq \mathcal{O}^n_1(t)+\mathcal{O}^n_2(t),
\end{eqnarray*}
where  we denote
\begin{eqnarray*}
\mathcal{O}^n_1(t)\!\!\!\!\!\!\!\!&&:=\int_s^t|b_n^{\nu}(r,\tilde{Y}_r^n)-b^{\nu}(r,\tilde{Y}_r^n)|dr,
\nonumber \\
\mathcal{O}^n_2(t)\!\!\!\!\!\!\!\!&&:=\int_s^t|b^{\nu}(r,\tilde{Y}_r^n)-b^{\nu}(r,\tilde{Y}_r)|dr.
\end{eqnarray*}

It suffices to verify that along a subsequence, still denoted by $(n)$, we have
$$\mathcal{O}^n_i(\hat{s})\xrightarrow{n\to \infty} 0\quad \tilde{\mathbf{P}}\text{-a.s.},~i=1,2.$$
The proof is divided into the following two steps.

\vspace{1mm}
\noindent\textbf{Step 1.}
 According to the assumption {\rm(\textbf{B}$_{\mathrm{loc}}$)}, we know
\begin{equation*}
		\operatorname*{ess\,sup}_{t\in I}
\sup_{\substack{|u|\leq M\\ n\geq 1}}\zeta^{\nu}(t,u)\leq \gamma_{T,M}.
	\end{equation*}
If we choose $n>\gamma_{T,M}$, then
$$\theta_n^{\nu}(t,u)=1$$
whenever $|u|\leq M$. Thus, for any $s\leq t\leq \tilde{\tau}_M^n$, we have
\begin{equation}\label{es4}
b_n^{\nu}(t,\tilde{Y}_t^n)=b^{\nu}(t,\tilde{Y}_t^n),~\sigma_n^{\nu}(t,\tilde{Y}_t^n)=\sigma^{\nu}(t,\tilde{Y}_t^n).
	\end{equation}

For any $\varepsilon>0$, we deduce from the estimate (\ref{es3}) that
 \begin{equation*}
\tilde{\mathbf{P}}(\mathcal{O}^n_1(\hat{s})>\varepsilon)\leq\tilde{\mathbf{P}}(\mathcal{O}^n_1(\hat{s}\wedge\tilde{\tau}_M^n)>\varepsilon)
+\tilde{\mathbf{P}}(\tilde{\tau}_M^n<\hat{s})\leq \tilde{\mathbf{P}}(\mathcal{O}^n_1(\hat{s}\wedge\tilde{\tau}_M^n)>\varepsilon)+\frac{(1 + \rho(\mathcal{V}))e^{\hat{C}h}}{d_M}.
\end{equation*}
By letting $n\to\infty$ and then  $M\to\infty$, it follows from (\ref{es4}) that $\mathcal{O}^n_1(\hat{s})$ vanishes in probability, thus
along a subsequence, still denoted by $(n)$, we have
$$\mathcal{O}^n_1(\hat{s})\xrightarrow{n\to \infty} 0\quad \tilde{\mathbf{P}}\text{-a.s.}.$$

\vspace{1mm}
\noindent\textbf{Step 2.} We employ the cut-off technique to prove the convergence of $\mathcal{O}^n_2(\hat{s})$.
It follows from the assumption {\rm(\textbf{C})} and the convergence (\ref{con1}) that for every $t\in I$,
\begin{equation}\label{es12}
b^{\nu}(t,\tilde{Y}_t^n)\xrightarrow{n\to \infty}  b^{\nu}(t,\tilde{Y}_t)\quad \tilde{\mathbf{P}}\text{-a.s.}.
\end{equation}

Therefore, in order to show the convergence of $\mathcal{O}^n_2(\hat{s})$, it suffices to prove
\begin{equation}\label{es10}
\int_s^{\hat{s}}|b^{\nu}(r,\tilde{Y}_r^n)|dr\xrightarrow{n\to \infty}  \int_s^{\hat{s}}|b^{\nu}(r,\tilde{Y}_r)|dr\quad \text{in probability}.
\end{equation}
Let $\chi_M\in C^{\infty}_c(\mathbb{R})$ be a cut-off function with
$$\chi_M(r)=\begin{cases} 1,~~~~|r|\leq M&\quad\\
0,~~~~|r|>2M.&\quad\end{cases}$$
For every $(t,w)\in I\times C(I;\mathbb{R}^d)$, we denote
\begin{equation*}
\Psi_M(t,w):=\int_s^t|b^{\nu}(r,w_r)|\cdot\chi_M(|w_r|)dr,
~~ \Psi(t,w):=\int_s^t|b^{\nu}(r,w_r)|dr.
\end{equation*}
 Given $M>0$. On the one hand, by the convergence (\ref{es12}) and  the continuity of $\chi_M$  we can get for every $t\in I$,
$$|b^{\nu}(t,\tilde{Y}_t^n)|\cdot\chi_M(|\tilde{Y}_t^n|)\xrightarrow{n\to \infty} |b^{\nu}(t,\tilde{Y}_t)|\cdot\chi_M(|\tilde{Y}_t|)\quad\tilde{\mathbf{P}}\text{-a.s.}.$$
Note that by the assumption {\rm(\textbf{B}$_{\mathrm{loc}}$)},
 \begin{equation*}
\operatorname*{ess\,sup}_{t\in I}
\sup_{n\geq 1}\big\{|b^{\nu}(t,\tilde{Y}_t^n)|\cdot\chi_M(|\tilde{Y}_t^n|)\big\}\leq \operatorname*{ess\,sup}_{t\in I}
\sup_{\substack{|u|\leq 2M }}|b^{\nu}(t,u)|\leq \gamma_{T,M}.
\end{equation*}
Therefore, the dominated convergence theorem yields
\begin{equation}\label{e28}
\Psi_M(\hat{s},\tilde{Y}^{n})\xrightarrow{n\to \infty}\Psi_M(\hat{s},\tilde{Y})\quad\tilde{\mathbf{P}}\text{-a.s.}.
\end{equation}

On the other hand, by the definition of $\chi_M$ we deduce that for any $\varepsilon>0$,
\begin{eqnarray*}
\!\!\!\!\!\!\!\!&&\quad\tilde{\mathbf{P}}\Big(|\Psi(\hat{s},\tilde{Y}^{n})-\Psi_M(\hat{s},\tilde{Y}^{n})|>\varepsilon\Big)
\nonumber \\
\!\!\!\!\!\!\!\!&&=\tilde{\mathbf{P}}\Big(|\Psi(\hat{s},\tilde{Y}^{n})-\Psi_M(\hat{s},\tilde{Y}^{n})|>\varepsilon,\sup_{t\in I}|\tilde{Y}^{n}_t|\leq M\Big)
\nonumber \\
\!\!\!\!\!\!\!\!&&\quad+ \tilde{\mathbf{P}}\Big(|\Psi(\hat{s},\tilde{Y}^{n})-\Psi_M(\hat{s},\tilde{Y}^{n})|>\varepsilon,\sup_{t\in I}|\tilde{Y}^{n}_t|> M\Big)
\nonumber \\
\!\!\!\!\!\!\!\!&&\leq \tilde{\mathbf{P}}\Big(\sup_{t\in I}|\tilde{Y}^{n}_t|> M\Big).
\end{eqnarray*}
In light of (\ref{es3}), letting $n\to\infty$ and then $M\to \infty$,  we derive
\begin{equation}\label{e29}
|\Psi(\hat{s},\tilde{Y}^{n})-\Psi_M(\hat{s},\tilde{Y}^{n})|\to 0~~\text{in probability}.
\end{equation}
Similarly, we also have
\begin{equation}\label{e31}
|\Psi(\hat{s},\tilde{Y})-\Psi_M(\hat{s},\tilde{Y})|\xrightarrow{M\to \infty} 0~~\text{in probability}.
\end{equation}

Combining (\ref{e28})-(\ref{e31}), we conclude that the convergence (\ref{es10}) is satisfied. The proof is completed.
\end{proof}

\begin{lemm}\label{lem2}
Along a subsequence, still denoted by $(n)$, the following convergence holds
$$II^n\xrightarrow{n\to \infty}II:=\int_s^{\cdot} \sigma^{\nu}(r,\tilde{Y}_r) d\tilde{W}_r~~\text{in} ~~C(I;\mathbb{R}^d)\quad   \tilde{\mathbf{P}}\text{-a.s.}.  $$
\end{lemm}
\begin{proof}
First, we note that
$$II^n_t-II_t= \mathcal{K}_1^n(t)+\mathcal{K}_2^n(t),   $$
where
\begin{eqnarray*}
\mathcal{K}_1^n(t)\!\!\!\!\!\!\!\!&&:=\int_s^t (\sigma_n^{\nu}(r,\tilde{Y}_r^n) -\sigma^{\nu}(r,\tilde{Y}_r^n))d\tilde{W}^n_r,
\nonumber \\
\mathcal{K}_2^n(t)\!\!\!\!\!\!\!\!&&:=\int_s^t \sigma^{\nu}(r,\tilde{Y}_r^n)d\tilde{W}^n_r-\int_s^t \sigma^{\nu}(r,\tilde{Y}_r)d\tilde{W}_r.
\end{eqnarray*}

First, for any $\varepsilon>0$, we have
 \begin{equation*}
\tilde{\mathbf{P}}\Big(\sup_{t\in I}|\mathcal{K}_1^n(t)|>\varepsilon\Big)\leq\tilde{\mathbf{P}}\Big(\sup_{t\in[s,\hat{s}\wedge \tilde{\tau}_M^n]}|\mathcal{K}_1^n(t)|>\varepsilon\Big)
+\frac{(1 + \rho(\mathcal{V}))e^{\hat{C}h}}{d_M}.
\end{equation*}
By letting $n\to\infty$ and then  $M\to\infty$,  it follows from (\ref{es4}) that $\mathcal{K}_1^n$ vanishes in $C(I;\mathbb{R}^d)$ in probability.

To show  the term $\mathcal{K}_2^n$ vanishes in $C(I;\mathbb{R}^d)$ in probability, according to Lemma 4.3 in \cite{BMX} and the convergence (\ref{con2}), it suffices to prove
$$\int_s^{\hat{s}} \|\sigma^{\nu}(r,\tilde{Y}_r^n)-\sigma^{\nu}(r,\tilde{Y}_r)\|^2dr\xrightarrow{n\to \infty} 0~~\text{in probability},    $$
which follows exactly same argument as \textbf{Step 2} in the proof of Lemma \ref{lem1}, we omit the details.

In conclusion, $(II^n-II)$ vanishes in $C(I;\mathbb{R}^d)$ in probability, which implies the lemma.

\end{proof}

\noindent\textbf{Proof of Lemma \ref{lemfro}.} Collecting (\ref{con1}), (\ref{f-1}),  Lemma \ref{lem1} and Lemma \ref{lem2}, we conclude that Eq.~(\ref{eq:frozen}) has a weak solution which satisfies  (\ref{esfrozen1}). \hspace{\fill}$\blacksquare$

\vspace{0.5cm}


\noindent\textbf{Acknowledgements}
This work is supported by National Key R\&D program of China (No.~2023YFA1010101).
W. Hong is supported by NSFC (No.~12401177) and Basic Research Program of Jiangsu
(No.~BK20241048). W. Liu is supported by NSFC (No.~12571155). W. Stannat acknowledges support from DFG CRC/TRR 388 'Rough Analysis, Stochastic Dynamics and Related Fields', Project B09.

\vspace{0.2cm}

\noindent\textbf{\large{Declarations}}

\vspace{0.2cm}

\noindent\textbf{Data availability.} Data sharing is not applicable to this article as no datasets were generated or analysed during the current study.

\vspace{0.2cm}

\noindent\textbf{Conflict of interest.} On behalf of all authors, the corresponding author states that there is no conflict of interest.

\vspace{0.2cm}

\noindent\textbf{AI disclosure}. The mathematical content of this paper was developed entirely by the authors. During the preparation of this manuscript, the authors used AI to assist with
language polishing.

\end{document}